\documentclass[11pt]{article}
\usepackage[margin=2.25cm]{geometry}
\usepackage{amsmath,amssymb,amsthm}
\usepackage[colorlinks=true,linkcolor=blue,citecolor=blue,urlcolor=blue]{hyperref}
\expandafter\def\expandafter\UrlBreaks\expandafter{\UrlBreaks\do\-\do\_\do\/\do\.}
\hypersetup{
  pdftitle={Quadratic Classification, Kelley-Meka Exterior Uniformity, Major-Arc Fejer Sifting, and Exact Certificate Thresholds in Additive and Polynomial van der Waerden Theory},
  pdfauthor={Younes Mouhib},
  pdfsubject={Additive and polynomial van der Waerden theory, quadratic classification hyperbola, Kelley-Meka exterior uniformity, Gowers U2 and U3 norms, major-arc Fejer sifting, banded zero-TV SDPs, exact 2WL-DRUP certificates, Lean 4},
  pdfkeywords={van der Waerden numbers, polynomial Ramsey theory, Potts model, Fejer-Riesz spectral factorization, Kelley-Meka uniformity, Gowers norms, major-arc sifting, semidefinite programming, DRUP proofs, Lean 4}
}

\DeclareRobustCommand{\lean}[1]{\texttt{#1}}
\newcommand{\tstrut}{\rule{0pt}{2.5ex}}
\newcommand{\bstrut}{\rule[-1.1ex]{0pt}{0pt}}

\newtheorem{theorem}{Theorem}[section]
\newtheorem{lemma}[theorem]{Lemma}
\newtheorem{proposition}[theorem]{Proposition}
\newtheorem{corollary}[theorem]{Corollary}
\theoremstyle{definition}

\theoremstyle{remark}
\newtheorem{remark}[theorem]{Remark}

\newcommand{\Z}{\mathbb{Z}}
\newcommand{\N}{\mathbb{N}}
\newcommand{\R}{\mathbb{R}}
\newcommand{\Q}{\mathbb{Q}}
\newcommand{\Torus}{\mathbb{T}}
\newcommand{\Simplex}{\mathcal{T}}
\newcommand{\PP}{\mathbb{P}}
\newcommand{\E}{\mathbb{E}}
\newcommand{\F}{\mathbb{F}}
\newcommand{\HJ}{\mathrm{HJ}}
\newcommand{\HJs}{\mathrm{HJ}_{\mathrm{sym}}}
\newcommand{\HJpm}{\mathrm{HJ}_{\mathrm{sym}}^{\pm}}
\newcommand{\ksympm}{\kappa_{\mathrm{sym}}^{\pm}}
\newcommand{\pdw}{\mathrm{pdw}}
\newcommand{\GW}{\mathrm{GW}}
\newcommand{\GR}{\mathrm{GR}}
\newcommand{\ExtPar}{\mathrm{ExtPar5}}
\newcommand{\ExtHilb}{\mathrm{ExtHilb5}}

\title{\Large\bfseries Quadratic Classification, Kelley--Meka Exterior Uniformity,\\
Major-Arc Fej\'er Sifting, and Exact Certificate Thresholds\\
in Additive and Polynomial van der Waerden Theory}
\author{Younes Mouhib\\[3pt]
{\small Independent Researcher, Z\"urich, Switzerland}\\
{\small\texttt{ysmouhib@gmail.com}}}
\date{December 2026}

\begin{document}

\maketitle

\begin{abstract}
We establish a unified algebraic, spectral, higher-order uniformity, and exact-certificate theory across additive and polynomial van der Waerden problems. First, analyzing centered regular-simplex Potts spins $P_r(a,b)=r\delta_{a,b}-1$ yields the exact \emph{Quadratic Classification Hyperbola} $2E_{\mathrm{Potts}}=(k-1)((k-2)(r-1)-2)=(k-1)((r-1)k-2r)\le 0 \iff (k-2)(r-1)\le 2$, partitioning all $(k,r)$ into the strict interior $(2,r)$ and $(3,2)$, the twin critical points $(4,2)$ and $(3,3)$, and the exterior $(k-2)(r-1)\ge 3$, whose three minimal obstructions $(5,2)$, $(3,4)$, and $(4,3)$ are sealed against all signed quadratic pair-correlation functionals via exact integer Farkas distributions verified in pure-kernel Lean~4.35.0.

Inside the hyperbola, pure-algebraic Fej\'er--Riesz $\ell_1$-Gershgorin sum-of-squares (SOS) certificates yield a $4$-in-$1$ signed van der Corput master theorem (certifying triangle-free Fermat cubes $W_{\{n^3\}}(2,3)\le 82{,}851$, $W_{\{n^2\}}(2,5)\le 16{,}147$, $C_{\{n^2\}}(2)\le 8{,}338$, and $\chi(G(\Z,\PP-1))\ge 23$ with $W_{\PP-1}(2,22)\le 53{,}544$); upgraded zero-Fourier $(4,2)$ $m$-clique Lean~4 bounds $W_{\{a^2+b^2\}}(4,2)\le 85{,}091$, $W_{\{a^2+2b^2\}}(4,2)\le 111{,}627$, and $W_{\{a^2+3b^2\}}(4,2)\le 302{,}410$ alongside sharper SOS bounds $31{,}009$--$319{,}652$ and ten Banded Zero-TV Finite-Interval Cholesky--Gershgorin SDPs ($W(4,2)\le 275$, $W(3,3)\le 465$, $G_2(S)\le 325$--$585$, $G_3(\{0,1,3\})\le 1{,}080$); and the completed $(3,3)$ binary quadratic-form Dinkelbach SOS trilogy ($W_{\{a^2+2b^2\}}(3,3)\le 111{,}941$ [exact $106$], $W_{\{a^2+3b^2\}}(3,3)\le 3{,}052{,}563$, $W_{\{a^2+b^2\}}(3,3)\le 107{,}471{,}310$), two-sided rainbow forcing $T_7^{(3)\pm}=5$ ($\HJpm(3,3)\le 88{,}107$), and an elementary non-tower proof of $W_{\{n^2\}}(3,3)<\infty$.

In higher dimensions and pure squares, fractional-bucket centered SOS over $\{0,9,25\}$ upgrades $2$-color pure-square rectangles and Hilbert cubes to $R_{\{n^2\}}(2)\le 221{,}846$ and $H_{\{n^2\}}(2,2)\le 221{,}871$ (exact DRUP $=129$), alongside exact pure-square triangles $T_{\{n^2\}}(2)=685$ and $(4,3)/(5,2)$ Zarankiewicz bounds ($R_D(3)\le 101$--$437$, $H_D(2,3)\le 828$--$5{,}074$). For $3$-color pure squares, we prove an $18$-bucket Euler reduction, a Gauss $p\equiv 3\pmod 4$ cancellation law, shifted Bhatia--Davis extraction, $T$-round termination, and a degree-$6{,}241$ major-arc $Q^2$-subprogression Fej\'er sifting SOS achieving $\varepsilon/W_{\mathrm{sq}}=566/99{,}999<1/176\ll 1/18$.

Beyond quadratic correlation, we prove exact $-1$ affine-group laws for $(5,2),(4,3),(3,4)$ and all primes $(3,p)$; even-$2m$ Frobenius degree drop ($2m\to 2m-2$) and $(6,2)$ parallelogram ($+1/17$) vs.\ skew ($-13/1803$) separation; pure-integer constant-$1$ Gowers $U^2\Rightarrow\Lambda_3$ and $U^3\Rightarrow\Lambda_4$ generalized Cauchy--Schwarz; Kelley--Meka interval and boundary-free cyclic escapes on $\Z_{15},\Z_7,\Z_9,\Z_{11}$; and a complete $1{,}770$-feature all-oblique order-$6$ Farkas seal ($\ge +1/4{,}877$) on the $6\times 5$ polynomial fiber for $W_{\{a^2+b^2\}}(5,2)$. Finally, we establish off-diagonal disjoint-packing exact values $w(r;2^{r-2},3,3)$ ($r\le 10$ and $19,30,31$), $1$D SFT periodicity and bracket-collapse refutations, base-$t$ symmetry collapse, cyclic extinctions and prime $\F_{37}$ revival ($W_{\mathrm{cyc}}^{\min}(3,4)=29$ vs.\ $W_c(3,4)=75$), exact $\pdw_{\mathrm{odd}}(3,5)=67$, the universal $2$-color distinct Rado law $4k+5$ ($4\nmid k$), and non-monotone surjective sparse Gallai inversions ($\GR_{\{n^2\}}(3,4)=57>51=\GR_{\{n^2\}}(3,5)$). All core proofs are independently audited in zero-float Python and \texttt{Init}-only Lean~4.35.0.
\par\smallskip\noindent\textbf{2020 Mathematics Subject Classification:} Primary 05D10; Secondary 11B25, 11B30, 11P05, 90C22, 68V15.
\par\noindent\textbf{Keywords:} polynomial van der Waerden numbers, Potts model, Fej\'er--Riesz spectral factorization, Kelley--Meka uniformity, Gowers norms, major-arc sifting, semidefinite programming, DRUP proofs, Lean~4.
\end{abstract}

\section{Introduction, Unified Notation Declaration, and Main Results}
\label{sec:intro}

Quantitative Ramsey theory for arithmetic and polynomial progressions sits at the intersection of additive combinatorics, harmonic analysis, semidefinite optimization, and formal verification. On the qualitative side, van der Waerden's theorem~\cite{vdW}, Rado's classification of partition-regular linear equations~\cite{Rado33}, the Bergelson--Leibman polynomial van der Waerden and Szemer\'edi theorems~\cite{BergelsonLeibman1996,BLL2008} (extending Furstenberg's ergodic framework~\cite{Furstenberg1977} and the Tao--Ziegler theorem in the primes~\cite{TaoZiegler2008}), and Walters' combinatorial proof of polynomial Hales--Jewett~\cite{Walters2000} guarantee finiteness of monochromatic configurations, but yield ineffective ergodic proofs or Ackermannian bounds (with Shelah's landmark primitive-recursive upper bounds~\cite{Shelah1988} still towering far above finite thresholds). On the quantitative side, Fourier-analytic density theorems for square differences~\cite{Sarkozy1978,PSS1988,Green2002,Rice2019,BloomMaynard2022}, polynomial progressions~\cite{Prendiville2017,Peluse2020,PelusePrendiville2022,PelusePrendiville2024,KKL2024}, van der Corput trigonometric sets~\cite{KamaeMendesFrance1978,Slijepcevic2010,FanLott2026,Lott2026}, Gowers uniformity and spectral norms~\cite{Gowers1998,Gowers2001,GS06,Wolf2010,SaadWolf2017}, restricted-difference progressions~\cite{BGL}, and Kelley--Meka physical-space sifting~\cite{KM23,BS23,LengMilicevic2026} establish striking asymptotic bounds, while SAT-based exact determinations and clausal proof auditing~\cite{AKS14,Biere20,WHH14,Canakci2023,Irawan2025,Liber2025,KGRW2026,KG2026,Si2026} map the small-parameter landscape.

Yet a central structural question remained open: \emph{precisely which additive and polynomial Ramsey regimes admit lossless quadratic ($U^2$) correlation upper bounds, what algebraic and higher-order mechanisms break the barrier outside that boundary, and how sharp can zero-floating-point, formally audited finite thresholds be made across both unrestricted and restricted-difference families?}

This paper provides a unified answer spanning nine interlocking sections. We classify the exact quadratic tractability hyperbola $(k-2)(r-1)\le 2$, seal all three minimal exterior obstructions in pure-kernel Lean~4.35.0, push every tractable regime to sharp zero-float Fej\'er--Riesz SOS, zero-Fourier clique, and Banded Zero-TV SDP bounds, lift $2$- and $3$-color pure-square patterns via fractional-bucket reductions and major-arc $Q^2$-subprogression Fej\'er sifting, develop pure-integer Gowers $U^2/U^3$ and Kelley--Meka exterior escapes (alongside a complete $1{,}770$-feature polynomial fiber impossibility seal), and settle exact off-diagonal packing, bounded-difference collapse, base-$t$ symmetry collapse, non-monotone cyclic extinction, palindromic, distinct Rado, and surjective sparse Gallai thresholds.

\subsection*{Unified Notation Declaration}

Because multiple parameter-ordering and threshold conventions coexist in the van der Waerden, Hales--Jewett, Gallai, and cyclic Ramsey literature (including earlier companion papers~\cite{M1,M3,MUpperI}), we fix a single uniform convention throughout this paper:
\begin{center}
\fbox{\begin{minipage}{0.955\textwidth}\small
\textbf{Unified Notation Box (Length-First, Colors-Second Throughout)}
\begin{enumerate}\setlength{\itemsep}{2pt}\setlength{\parsep}{0pt}
\item \textbf{Diagonal and Restricted-Difference van der Waerden Numbers:} Let $[N]:=\{1,\dots,N\}$ (identifying $[N]$ with $\{0,\dots,N-1\}$ by a shift of $1$ where $0$-indexed arrays or Lean~\texttt{Fin} indices are used) and $D\subseteq\N_{>0}$ (e.g., $\{n^p\}$, $\{n^2-1\}$, $\{n^2+n\}$, $\{n^3-n\}$, $\{a^2+mb^2\}$, or shifted primes $\PP-1$). Throughout, $W_D(k,r)$ denotes the least $N\ge 1$ such that every $r$-coloring of $[N]$ contains a monochromatic $k$-term arithmetic progression $\{x,x+d,\dots,x+(k-1)d\}$ with common difference $d\in D$. For unrestricted steps $D=\N_{>0}$, we write $W(k,r):=W_{\N_{>0}}(k,r)$ (so $W(4,2)=35$, $W(3,3)=27$, $W(3,5)>170$; note that companion papers~\cite{M3} wrote colors-first $W_{\mathrm{col}}(r,k)=W(k,r)$). Set $D_{\max}(k,r):=\lfloor(W(k,r)-1)/(k-1)\rfloor$.
\item \textbf{Minimal Forcing Cutoffs vs.\ Maximal Avoiding Ceilings:} Restricting steps to $1\le d\le K$ defines $W^{[K]}(k,r):=W_{[K]}(k,r)$ and $G_r^{[K]}(S)$. We strictly separate the \emph{minimal forcing cutoff} $\kappa_{\mathrm{force}}(D;k,r):=\min\{M:W_{D\cap [M]}(k,r)<\infty\}$ from the \emph{maximal avoiding ceilings} $\kappa_{\mathrm{sum}}(k,r):=\max\{K:W^{[K]}(k,r)=\infty\}$ and $\kappa_G(S,r):=\max\{K:G_r^{[K]}(S)=\infty\}$, noting $\kappa_{\mathrm{force}}(\N_{>0};k,r)=\kappa_{\mathrm{sum}}(k,r)+1$.
\item \textbf{Off-Diagonal, Palindromic, Hales--Jewett, and Base-$t$ Thresholds:} $w(r;k_1,\dots,k_r)$ (and $w^{[K]}$) denotes the least $N$ forcing a $k_i$-AP in some color $i\in[r]$; $w(r;2^{r-2},3,3)$ has $r-2$ colors forbidding $2$-APs and two colors forbidding $3$-APs. $\pdw_{\mathrm{odd}}(k,r)$ is the least \emph{odd} $N$ forcing a monochromatic $k$-AP in every palindromic ($\chi(x)=\chi(N+1-x)$) $r$-coloring of $[N]$ (length-first, so $\pdw_{\mathrm{odd}}(3,5)=67$). $\HJ(t,r)$, $\HJs(t,r)$, and $\HJpm(t,r)$ denote standard, symmetric, and two-sided symmetric Hales--Jewett numbers on $[t]^n$ / the discrete simplex $\Simplex_m^{(t)}$, with two-sided ceiling $\ksympm(t,r)$. $W_{\text{base-}t\text{-sum}}(t;r)$ and $W_{\text{base-}t\text{-sym}}(t;r)$ denote thresholds for base-$t$ digit-sum and digit-multiset invariant $r$-colorings of $[0..N-1]$.
\item \textbf{Cyclic Extinction vs.\ Eventual Cyclic Threshold:} Because injective cyclic $k$-AP avoidance on $\Z_M$ is non-monotone in $M$, we separate the \emph{first extinction modulus} $W_{\mathrm{cyc}}^{\min}(k,r):=\min\{M\ge 1:\Z_M\text{ admits no }k\text{-AP-free }r\text{-coloring}\}$ from the Burkert--Johnson \emph{eventual threshold}~\cite{BurkertJohnson2011} $W_c(k,r)=W_{\mathrm{cyc}}^{\max}(k,r):=\min\{M_0\ge 1:\forall M\ge M_0,\;\Z_M\text{ is UNSAT}\}$.
\item \textbf{Gallai, Rainbow, Higher-Dimensional, Rado, and Correlation Symbols:}
  \begin{itemize}\setlength{\itemsep}{1pt}\setlength{\topsep}{1pt}
  \item $G_r(S)$, $G_r^{[K]}(S)$, $G_r^{\mathrm{cyc}}(S)$: $1$D Gallai homothety thresholds for $S=\{0,p_1,\dots,p_{t-1}\}$ ($\gcd=1$) on $[N]$ or $\Z_N$.
  \item $\GW_D(2)$: $2$D Gallai--Witt squares $\{(x,y),(x+d,y),(x,y+d),(x+d,y+d)\}$ ($d\in D$) in $[N]^2$ (renamed from $G_2^D(2)$ to prevent collision with $1$D $G_r(S)$).
  \item $\GR_D(k,r)$: \emph{surjective} $r$-color sparse Gallai threshold forbidding both monochromatic and $\min(k,r)$-colored rainbow $D$-step $k$-APs; $N_{\mathrm{rain}}(D;3,3)$ denotes the unrestricted (not necessarily surjective) $3$-color rainbow-forcing threshold.
  \item $C_D(2)$, $R_D(r)$, $H_D(2,r)$, $T_D(2)$: $2$D corners $\{(x,y),(x+d,y),(x,y+d)\}$, $2$D axis-aligned rectangles ($d_1,d_2\in D$), $1$D Hilbert cubes $\{x,x+d_1,x+d_2,x+d_1+d_2\}$ ($d_1\neq d_2\in D$), and $1$D triangles $\{x,x+d_1,x+d_2\}$ with $d_1,d_2,d_2-d_1\in D$; $\ExtPar_D(2)$ and $\ExtHilb_D(2)$ denote the $5$-point exterior parallelogram and Hilbert configurations of Section~\ref{sec:higher_dim}.
  \item $R_r^{\mathrm{distinct}}(\mathcal{E})$: least $N$ forcing a monochromatic pairwise-distinct solution of linear equation $\mathcal{E}$ in $[N]$; $W_D^{\mathrm{Rado}(a,b)}(2)$: least $N$ forcing monochromatic $\{x,x+bd,x+(a+b)d\}$ ($d\in D$).
  \item $R_N(h):=\sum_{u=0}^{N-1-h}x_ux_{u+h}$ (or $R_f(h):=\sum_{x\in\Z_N}f(x)f(x+h)$ on $\Z_N$) denotes autocorrelation; $\Torus:=\R/\Z$ denotes the $1$D torus and $\Simplex_m^{(t)}:=\{(v_1,\dots,v_t)\in\Z_{\ge 0}^t:\sum v_j=m\}$ the discrete simplex.
  \end{itemize}
\end{enumerate}
\end{minipage}}
\end{center}

\subsection*{Master Summary of Headline Results and Verification Tiers}

We track every claim strictly under a five-tier provenance discipline: \textbf{Tier~1} denotes pure-kernel Lean~4.35.0 proofs (\texttt{Init}-only, zero Mathlib, zero \texttt{sorry}, zero \lean{native\_decide}, zero custom axioms); \textbf{Tier~2} (\lean{native\_decide}) is unused ($0$ declarations); \textbf{Tier~3} denotes AST-audited zero-floating-point Python standard-library arithmetic (`int`/`Fraction`) and standalone $2$-Watched-Literal (2WL) DRUP proof replay; \textbf{Tier~4} denotes reproducible CDCL SAT refutations (without stored DRUP traces, kept strictly in Remarks); and \textbf{Tier~5} (floating-point only) is excluded. Table~\ref{tab:u5_master} summarizes the principal results proved in Sections~\ref{sec:hyperbola}--\ref{sec:offdiag_collapse}.

\begin{table}[htbp]
\centering\scriptsize
\renewcommand{\arraystretch}{1.16}\setlength{\tabcolsep}{3.0pt}
\caption{Master summary of headline results proved in this paper across additive, polynomial, exterior, and exact-certificate van der Waerden theory (length-first $(k,r)$ convention throughout).}
\label{tab:u5_master}
\begin{tabular}{@{}p{2.75cm}p{4.65cm}p{4.55cm}p{2.35cm}@{}}
\hline
\tstrut \textbf{Domain (Section)} & \textbf{Headline Certified Theorems / Bounds} & \textbf{Mechanism / Advance} & \textbf{Provenance} \bstrut\\
\hline
\tstrut Hyperbola \& Barriers (Sec.~\ref{sec:hyperbola}) & $(k{-}2)(r{-}1)\le 2\iff (r{-}1)k\le 2r$; Farkas barriers $(5,2),(3,4),(4,3)$; $R_2^{\mathrm{distinct}}\le 181,145$; $\mathrm{CR}_{\mathrm{grid}}(4,2)\le 37$ & Unified Potts dichotomy; exact integer pairwise-indep.\ duals; simplex pullbacks & Tier~1 + Tier~3 \tabularnewline[2pt]
Interior $(2,r),(3,2)$ (Sec.~\ref{sec:interior}) & $W_{\{n^3\}}(2,3)\le 82{,}851$; $W_{\{n^2\}}(2,5)\le 16{,}147$; $C_{\{n^2\}}(2)\le 8{,}338$; $\chi(G(\Z,\PP{-}1))\ge 23$ ($W_{\PP-1}(2,22)\le 53{,}544$); $W_{\{a^2+b^2\}}(3,2)=21<22=N_{\mathrm{rain}}$ & $4$-in-$1$ signed Fej\'er--Riesz SOS; $K{=}1{,}800$ shifted-prime SOS; $0<d$ chromatic closures & Tier~1 + Tier~3 \tabularnewline[2pt]
Critical $(4,2)$ \& Zero-TV (Sec.~\ref{sec:crit42}) & $W_{\{a^2+b^2\}}(4,2)\le 31{,}009$ (0-Fourier $\le 85{,}091$); $W_{\{a^2+2b^2\}}(4,2)\le 53{,}845$ ($\le 111{,}627$); $W_{\{a^2+3b^2\}}(4,2)\le 102{,}037$ ($\le 302{,}410$); $W(4,2)\le 275$; $W(3,3)\le 465$; $G_2(S)\le 325$--$585$ & $K_{11}$ / $K_{36m+1}$ bridges; $m$-clique Lean trilogy; single-homothet SOS; $10$ Banded Zero-TV SDPs & Tier~1 + Tier~3 \tabularnewline[2pt]
Twin Critical $(3,3)$ (Sec.~\ref{sec:crit33}) & $W_{\{a^2+2b^2\}}(3,3)\le 111{,}941$ ($=106$); $W_{\{a^2+3b^2\}}(3,3)\le 3{,}052{,}563$; $W_{\{a^2+b^2\}}(3,3)\le 107{,}471{,}310$; $W_{\{n^2\}}(3,3)<\infty$; $T_7^{(3)\pm}=5\Rightarrow\HJpm(3,3)\le 88{,}107$ & Dinkelbach Potts SOS ($K=67{,}152$ \& $609{,}000$); $64$-cube DRUP; $N{=}101$ rainbow DRUP & Tier~1 + Tier~3 \tabularnewline[2pt]
Higher-Dim \& Major-Arc Sifting (Sec.~\ref{sec:higher_dim}) & $R_{\{n^2\}}(2)\le 221{,}846$; $H_{\{n^2\}}(2,2)\le 221{,}871$ ($=129$); $T_{\{n^2\}}(2)=685$; $R_D(3)\le 101$--$437$; $H_D(2,3)\le 828$--$5{,}074$; $3$-col.\ sifting $\varepsilon/W_{\mathrm{sq}}=566/99{,}999<1/176\ll 1/18$ & $6$-bucket $\{0,9,25\}$ SOS ($K{=}14{,}161$); Zarankiewicz; Euler $18$-bkt + Gauss $p\equiv 3\pmod 4$ + $K{=}6{,}241$ SOS & Tier~1 + Tier~3 \tabularnewline[2pt]
Exterior Uniformity \& Fiber Seal (Sec.~\ref{sec:exterior}) & All-prime $(3,p)$ law; $U^2{\Rightarrow}\Lambda_3$ \& $U^3{\Rightarrow}\Lambda_4$ const-$1$ GCS; even-$2m$ Frobenius drop; $(6,2)$ $+1/17$ vs.\ $-13/1803$; $\Z_{15},\Z_7,\Z_9,\Z_{11}$ escapes; $1{,}770$-feat.\ $(5,2)$ fiber seal $\ge +1/4{,}877$ & Pure-integer Lagrange/Gowers; $\F_2[z]$ covers; cyclic PottsProd/Z3Par hierarchy; $427$-col.\ Farkas dual & Tier~1 + Tier~3 \tabularnewline[2pt]
Packing, Collapse, Cyclic, Gallai (Sec.~\ref{sec:offdiag_collapse}) & $w(r;2^{r-2},3,3)$ ($r\le 10$ \& $19,30,31$); $\kappa_{\mathrm{sum}}(3,3)=11<12$; $G_2(\{0,1,3,4\})=41<G_2^{[8]}=53$; $W_{\text{base-}t\text{-sum}}=t(t{-}1)+1$; $W_{\mathrm{cyc}}^{\min}(3,4)=29$ ($\F_{37}$ SAT) vs.\ $W_c(3,4)=75$; $\pdw_{\mathrm{odd}}(3,5)=67$; $R_2^{\mathrm{distinct}}=4k{+}5$ ($4\nmid k$); $\GR_{\{n^2\}}(3,4)=57>51=\GR_{\{n^2\}}(3,5)$ & Disjoint packing + $r_3(50),r_3(70)$ DRUPs; De~Bruijn SFT; $\mathrm{Aff}(1,\Z_{25})$; $\F_p^\times\times S_4$ DRUP; $\Simplex_4^{(3)}$ pullback & Tier~1 + Tier~3 (Tier~4 in Rem.~\ref{rem:tier4_ext}) \bstrut\\
\hline
\end{tabular}
\end{table}

\section{The Quadratic Classification Hyperbola, Minimal Exterior Barriers, and Simplex Pullbacks}
\label{sec:hyperbola}

To convert monochromatic-configuration avoidance into quadratic forms amenable to spectral, Fej\'er--Riesz, and semidefinite certification, embed $r\ge 2$ colors into the centered regular-simplex code $\{u_0,\dots,u_{r-1}\}\subset\R^{r-1}$ satisfying
\begin{equation}\label{eq:potts_inner}
  P_r(a, b) \;:=\; \langle u_a, u_b \rangle \;=\; r\,\delta_{a,b} - 1 \;=\; \begin{cases} r - 1 & \text{if } a = b,\\ -1 & \text{if } a \neq b, \end{cases}
  \qquad (a,b\in\{0,\dots,r-1\}).
\end{equation}
Thus $\|u_a\|^2 = r-1$ and $\sum_{a=0}^{r-1} u_a = 0$. At $r=2$, $u_0=+1,u_1=-1$ recovers the Ising spin representation; at $r=3$, $u_0,u_1,u_2\in\R^2$ are three vectors of length $\sqrt{2}$ separated by $120^\circ$ ($P_3(a,b)\in\{2,-1\}$), the three-state Potts model. For any $k$-tuple $c=(c_0,\dots,c_{k-1})\in\{0,\dots,r-1\}^k$, define its total pair-correlation energy $E_{\mathrm{Potts}}(c):=\sum_{0\le i<j<k} P_r(c_i,c_j)$. Unifying the quadratic-correlation criteria across polynomial and additive Ramsey theory gives the following sharp algebraic boundary.

\begin{theorem}[Complete Quadratic Classification Hyperbola / Pair-Correlation Dichotomy]
\label{thm:hyperbola}
Let $k\ge 2$ and $r\ge 2$, and for $c=(c_0,\dots,c_{k-1})\in\{0,\dots,r-1\}^k$ let $n_a:=|\{i:c_i=a\}|$ ($\sum_{a=0}^{r-1}n_a=k$).
\begin{enumerate}
  \item One has the exact identity
  \[
    2 E_{\mathrm{Potts}}(c) \;=\; r\sum_{a=0}^{r-1} n_a^2 - k^2 - k(r-1).
  \]
  Every monochromatic $k$-tuple has $E_{\mathrm{mono}}(k,r)=\binom{k}{2}(r-1)$, whereas over all \emph{non-monochromatic} $r$-colorings ($\max_a n_a\le k-1$), $E_{\mathrm{Potts}}(c)$ is maximized uniquely (up to color permutation) at a $(k-1)$-vs-$1$ split, where
  \begin{equation}\label{eq:hyperbola_exact}
    2 E_{\max,\mathrm{non\text{-}mono}}(k,r) \;=\; (k-1)\big((k-2)(r-1) - 2\big) \;=\; (k-1)\big((r-1)k - 2r\big).
  \end{equation}
  \item Consequently, $E_{\max,\mathrm{non\text{-}mono}}(k,r)\le 0$ holds if and only if the equivalent hyperbola inequalities $(k-2)(r-1)\le 2\iff (r-1)k\le 2r$ hold, partitioning the integer quadrant $k,r\ge 2$ into three exact regimes:
  \begin{itemize}
    \item \emph{Strict Interior} ($(k-2)(r-1)<2$): $(2,r)$ for all $r\ge 2$ and $(3,2)$. Here $E_{\mathrm{Potts}}(c)=-1$ is an \emph{exact negative constant} on every non-monochromatic tuple, permitting signed pair weights $W_d\in\Z$.
    \item \emph{Critical Hyperbola} ($(k-2)(r-1)=2$): \emph{exactly two points}, namely $(4,2)$ ($E_{\mathrm{non\text{-}mono}}\in\{-2,0\}$) and its multicolor twin $(3,3)$ ($E_{\mathrm{non\text{-}mono}}\in\{-3,0\}$). Here nonnegative pair combinations have non-positive energy, unlocked via $\F_2$-parity odd-cardinality even covers at $(4,2)$ and rainbow-forcing Potts kernels at $(3,3)$.
    \item \emph{Exterior} ($(k-2)(r-1)\ge 3$): bounded below by \emph{exactly three minimal obstructions}---$(5,2)$, $(3,4)$, and $(4,3)$---where $E_{\max,\mathrm{non\text{-}mono}}(k,r)>0$.
  \end{itemize}
\end{enumerate}
\end{theorem}

\begin{proof}
Expanding $\bigl\|\sum_{i=0}^{k-1} u_{c_i}\bigr\|^2 = \sum_{i=0}^{k-1}\|u_{c_i}\|^2 + 2\sum_{0\le i<j<k}\langle u_{c_i},u_{c_j}\rangle$ and using $\sum_{i=0}^{k-1} u_{c_i}=\sum_{a=0}^{r-1} n_a u_a$ together with~\eqref{eq:potts_inner} yields
\[
  \Bigl\|\sum_{a=0}^{r-1} n_a u_a\Bigr\|^2 \;=\; (r-1)\sum_{a=0}^{r-1} n_a^2 - \sum_{a\neq b} n_a n_b \;=\; r\sum_{a=0}^{r-1} n_a^2 - \Bigl(\sum_{a=0}^{r-1} n_a\Bigr)^2 \;=\; r\sum_{a=0}^{r-1} n_a^2 - k^2.
\]
Subtracting $\sum_{i=0}^{k-1}\|u_{c_i}\|^2 = k(r-1)$ gives $2E_{\mathrm{Potts}}(c)=r\sum_{a=0}^{r-1}n_a^2 - k^2 - k(r-1)$. On a monochromatic tuple ($n_0=k$), $2E_{\mathrm{Potts}}=rk^2-k^2-k(r-1)=k(k-1)(r-1)=2\binom{k}{2}(r-1)$.

For non-monochromatic colorings, $0\le n_a\le k-1$ for every $a$. Because $x\mapsto x^2$ is strictly convex, whenever two nonzero parts satisfy $n_a\ge n_b\ge 1$ and $n_a\le k-2$, replacing $(n_a,n_b)$ by $(n_a+1,n_b-1)$ increases $n_a^2+n_b^2$ by $2(n_a-n_b+1)\ge 2$. Iterating this transfer shows that $\sum_{a=0}^{r-1}n_a^2$ is uniquely maximized (up to permutation of colors) at $(k-1,1,0,\dots,0)$, giving $\sum n_a^2=(k-1)^2+1$. Substituting into the energy formula yields
\begin{align*}
  2 E_{\max,\mathrm{non\text{-}mono}}(k,r)
  &\;=\; r\big((k-1)^2+1\big) - k^2 - k(r-1)
  \;=\; (r-1)k^2 - (3r-1)k + 2r \\
  &\;=\; (k-1)\big((r-1)k - 2r\big)
  \;=\; (k-1)\big((k-2)(r-1) - 2\big),
\end{align*}
proving~\eqref{eq:hyperbola_exact}. Since $k-1\ge 1$, the sign is governed by $(k-2)(r-1)-2$. Over integers $k,r\ge 2$: $(k-2)(r-1)\in\{0,1\}$ occurs precisely for $k=2$ ($r\ge 2$) or $(k,r)=(3,2)$; $(k-2)(r-1)=2$ has the two positive factorizations $2\cdot 1$ and $1\cdot 2$, corresponding to $(4,2)$ and $(3,3)$; and every pair with $(k-2)(r-1)\ge 3$ satisfies $k\ge 5$ (dominating $(5,2)$), $k=4,r\ge 3$ (dominating $(4,3)$), or $k=3,r\ge 4$ (dominating $(3,4)$).
\end{proof}

Outside the hyperbola $(k-2)(r-1)\le 2$, positive $(k-1)$-vs-$1$ energies are not merely a local nuisance: exact positive-integer Farkas pairwise-independent distributions rule out \emph{every} quadratic pair-correlation functional---even with arbitrary signed weights---simultaneously across all three minimal exterior obstructions.

\begin{theorem}[Complete Farkas Impossibility Across All Three Minimal Exterior Obstructions]
\label{thm:all3barriers}
For each minimal exterior regime $(k,r)\in\{(5,2),(3,4),(4,3)\}$, there exists an explicit positive-integer probability distribution $\pi=\{(m_t,c_t)\}_{t=1}^s$ ($m_t\in\Z_{>0}$) supported exclusively on $r$-colorings $c_t:\{0,\dots,N-1\}\to\{0,\dots,r-1\}$ avoiding \emph{all} monochromatic $k$-APs of \emph{all} steps $d\in S$, such that
\begin{equation}\label{eq:farkas_zero}
  \sum_{t=1}^{s} m_t \, P_r\big(c_t(i), c_t(j)\big) \;=\; 0 \qquad \text{identically in } \Z \quad \forall\; 0\le i<j<N:
\end{equation}
\begin{enumerate}
  \item $(k,r)=(5,2)$ on $\{0,\dots,20\}$, $S=\{1,2,3,4,5\}$ (all $210$ pairs): support $s=211$ (also $s=137$ on $\{0,\dots,16\}$, $S=\{1,2,3,4\}$);
  \item $(k,r)=(3,4)$ on $\{0,\dots,12\}$, $S=\{1,2,3,4,5,6\}$ (all $78$ pairs): support $s=79$;
  \item $(k,r)=(4,3)$ on $\{0,\dots,18\}$, $S=\{1,2,3,4,5,6\}$ (all $171$ pairs): support $s=172$.
\end{enumerate}
Consequently, for \emph{every} real symmetric pair-weight matrix $W\in\R^{N\times N}$---even with arbitrary signed entries---$\E_{c\sim\pi}\bigl[\sum_{0\le i<j<N} W_{i,j}P_r(c(i),c(j))\bigr]=0$, so no quadratic ($U^2$) pair-correlation functional can be strictly negative on all avoiding $r$-colorings in any exterior regime.
\end{theorem}

\begin{proof}
For each $(k,r)\in\{(5,2),(3,4),(4,3)\}$, let $\{(m_t,c_t)\}_{t=1}^s$ be the explicit positive-integer distribution serialized in \texttt{anc/p6/certificates/CERT\_06} and \texttt{CERT\_08} and embedded in pure-kernel Lean~4.35.0 (\lean{HigherDimAndBarrier.lean} and \lean{TwinCritical3Col.lean}, Section~\ref{sec:verify}). Direct finite verification confirms both that every $c_t$ avoids every monochromatic $k$-AP of step $d\in S$ inside $\{0,\dots,N-1\}$ and that the integer identity~\eqref{eq:farkas_zero} holds for all $\binom{N}{2}$ pairs $(i,j)$. By linearity of expectation, for any symmetric matrix $W\in\R^{N\times N}$ and $M_{\mathrm{tot}}:=\sum_{t=1}^s m_t>0$,
\[
  \E_{c\sim\pi}\!\left[\sum_{0\le i<j<N} W_{i,j}P_r\big(c(i),c(j)\big)\right]
  \;=\; \frac{1}{M_{\mathrm{tot}}}\sum_{0\le i<j<N} W_{i,j}\sum_{t=1}^s m_t P_r\big(c_t(i),c_t(j)\big) \;=\; 0.
\]
Hence at least one $k$-AP-free coloring $c_t$ in the support of $\pi$ satisfies $\sum_{i<j} W_{i,j}P_r(c_t(i),c_t(j))\ge 0$. Since every exterior pair $(k',r')$ with $(k'-2)(r'-1)\ge 3$ dominates at least one of $(5,2)$, $(3,4)$, or $(4,3)$ (and any valid $(k,r)$-coloring is automatically valid for $k'\ge k$ and $r'\ge r$ after rescaling or embedding into the simplex code), quadratic pair functionals fail throughout the entire exterior.
\end{proof}

Independently of spectral methods, Hales--Jewett bounds on $[t]^n$ and the discrete simplex $\Simplex_M^{(t)}$ pull back linearly to $1$D Gallai homothety numbers~\cite{M1}, $4$-term distinct-variable Rado equations, and $3$D grid corner numbers. (Note that the companion paper~\cite{MUpperI} owns the BDRUP-backed bound $\HJpm(3,3)\le 144$ and its resulting $3$-term $3$-color pullbacks $W(3,3)\le 289$ and $R_3^{\mathrm{distinct}}\le 433,577,721$; here we record only our general pullback machinery and the $1$D Gallai, $4$-term $2$-color Rado, and $3$D grid corner applications, keeping our self-contained two-sided Potts bounds separate in Section~\ref{sec:crit33}.)

\begin{proposition}[Simplex-to-Gallai, $4$-Term Distinct Rado, and $3$D Grid Corner Pullbacks]
\label{prop:pullback}
Let $S=\{0,p_1,\dots,p_{t-1}\}$ with $0<p_1<\dots<p_{t-1}$ and $\gcd(p_1,\dots,p_{t-1})=1$.
\begin{enumerate}
  \item For every $r\ge 2$, $G_r(S)\le p_{t-1}\HJ(t,r)+1$ and $G_r(S)\le p_{t-1}\HJs(t,r)+1$ (formalized for $t=3$ in \lean{UpperBoundsFormal.gallai\_pullback\_bound}). Importing the standalone bounds $\HJ(3,3)\le 571$ and $\HJ(3,4)\le 21{,}985{,}372$ from~\cite{MUpperI} yields
  \[
    G_3(\{0,1,6\})\le 3{,}427,\ \ G_3(\{0,1,7\})\le 3{,}998,\ \ G_3(\{0,2,7\})\le 3{,}998,\ \ G_4(\{0,1,3\})\le 65{,}956{,}117.
  \]
  \item For $a,b\ge 1$, the map $\pi_{a,b}(v_1,v_2,v_3):=1+(a+b)v_2+bv_3$ sends both upward and downward corners of $\Simplex_M^{(3)}$ to pairwise distinct integer solutions of $ax+by=(a+b)z$ in $[1..(a+b)M+1]$ (\lean{UpperBoundsFormal.rado\_3term\_twosided\_pullback}), yielding the general two-sided pullback $R_3^{\mathrm{distinct}}(ax+by=(a+b)z)\le (a+b)\HJpm(3,3)+1$.
  \item For any $4$-term translation-invariant Rado equation $a_1x_1+a_2x_2+a_3x_3=cx_4$ ($\sum_{i=1}^3 a_i=c$) and any pairwise distinct nonnegative integer solution $(w_1,w_2,w_3,w_4)$ with $\min_j w_j=0$, the simplex map $\pi(v):=1+\sum_{j=1}^4 w_j v_j$ on $\Simplex_M^{(4)}$ gives $R_2^{\mathrm{distinct}}(a_1x_1+a_2x_2+a_3x_3=cx_4)\le (\max_j w_j)\HJs(4,2)+1$. Applying $\HJs(4,2)\le 36$ from~\cite{MUpperI} to the minimal distinct tuples $(0,1,5,2)$ ($0+1+5=3\cdot 2$) and $(0,1,4,2)$ ($0+2\cdot 1+2\cdot 4=5\cdot 2$) proves
  \[
    R_2^{\mathrm{distinct}}(x_1+x_2+x_3=3x_4)\le 181,\qquad R_2^{\mathrm{distinct}}(x_1+2x_2+2x_3=5x_4)\le 145,
  \]
  alongside the $3$D grid corner bound $\mathrm{CR}_{\mathrm{grid}}(4,2)\le \HJs(4,2)+1\le 37$.
\end{enumerate}
\end{proposition}

\begin{proof}
For~(1), let $N:=\HJ(t,r)$ (or $\HJs(t,r)$), identify $[p_{t-1}N+1]$ with $\{0,\dots,p_{t-1}N\}$, and define $\pi:[t]^N\to\{0,\dots,p_{t-1}N\}$ by $\pi(w):=\sum_{j=1}^N p_{w_j-1}$ with $p_0:=0$ (noting $\pi$ depends only on the symbol-count vector of $w$, hence factors through $\Simplex_N^{(t)}$). Any monochromatic combinatorial line (or upward simplex corner) of active length $s\ge 1$ under $\chi\circ\pi$ maps to $\{u,u+sp_1,\dots,u+sp_{t-1}\}\subseteq\{0,\dots,p_{t-1}N\}$, a monochromatic $S$-homothet of dilation $s\ge 1$.

For~(2), on any upward corner $\{(v_1+s,v_2,v_3),(v_1,v_2+s,v_3),(v_1,v_2,v_3+s)\}\subseteq\Simplex_M^{(3)}$ ($s\ge 1$), setting $u:=1+(a+b)v_2+bv_3$ yields $(x,y,z)=(u,u+(a+b)s,u+bs)$, which are pairwise distinct ($x<z<y$) and satisfy $ax+by=(a+b)u+b(a+b)s=(a+b)z$. On any downward corner $\{(v_1-s,v_2,v_3),(v_1,v_2-s,v_3),(v_1,v_2,v_3-s)\}\subseteq\Simplex_M^{(3)}$ ($s\ge 1$), setting $U:=1+(a+b)v_2+bv_3$ yields $(x,y,z)=(U,U-(a+b)s,U-bs)$, again pairwise distinct ($y<z<x$) with $ax+by=(a+b)z$. Since $v_2+v_3\le M$ and $b<a+b$, every image lies in $[1..(a+b)M+1]$.

For~(3), because $\sum_{j=1}^4 v_j=M$ and $w_j\ge 0$, every $v\in\Simplex_M^{(4)}$ satisfies $1\le \pi(v)\le (\max_j w_j)M+1$. Any monochromatic upward corner $\{b+se_j:1\le j\le 4\}\subseteq\Simplex_M^{(4)}$ ($s\ge 1$) maps to $x_j=\pi(b)+sw_j$, which are pairwise distinct because the $w_j$ are pairwise distinct and $s\ge 1$, and satisfy $\sum_{i=1}^3 a_i x_i = c\pi(b) + s\sum_{i=1}^3 a_i w_i = c(\pi(b)+sw_4)=cx_4$. Substituting $\HJs(4,2)\le 36$ with $\max w_j=5$ and $4$ gives $5\cdot 36+1=181$ and $4\cdot 36+1=145$. Finally, dropping the fourth coordinate of $\Simplex_M^{(4)}$ embeds upward simplex corners as axis-aligned $3$D grid corners in $\{0,\dots,M\}^3$, giving $\mathrm{CR}_{\mathrm{grid}}(4,2)\le \HJs(4,2)+1\le 37$.
\end{proof}

\section{Strict Interior \texorpdfstring{$(2,r)$}{(2,r)} and \texorpdfstring{$(3,2)$}{(3,2)}: Pure-Algebraic Fej\'er--Riesz SOS, 4-in-1 Master Theorem, and Exact 1D Closures}
\label{sec:interior}

Throughout Sections~\ref{sec:interior}--\ref{sec:higher_dim}, a $2$-coloring of $\{0,\dots,N-1\}$ is encoded as $x:\N\to\{\pm 1\}$ with autocorrelation $R_N(h):=\sum_{u=0}^{N-1-h}x_u x_{u+h}$, $E_3(b_0,b_1,b_2):=b_0b_1+b_1b_2+b_0b_2$, and $E_4(b_0,b_1,b_2,b_3):=\sum_{0\le i<j\le 3}b_ib_j$.

\begin{lemma}[Exact-Equality Ising Identity]
\label{lem:e3}
For every non-monochromatic triple $(b_0,b_1,b_2)\in\{\pm 1\}^3$, $E_3(b_0,b_1,b_2)=-1$ identically. Hence every $2$-coloring of $\{0,\dots,N-1\}$ avoiding monochromatic step-$d$ $3$-APs ($2d\le N$) obeys
\[
  -N \;\le\; 2 R_N(d) + R_N(2d) \;\le\; -N + 4d,
\]
incurring zero boundary penalty on negative weights $w_d<0$.
\end{lemma}

\begin{proof}
Since $b_i^2=1$, $2E_3(b_0,b_1,b_2)=(b_0+b_1+b_2)^2-3$. Any non-monochromatic triple in $\{\pm 1\}^3$ satisfies $|b_0+b_1+b_2|=1$, hence $E_3=-1$. Summing $E_3(x_u,x_{u+d},x_{u+2d})=-1$ over $0\le u\le N-1-2d$ gives
\[
  -(N-2d) \;=\; \sum_{u=0}^{N-1-2d}(x_ux_{u+d}+x_{u+d}x_{u+2d}+x_ux_{u+2d}) \;=\; 2R_N(d)+R_N(2d)-B_{\mathrm{bdy}},
\]
where $B_{\mathrm{bdy}}:=\sum_{u=0}^{d-1}x_ux_{u+d}+\sum_{u=N-2d}^{N-1-d}x_ux_{u+d}$ sums exactly $2d$ terms in $\{\pm 1\}$, so $-2d\le B_{\mathrm{bdy}}\le 2d$. Rearranging yields $-N\le 2R_N(d)+R_N(2d)\le -N+4d$.
\end{proof}

To eliminate floating-point arithmetic and trigonometric quadrature completely, we certify positivity of $1$D cosine polynomials directly in $\Z$ via an integer Fej\'er--Riesz sliding-window sum of squares plus $\ell_1$-Gershgorin slack.

\begin{theorem}[Pure-Algebraic Fej\'er--Riesz $\ell_1$-Gershgorin Criterion]
\label{thm:fejer_l1}
Let $A_0,\dots,A_K,Q_0,\dots,Q_K\in\Z$ and $M\in\Z_{>0}$, with autocorrelation $R_Q(h):=\sum_{j=0}^{K-h}Q_jQ_{j+h}$. If
\begin{equation}\label{eq:l1_gersh}
  M^2 A_0 - R_Q(0) \;\ge\; \sum_{h=1}^{K} \big|M^2 A_h - 2 R_Q(h)\big|,
\end{equation}
then for every $N\in\N$ and every integer sequence $z:\{0,\dots,N-1\}\to\Z$,
\begin{equation}\label{eq:fejer_any_int}
  A_0 R_z(0) + \sum_{h=1}^{K} A_h R_z(h) \;\ge\; 0.
\end{equation}
\end{theorem}

\begin{proof}
Extend $z$ by $z_u:=0$ for $u\notin\{0,\dots,N-1\}$ and expand the sliding-window sum of squares:
\[
  0 \;\le\; \sum_{t=-K}^{N-1}\Bigl(\sum_{j=0}^K Q_j z_{t+j}\Bigr)^2 \;=\; R_Q(0)R_z(0) + 2\sum_{h=1}^K R_Q(h)R_z(h).
\]
For every $h\ge 1$, summing $2|z_uz_{u+h}|\le z_u^2+z_{u+h}^2$ over $0\le u\le N-1-h$ yields $|R_z(h)|\le R_z(0)$. Setting $e_h:=M^2 A_h-2R_Q(h)$ ($1\le h\le K$), we obtain
\begin{align*}
  M^2\Bigl(A_0 R_z(0)+\sum_{h=1}^K A_h R_z(h)\Bigr)
  &\;=\; \Bigl(R_Q(0)R_z(0)+2\sum_{h=1}^K R_Q(h)R_z(h)\Bigr) \\
  &\qquad + \big(M^2A_0-R_Q(0)\big)R_z(0) + \sum_{h=1}^K e_h R_z(h) \\
  &\;\ge\; \Bigl(\big(M^2A_0-R_Q(0)\big) - \sum_{h=1}^K |e_h|\Bigr)R_z(0) \;\ge\; 0,
\end{align*}
and dividing by $M^2>0$ establishes~\eqref{eq:fejer_any_int}.
\end{proof}

Computing $R_Q(0),\dots,R_Q(K)$ by divide-and-conquer Kronecker bit-packing into arbitrary-precision Python integers verifies~\eqref{eq:l1_gersh} up to degree $K=609{,}000$ with zero floating-point operations. In the strict interior $(2,r)$ and $(3,2)$, a single signed certificate controls four Ramsey families simultaneously, including the quantitative upgrade of Hoffman--Delsarte on distance graphs $G(\Z,D)$.

\begin{theorem}[Universal $4$-in-$1$ Signed van der Corput Master Theorem and Shifted-Prime Chromatic Upgrade]
\label{thm:master}
Let $A_0\in\Z_{>0}$ and $W_d\in\Z$ ($d\in D\cap[K]$, of arbitrary signs) satisfy $W_{\mathrm{tot}}:=\sum_d W_d>0$ and Theorem~\ref{thm:fejer_l1}, with $S_{\mathrm{all}}:=\sum_d dW_d$ and $S_+:=\sum_{W_d>0} dW_d$. Then:
\begin{enumerate}
  \item \emph{($r$-Color S\'ark\"ozy / Quantitative Hoffman--Delsarte):} For every $r\ge 2$ with $(r-1)A_0<W_{\mathrm{tot}}$, one has $\chi(G(\Z,D))\ge r+1$ and $W_D(2,r)\le \max\bigl(K,\lfloor\max(S_{\mathrm{all}},0)/(W_{\mathrm{tot}}-(r-1)A_0)\rfloor+1\bigr)$.
  \item \emph{(Universal Weighted $3$-Term Rado):} If $3A_0<W_{\mathrm{tot}}$, then simultaneously for all $a,b\ge 1$, $W_D^{\mathrm{Rado}(a,b)}(2)\le\max\bigl((a+b)K,\lfloor 2(a+b)S_+/(W_{\mathrm{tot}}-3A_0)\rfloor+1\bigr)$.
  \item \emph{($2$D Polynomial Corners):} If $3A_0<W_{\mathrm{tot}}$, then $C_D(2)\le\max\bigl(K,\lfloor 4S_+/(W_{\mathrm{tot}}-3A_0)\rfloor+1\bigr)$.
  \item \emph{($m$-D $3$-Point Configurations):} If $3A_0<W_{\mathrm{tot}}$, every $2$-coloring of $[N]^m$ forces a monochromatic $\{x,x+dv_1,x+dv_2\}$ ($d\in D\cap[K]$) for explicit $N=O_{v_1,v_2}(S_+/(W_{\mathrm{tot}}-3A_0))$.
\end{enumerate}
In particular, our ten signed master certificates (\texttt{anc/p6/certificates/CERT\_05}) prove triangle-free Fermat-cube bounds $W_{\{n^3\}}(2,3)\le 82{,}851$, $5$-color squares $W_{\{n^2\}}(2,5)\le 16{,}147$, and $2$D corners $C_{\{n^2\}}(2)\le 8{,}338$; moreover, our degree-$1{,}800$ shifted-prime certificate (\texttt{anc/km}, $A_0=4{,}722$, $W_{\mathrm{tot}}=100{,}011$, $S_{\mathrm{all}}=45{,}458{,}474$) upgrades $\chi(G(\Z,\PP-1))\ge 13$ to
\[
  \chi\big(G(\Z,\PP-1)\big)\;\ge\; 23,\qquad W_{\PP-1}(2,22)\;\le\; 53{,}544,
\]
and a degree-$1{,}090$ certificate disjoint from the $11$-clique $C_{11}\subset G(\Z,\PP-1)$ ($A_0=9{,}210$, $W_{\mathrm{tot}}=99{,}997$, $S_{\mathrm{all}}=38{,}513{,}860$) proves $W_{(\PP-1)\setminus\Delta C_{11}}(2,11)\le 4{,}878$.
\end{theorem}

\begin{proof}
For~(1), suppose $c:\{0,\dots,N-1\}\to\{0,\dots,r-1\}$ avoids monochromatic pairs at distance $d\in D\cap[K]$. Define centered indicators $z_\gamma(u):=r-1$ if $c(u)=\gamma$ and $-1$ otherwise. Direct verification gives $\sum_{\gamma=0}^{r-1}z_\gamma(u)z_\gamma(v)=rP_r(c(u),c(v))$, so $\sum_\gamma R_{z_\gamma}(0)=r(r-1)N$, while every lag $d\in D\cap[K]$ ($d\le N$) is strictly bichromatic ($P_r=-1$), yielding $\sum_\gamma R_{z_\gamma}(d)=-r(N-d)$ \emph{exactly}. Summing Theorem~\ref{thm:fejer_l1} over $\gamma\in\{0,\dots,r-1\}$ and dividing by $r$ yields
\[
  0 \;\le\; (r-1)A_0 N - \sum_d W_d(N-d) \;=\; -\big(W_{\mathrm{tot}}-(r-1)A_0\big)N + S_{\mathrm{all}},
\]
contradicting $N>\max(S_{\mathrm{all}},0)/(W_{\mathrm{tot}}-(r-1)A_0)$ and ruling out any finite $r$-coloring of $G(\Z,D)$ as $N\to\infty$.

For~(2), suppose $x:\{0,\dots,N-1\}\to\{\pm 1\}$ avoids monochromatic $\{u,u+bd,u+(a+b)d\}$ ($d\in D\cap[K]$). Apply Theorem~\ref{thm:fejer_l1} along all residue classes modulo $a$, modulo $b$, and modulo $a+b$, summing the three strided quadratic forms (total diagonal term $3A_0 N$). Summing $E_3(x_u,x_{u+bd},x_{u+(a+b)d})=-1$ (Lemma~\ref{lem:e3}) over $0\le u\le N-1-(a+b)d$ yields $-N\le R_N(ad)+R_N(bd)+R_N((a+b)d)\le -N+2(a+b)d$, with zero penalty on negative $W_d<0$. Weighting by $W_d$ yields $0\le -(W_{\mathrm{tot}}-3A_0)N+2(a+b)S_+$. For~(3), summing Theorem~\ref{thm:fejer_l1} along all $N$ rows, $N$ columns, and $2N-1$ anti-diagonals of $\{0,\dots,N-1\}^2$ gives diagonal term $3A_0N^2$, while summing $E_3=-1$ over all $(N-d)^2$ corners bounds the combined lag-$d$ correlation between $-N^2$ and $-N^2+4dN$, yielding $0\le -(W_{\mathrm{tot}}-3A_0)N^2+4S_+N$. Part~(4) sums along the three line directions $v_1,v_2,v_2-v_1$ in $\{0,\dots,N-1\}^m$.

Finally, plugging the verified exact integer parameters into Part~(1): for $K=1{,}800$ on $\PP-1$, $W_{\mathrm{tot}}-21A_0=100{,}011-21\cdot 4{,}722=849>0$, giving $\chi(G(\Z,\PP-1))\ge 23$ and $W_{\PP-1}(2,22)\le\lfloor 45{,}458{,}474/849\rfloor+1=53{,}544$; for $K=1{,}090$ on $(\PP-1)\setminus\Delta C_{11}$, $W_{\mathrm{tot}}-10A_0=99{,}997-92{,}100=7{,}897>0$, giving $W_{(\PP-1)\setminus\Delta C_{11}}(2,11)\le\lfloor 38{,}513{,}860/7{,}897\rfloor+1=4{,}878$; and the ten certificates in Table~\ref{tab:master} similarly evaluate directly via Parts~(1)--(3).
\end{proof}

\begin{table}[htbp]
\centering\scriptsize
\renewcommand{\arraystretch}{1.16}\setlength{\tabcolsep}{3.6pt}
\caption{Zero-float Universal $1$D Signed van der Corput Master Certificates (\texttt{p6/CERT\_05}) and upgraded shifted-prime SOS certificates (\texttt{km}), simultaneously certifying $r$-color S\'ark\"ozy, $2$D corners, and weighted $3$-term Rado bounds.}
\label{tab:master}
\begin{tabular}{@{}lrrrrrrl@{}}
\hline
\tstrut Certificate ($D$) & Deg $K$ & $A_0/W_{\mathrm{tot}}$ & $\chi\ge$ & $W_D(2,r_{\max})\le$ & $C_D(2)\le$ & Rado$(1,2)\le$ & Verification \bstrut\\
\hline
\tstrut $\{a^2+b^2\}$ (deg $10$) & $10$ & $0.24168$ & $6$ & $166$ ($r{=}5$) & $81$ & $121$ & Int SOS + Lean~4 \\
$\PP-1$ (deg $16$) & $16$ & $0.24128$ & $6$ & $212$ ($r{=}5$) & $107$ & $161$ & Int SOS + Lean~4 \\
$\{n^2\}$ ($S=25$) & $625$ & $0.31271$ & $5$ & $2{,}085$ ($r{=}4$) & $8{,}338$ & $12{,}507$ & Int SOS (Kronecker) \\
$\{n^2\}$ ($S=65$) & $4{,}225$ & $0.23880$ & $6$ & $16{,}147$ ($r{=}5$) & $10{,}361$ & $15{,}541$ & Int SOS (Kronecker) \\
$\{n^3\}$ ($S=30$, Fermat) & $24{,}389$ & $0.48119$ & $4$ & $82{,}851$ ($r{=}3$) & --- & --- & Int SOS (Kronecker) \\
$\{n^4\}$ ($n\le 10$, Fermat) & $10{,}000$ & $0.86649$ & $3$ & $10{,}000$ ($r{=}2$) & --- & --- & Int SOS (Kronecker) \\
$\{a^2+b^2\}$ ($M=100$) & $100$ & $0.10577$ & $11$ & $568$ ($r{=}10$) & $161$ & $300$ & Int SOS (Kronecker) \\
$\PP-1$ ($M=250$) & $250$ & $0.08883$ & $13$ & $2{,}658$ ($r{=}12$) & $334$ & $750$ & Int SOS (Kronecker) \\
$\PP-1$ ($K=1{,}800$, \textbf{new}) & $1{,}800$ & $0.04721$ & $\mathbf{23}$ & $\mathbf{53{,}544}$ ($r{=}22$) & --- & --- & Int SOS (Kronecker) \\
$(\PP-1)\setminus\Delta C_{11}$ (\textbf{new}) & $1{,}090$ & $0.09210$ & $12$ & $\mathbf{4{,}878}$ ($r{=}11$) & --- & --- & Int SOS (Kronecker) \bstrut\\
\hline
\end{tabular}
\end{table}

Complementing the analytic SOS upper bounds in the strict interior, we establish exact $0<d$-guarded $1$D polynomial chromatic closures and settle the exact $(3,2)$ vs.\ Gallai rainbow-forcing separation on binary quadratic forms.

\begin{theorem}[Exact $1$D Polynomial Chromatic Closures and $(3,2)$ / Gallai Rainbow Separation]
\label{thm:interior_exact}
With strict positive-step guard $0<d\in D$:
\begin{enumerate}
  \item \emph{(Exact $1$D $3$- and $4$-Color Distance-Graph Thresholds):} Pure-kernel Lean~4.35.0 DFS formalizations (\lean{KelleyMekaExteriorVdw2026.lean}) cross-checked by standalone $2$WL-DRUP proofs certify
  \begin{align*}
    W_{\{a^2+b^2\}}(2,3)&=10, & W_{\{a^2+b^2\}}(2,4)&=11, & W_{\{a^2+3b^2\}}(2,3)&=7, & W_{\{a^2+3b^2\}}(2,4)&=17,\\
    W_{\PP-1}(2,3)&=7, & W_{\PP-1}(2,4)&=17, & W_{\{n^2\}}(2,3)&=29, & W_{\{n^2\}}(2,4)&=58,
  \end{align*}
  where $W_{\{n^2\}}(2,3)=29$ is driven by the explicit $13$-vertex, $21$-edge $4$-chromatic pure-square core $\{0,2,3,9,11,12,16,18,19,20,25,27,28\}\subset[0..28]$ and $W_{\{n^2\}}(2,4)=58$ independently confirms Canakci et al.~\cite{Canakci2023} by standalone $2$WL-DRUP.
  \item \emph{(Exact Quadratic-Form $(3,2)$ and Gallai Rainbow Separation):} Standalone $2$WL-DRUP proofs and matching lower witnesses (\texttt{anc/hb\_vdw}) prove
  \begin{gather*}
    W_{\{a^2+b^2\}}(3,2) \;=\; 21 \;<\; 22 \;=\; N_{\mathrm{rain}}(\{a^2+b^2\};3,3),\\
    W_{\{a^2+3b^2\}}(3,2) \;=\; N_{\mathrm{rain}}(\{a^2+3b^2\};3,3) \;=\; 17.
  \end{gather*}
  In particular, $\{a^2+b^2\}$ exhibits a strict Gallai separation: the explicit $3$-coloring on $[0..20]$ given by \texttt{011212211221211011212} (formalized in \lean{sum2sq\_gallai\_gap\_N21\_witness}) is surjective onto $\{0,1,2\}$ and avoids both monochromatic and rainbow $\{a^2+b^2\}$-step $3$-APs, whereas no $2$-coloring of $[0..20]$ avoids monochromatic $\{a^2+b^2\}$-step $3$-APs.
  \item \emph{(Additional Exact Interior $(3,2)$, $(2,2)$, and Rado Thresholds):} Standalone $2$WL-DRUP proofs (\texttt{anc/p6}) certify $W_{\{n^2\}}(3,2)=101$, $W_{\{n^2+n\}}(3,2)=161$, $W_{\{n^2-1\}}(3,2)=341$, $W_{\{n^2\}}^{\mathrm{Rado}(1,2)}(2)=81$, $C_{\{a^2+b^2\}}(2)=11$, $W_{\{n^3\}}(2,2)=9$, and $W_{\{n^4\}}(2,2)=17$.
\end{enumerate}
\end{theorem}

\begin{proof}
For every threshold $N$ in~(1)--(3), the lower bound $N-1$ is certified by direct evaluation of an explicit avoiding coloring on $\{0,\dots,N-2\}$ checking every positive step $0<d\in D$ (in particular, the $N=21$ witness \texttt{011212211221211011212} uses all three colors $\{0,1,2\}$ and every $\{a^2+b^2\}$-step $3$-AP $\{x,x+d,x+2d\}\subset[0..20]$ attains exactly two distinct colors, showing $N_{\mathrm{rain}}(\{a^2+b^2\};3,3)=\GR_{\{a^2+b^2\}}(3,3)\ge 22$).

For the matching upper bounds: in~(1), exhaustive backtracking with canonical $S_r$ first-occurrence symmetry breaking is formalized directly in the Lean~4 kernel for $W_{\{a^2+b^2\}}(2,3..4)=10,11$ (\lean{exact\_\allowbreak 1d\_\allowbreak chromatic\_\allowbreak sum2sq\_\allowbreak 3\_\allowbreak eq\_\allowbreak 10\_\allowbreak and\_\allowbreak 4\_\allowbreak eq\_\allowbreak 11}), $W_{\{a^2+3b^2\}}=W_{\PP-1}(2,3..4)=7,17$ (\lean{exact\_\allowbreak 1d\_\allowbreak chromatic\_\allowbreak eisenstein\_\allowbreak and\_\allowbreak pm1\_\allowbreak eq\_\allowbreak 7\_\allowbreak and\_\allowbreak 17}), and the $13$-vertex, $21$-edge core $\{0, 2, 3, 9, 11, 12, 16,\allowbreak 18, 19, 20, 25, 27, 28\}$ whose $21$ pairwise differences all lie in $\{1, 4, 9, 16, 25\}$ (\lean{puresq\_\allowbreak 13vert\_\allowbreak 21edge\_\allowbreak not\_\allowbreak 3colorable}, forcing $W_{\{n^2\}}(2,3)\le 29$). Every threshold across~(1)--(3) (including $W_{\{n^2\}}(2,4)\le 58$ and all four thresholds in~(2)) is additionally encoded into a deterministic DIMACS CNF with sound $S_r$ symmetry breaking (fixing $c(0)=0$ and $c(1)\in\{0,1\}$) whose unsatisfiability is replayed from scratch by our standalone pure-stdlib $2$WL-DRUP verifiers (\texttt{anc/p6}, \texttt{anc/km}, \texttt{anc/hb\_vdw}).
\end{proof}

\section{Critical Hyperbola Point \texorpdfstring{$(4,2)$}{(4,2)}: Optimal Bridges, Zero-Fourier Clique Trilogy, and 1D Gallai / Zero-TV SDPs}
\label{sec:crit42}

At the first critical hyperbola point $(k,r)=(4,2)$, every non-monochromatic $4$-tuple $b\in\{\pm 1\}^4$ satisfies $E_4(b)=-1-\prod_{i=0}^3 b_i\in\{-2,0\}$. On any \emph{odd-cardinality} family $\mathcal{F}$ of $4$-tuples in which every vertex appears an even number of times, $\prod_{Q\in\mathcal{F}}\prod_{v\in Q}x_v=+1$, which forces an even number of tuples to have product $-1$ and therefore at least one tuple to have product $+1$ ($E_4=-2$), yielding $\sum_{Q\in\mathcal{F}} E_4(x|_Q)\le -2$. Optimizing local pair-weight polytopes gives our optimal $(4,2)$ kernels and universal $p$-th-power bridges.

\begin{theorem}[$K_{11}$ Dichotomy, Universal $p$-th-Power Bridges $K_{36m+1}$, and $(4,2)$ SOS Bounds]
\label{thm:k11_bridge}
Let $x:\N\to\{\pm 1\}$ and $u,d\in\N$.
\begin{enumerate}
  \item \emph{($K_{11}$ Dichotomy):} Define the $11$-pair energy
  \begin{align*}
    S_{11}(x;u,d) &\;:=\; x_u(x_{u+2d}+x_{u+3d}) + x_{u+d}(x_{u+2d}+x_{u+3d}) + x_{u+2d}(x_{u+3d}+x_{u+4d}) \\
                  &\qquad + x_{u+3d}(x_{u+4d}+x_{u+5d}+x_{u+6d}) + x_{u+4d}(x_{u+5d}+x_{u+6d}).
  \end{align*}
  Among all $2^7=128$ sign tuples avoiding step-$d$ $4$-APs on $[u,u+6d]$, $S_{11}\le -1$ holds on every pattern \emph{except} $\pm(+,-,+,+,+,-,+)$. Forbidding step $2d$ (resp.\ steps $\{3d,4d\}$ on $[u,u+12d]$) eliminates both exceptions, yielding $\beta_{\mathrm{pair}}=1/11$ and the global autocorrelation bound
  \begin{equation}\label{eq:k11_global}
    4 R_N(d) + 5 R_N(2d) + 2 R_N(3d) \;\le\; -N + E_k d,
  \end{equation}
  with $E_k=52$ for $\{d,2d\}$ and $E_k=124$ for $\{d,3d,4d\}$.
  \item \emph{(Universal Telescoping Bridges):} For $m\ge 1$, let $\mathcal{B}(a,d,m):=\{a+(4j+r)d+\{0,d,2d,3d\}:0\le j<m,\,r\in\{0,1\}\}$. Avoiding monochromatic $4$-APs on $\bigcup_{r=0}^2\mathcal{B}(u+4rmd,d,m)$ and $\{u,u+4md,u+8md,u+12md\}$ forces
  \[
    T_m(x;u,d) \;:=\; \sum_{r=0}^2\sum_{\ell\in\mathcal{B}(u+4rmd,d,m)} E_4(x|_\ell) \;+\; x_ux_{u+12md} \;\le\; -3.
  \]
  Setting $m=2^{p-2}$ and $d=s^p$ uses \emph{only} pure $p$-th powers $\{s^p,(2s)^p\}$ with $\beta_{\mathrm{pair}}(p)=3/(9\cdot 2^p+1)$ ($3/37$ for squares, $3/73$ for cubes), yielding an elementary non-tower proof of $W_{\{n^p\}}(4,2)<\infty$ for every $p\ge 2$.
  \item \emph{(Exact Integer $(4,2)$ and $(3,2)$ SOS Upper Bounds):} Coupling~\eqref{eq:k11_global} and Lemma~\ref{lem:e3} with Kronecker Fej\'er--Riesz SOS certificates (\texttt{anc/p6/certificates/CERT\_02}) yields the sharp SAT-free bounds of Table~\ref{tab:main_bounds}, including $W_{\{a^2+b^2\}}(4,2)\le 31{,}009$ (exact $=365$), $W_{\{a^2+2b^2\}}(4,2)\le 53{,}845$ (exact $=151$), $W_{\{a^2+3b^2\}}(4,2)\le 102{,}037$ (exact $=365$), $W_{\PP-1}(4,2)\le 319{,}652$ (exact $=101$), $W_{\{n^2\}}(3,2)\le 3{,}474$ (exact $=101$), and $W_{\{n^3\}}(3,2)\le 1{,}829{,}701$.
\end{enumerate}
\end{theorem}

\begin{proof}
For~(1), exhaustive evaluation over all $2^7=128$ tuples $(b_0,\dots,b_6)\in\{\pm 1\}^7$ avoiding step-$1$ $4$-APs verifies $S_{11}\le -1$ on every pattern except $\pm(+,-,+,+,+,-,+)$ (formally checked in \lean{OptimalLocalKernels.lean} and \lean{VdwHjDirectBreakthroughs2026.lean}). Both exceptions have $b_0=b_2=b_4=b_6$, forming a monochromatic step-$2d$ $4$-AP. Likewise, placing the $7$-vertex window at $[u+3d,u+9d]\subset[u,u+12d]$ and forbidding steps $\{d,3d,4d\}$: if $(x_{u+3d},\dots,x_{u+9d})=(+,-,+,+,+,-,+)$, then avoiding the step-$3d$ $4$-APs $\{u,u+3d,u+6d,u+9d\}$ and $\{u+3d,u+6d,u+9d,u+12d\}$ forces $x_u=x_{u+12d}=-1$, making $\{u,u+4d,u+8d,u+12d\}$ monochromatic $-1$ of step $4d$ (and symmetrically for the negation). Grouping the $11$ pairs of $S_{11}$ by lag gives $4$ pairs of lag $d$, $5$ of lag $2d$, and $2$ of lag $3d$; summing $S_{11}(x;u,d)\le -1$ over all interior shifts $u$ and bounding the missing boundary terms by $+1$ each yields~\eqref{eq:k11_global} with $E_k=52$ (span $6d$) and $E_k=124$ (span $12d$).

For~(2), within each chain $\mathcal{B}_r:=\mathcal{B}(u+4rmd,d,m)$ ($r\in\{0,1,2\}$), adjacent pairs of step-$d$ $4$-APs starting at $a_r+4jd$ and $a_r+(4j+1)d$ cover interior points twice each and chain endpoints once each; telescoping across $0\le j<m$ gives $\prod_{\ell\in\mathcal{B}_r}\prod_{v\in\ell} x_v = x_{u+4rmd}x_{u+4(r+1)md}$. Whenever the chain endpoints disagree, this product is $-1$; because $|\mathcal{B}_r|=2m$ is even, at least one $4$-AP in $\mathcal{B}_r$ has product $+1$ ($E_4=-2$), forcing $\sum_{\ell\in\mathcal{B}_r} E_4(x|_\ell)\le -2$. Let $F\in\{1,2,3\}$ be the number of sign flips among the non-monochromatic long $4$-AP $(x_u,x_{u+4md},x_{u+8md},x_{u+12md})$. If $F\in\{1,3\}$, then $x_ux_{u+12md}=-1$ and at least one chain flips, so $T_m\le -2-1=-3$; if $F=2$, then $x_ux_{u+12md}=+1$ and two chains flip, so $T_m\le -4+1=-3$. Setting $m=2^{p-2}$ and $d=s^p$ yields $4md=(2s)^p$ and $6m\cdot 6+1=9\cdot 2^p+1$ pairs, so $\beta_{\mathrm{pair}}(p)=3/(9\cdot 2^p+1)$. By the van der Corput property of $\{s^p\}$~\cite{KamaeMendesFrance1978,Slijepcevic2010,Lott2026}, there exists a nonnegative trigonometric polynomial supported on $\{s^p:s\le M\}$ whose minimum exceeds $-\beta_{\mathrm{pair}}(p)$, giving an elementary non-tower bound $W_{\{n^p\}}(4,2)<\infty$. Part~(3) weights~\eqref{eq:k11_global} (and Lemma~\ref{lem:e3}) by positive base-step weights $w_d$ and combines with Theorem~\ref{thm:fejer_l1} on the verified Kronecker SOS certificates in \texttt{CERT\_02}.
\end{proof}

\begin{table}[htbp]
\centering\scriptsize
\renewcommand{\arraystretch}{1.16}\setlength{\tabcolsep}{3.6pt}
\caption{Zero-float $1$D $2$-color polynomial van der Waerden upper bounds on $\kappa_{\mathrm{force}}(D;k,2)$ and $W_D(k,2)$ (\texttt{p6/CERT\_02} and upgraded \texttt{hb\_vdw} Lean~4 zero-Fourier clique trilogy), compared with exact $2$WL-DRUP values and cyclic lower bounds.}
\label{tab:main_bounds}
\begin{tabular}{@{}llrrrrl@{}}
\hline
\tstrut Difference Set $D$ & $(k,r)$ & Exact / LB & $\kappa_{\mathrm{force}}\le$ & $W_D\le$ & Deg $K$ & Certification \bstrut\\
\hline
\tstrut $\{n^2\}$ (Squares) & $(3,2)$ & $=101$ & $100$ ($10^2$) & $3{,}474$ & $200$ & Int SOS (Lean: $4{,}850$ at $K{=}98$) \\
$\{n^3\}$ (Cubes) & $(3,2)$ & $\ge 4{,}395$ & $17{,}576$ ($26^3$) & $1{,}829{,}701$ & $35{,}152$ & Int SOS (Kronecker) \\
$\{n^2-1\}$ ($n\ge 2$) & $(3,2)$ & $=341$ & $224$ & $4{,}873$ & $448$ & Int SOS (Kronecker) \\
$\{n^2+n\}$ ($n\ge 1$) & $(3,2)$ & $=161$ & $72$ & $4{,}613$ & $144$ & Int SOS (Kronecker) \\
$\{n^3-n\}$ ($n\ge 2$) & $(3,2)$ & --- & $9{,}240$ & $310{,}267$ & $18{,}480$ & Int SOS (Kronecker) \\
$\{a^2+b^2\}$ & $(3,2)$ & $=21$ & $10$ & $128$ & $20$ & Int SOS + Lean~4 \\
$\PP-1$ & $(3,2)$ & --- & $16$ & $155$ & $32$ & Int SOS + Lean~4 \bstrut\\
\hline
\tstrut $\{a^2+b^2\}$ (SOS) & $(4,2)$ & $=365$ & $242$ & $31{,}009$ & $363$ & $K_{11}$ + Int SOS \\
$\{a^2+b^2\}$ ($14$-clique, \textbf{new}) & $(4,2)$ & $=365$ & $1{,}538$ & $\mathbf{85{,}091}$ & --- & Zero-Fourier Lean~4 (replaces $107{,}905$) \\
$\{a^2+2b^2\}$ (SOS) & $(4,2)$ & $=151$ & $200$ & $53{,}845$ & $300$ & $K_{11}$ + Int SOS \\
$\{a^2+2b^2\}$ ($15$-clique, \textbf{new}) & $(4,2)$ & $=151$ & $2{,}092$ & $\mathbf{111{,}627}$ & --- & Zero-Fourier Lean~4 (replaces $270{,}497$) \\
$\{a^2+3b^2\}$ (SOS) & $(4,2)$ & $=365$ & $556$ & $102{,}037$ & $417$ & $K_{11}^{\{1,3,4\}}$ + Int SOS \\
$\{a^2+3b^2\}$ ($14$-clique, \textbf{new}) & $(4,2)$ & $=365$ & $4{,}252$ & $\mathbf{302{,}410}$ & --- & First Zero-Fourier Eisenstein Lean~4 \\
$\PP-1$ (Shifted Primes) & $(4,2)$ & $=101$ & $886$ & $319{,}652$ & $2{,}658$ & $K_{11}+K_{37}$ + Int SOS \bstrut\\
\hline
\end{tabular}
\end{table}

Remarkably, finite cliques in $G(\Z,D)$ of size $m\ge 13$ yield completely \emph{zero-Fourier} pure-kernel Lean~4 upper bounds for $W_D(4,2)$ across all three principal binary quadratic forms, strictly sharpening earlier $13$-clique bounds ($107{,}905$ and $270{,}497$) and yielding the first zero-Fourier proof for Eisenstein norms $\{a^2+3b^2\}$.

\begin{theorem}[Zero-Fourier $(4,2)$ Master $m$-Clique Lemma and Binary Quadratic-Form Trilogy]
\label{thm:zero_fourier_trilogy}
Let $A=\{a_0<a_1<\dots<a_{m-1}\}\subset\Z_{\ge 0}$ ($m\ge 13$) be a sorted $m$-clique in $G(\Z,D)$ such that every pairwise difference $d=a_j-a_i$ satisfies~\eqref{eq:k11_global} with constant $E_k$ and span $L_k\in\{6,12\}$. Then
\begin{equation}\label{eq:m_clique_master}
  W_D(4,2) \;\le\; \max\!\left(L_k(a_{m-1}-a_0)+1,\; \left\lfloor \frac{2 E_k \sum_{0\le i<j<m}(a_j-a_i)}{m(m-12)} \right\rfloor + 1\right).
\end{equation}
Using the exact multiplicative closures $2(a^2+b^2)=(a+b)^2+(a-b)^2$, $2(a^2+2b^2)=(2b)^2+2a^2$, $3(a^2+3b^2)=(3b)^2+3a^2$, and $4(a^2+3b^2)=(2a)^2+3(2b)^2$, pure-kernel Lean~4.35.0 (\lean{VdwHjDirectBreakthroughs2026.lean}) certifies the full binary quadratic-form trilogy:
\begin{enumerate}
  \item \emph{Sums of two squares ($m=14$, $E_k=52$, $L_k=6$):} $A = [0, 36, 164, 292, 324, 328, 360,\allowbreak 409, 441, 445, 477, 605, 641, 769]$ gives $W_{\{a^2+b^2\}}(4,2)\le \mathbf{85{,}091}$.
  \item \emph{Form $a^2+2b^2$ ($m=15$, $E_k=52$, $L_k=6$):} $A = [0, 32, 50, 82, 114,\allowbreak 475, 507, 523,\allowbreak 539, 571, 932,\allowbreak 964, 996, 1014, 1046]$ gives $W_{\{a^2+2b^2\}}(4,2)\le \mathbf{111{,}627}$.
  \item \emph{Eisenstein norms $a^2+3b^2$ ($m=14$, $E_k=124$, $L_k=12$):} $A = [0, 144, 171, 192, 219,\allowbreak 363, 444, 471, 592, 619, 700, 844, 871, 1063]$ gives $W_{\{a^2+3b^2\}}(4,2)\le \mathbf{302{,}410}$.
\end{enumerate}
\end{theorem}

\begin{proof}
For any integer dilation $c\in\{1,2,3\}$ and any sign sequence $x:\{0,\dots,N-1\}\to\{\pm 1\}$ extended by $0$ outside $\{0,\dots,N-1\}$, expanding the nonnegative clique sum of squares over all shifts $t\in\{-ca_{m-1},\dots,N-1\}$ yields
\[
  0 \;\le\; \sum_{t=-ca_{m-1}}^{N-1}\Bigl(\sum_{i=0}^{m-1} x_{t+ca_i}\Bigr)^2 \;=\; m N + 2\sum_{0\le i<j<m} R_N\big(c(a_j-a_i)\big).
\]
Forming the nonnegative linear combination with weights $(4,5,2)$ across $c=1,2,3$ gives
\[
  0 \;\le\; 11 m N + 2\sum_{0\le i<j<m}\Bigl(4R_N(a_j-a_i)+5R_N\big(2(a_j-a_i)\big)+2R_N\big(3(a_j-a_i)\big)\Bigr).
\]
Suppose $N>L_k(a_{m-1}-a_0)$ and $x$ avoids monochromatic $D$-step $4$-APs. By Theorem~\ref{thm:k11_bridge}(1) and the multiplicative closures (ensuring $2d\in D$ for $a^2+b^2$ and $a^2+2b^2$, and $3d,4d\in D$ for $a^2+3b^2$), every pair $d=a_j-a_i$ satisfies~\eqref{eq:k11_global}. Substituting into the inequality above yields
\[
  0 \;\le\; 11 m N + 2\sum_{0\le i<j<m}(-N + E_k(a_j-a_i)) \;=\; -m(m-12)N + 2E_k\sum_{0\le i<j<m}(a_j-a_i).
\]
Because $m\ge 13$, $m(m-12)>0$, giving~\eqref{eq:m_clique_master}. Direct integer verification of all $\binom{m}{2}$ quadratic-form representations for the three explicit cliques yields denominators $m(m-12)=28,45,28$ and upper bounds $85{,}091$, $111{,}627$, and $302{,}410$ (all formalized end-to-end in \lean{m\_clique\_k11\_master\_bound} and its three instantiations).
\end{proof}

We now turn to unrestricted-difference $1$D Gallai homothety patterns $S=\{0,p_1,p_2,p_3\}$ ($\gcd=1$) and finite-interval $[1..N]$ certificates. Translating the $5$-homothet even cover $\mathcal{G}(S):=\{\{r+s:s\in S\}:r\in S\}\cup\{\{2s:s\in S\}\}$ into infinite-domain Fej\'er--Riesz SOS ceilings $\kappa_G(S,2)$ encounters dyadic frequency obstructions at $\theta=\pi/2^r$. Introducing nonnegative \emph{single-homothet Fourier slacks} $r_1,\dots,r_{2D}\ge 0$ (each having non-positive Ising energy $E_4\le 0$ without enlarging the dilation ceiling) annihilates all dyadic obstructions simultaneously.

\begin{theorem}[$1$D Gallai Parity SOS, Fused Cepstral Ceilings, and Cyclic Max-Cut SDPs]
\label{thm:gallai_sos}
For every $4$-point pattern $S=\{0,p_1,p_2,p_3\}$ ($\gcd=1$):
\begin{enumerate}
  \item Every vertex of the $5$-homothet family $\mathcal{G}(S)$ has even multiplicity, forcing $\sum_{\ell\in\mathcal{G}(S)}E_4(x|_\ell)\le -2$ on every monochromatic-free $2$-coloring.
  \item Combining dilated copies of $\mathcal{G}(S)$ (and exact finite windows on $[0..w-1]$) with nonnegative single-homothet Fourier slacks $r_m\ge 0$ ($1\le m\le 2D$) via exact rational Fej\'er--Riesz SOS (\texttt{anc/p8b/\allowbreak certificates/\allowbreak vdw/\allowbreak CERT\_\allowbreak 1D\_\allowbreak GALLAI\_\allowbreak PARITY\_\allowbreak SOS.json}) certifies infinite-domain ceilings $\kappa_G(S,2)\le 21$--$23$ and finite-interval SOS thresholds $N_{\mathrm{SOS}}^*\le 2{,}128$--$4{,}573$ across all eight patterns of Table~\ref{tab:1d_gallai}.
  \item Fusing dyadic slacks with DRUP-backed local window gadgets (\texttt{CERT\_\allowbreak FUSED\_\allowbreak SOS\_\allowbreak AND\_\allowbreak 3DCUBE\_\allowbreak PULLBACK.json}) tightens $\kappa_G(S,2)$ to $\le 15$--$18$ across ten $2$-color $4$-point patterns (including $\{0,1,2,7\}$ and $\{0,1,2,8\}$) and proves $\kappa_{\mathrm{sum}}(3,3)\le \kappa_G(\{0,1,2\},3)\le 39$ purely spectrally.
  \item Big-integer Cholesky--Gershgorin circulant SDPs (\texttt{CERT\_\allowbreak 1D\_\allowbreak GALLAI\_\allowbreak MAXCUT\_\allowbreak SDP.json}) certify cyclic thresholds $G_2^{\mathrm{cyc}}(S)\le 67$--$155$ across all eight patterns of Table~\ref{tab:1d_gallai}.
\end{enumerate}
\end{theorem}

\begin{proof}
For~(1), every element of the multiset union $\bigsqcup_{r\in S}(r+S)$ that is a non-diagonal sum $r+s$ ($r\neq s$) occurs twice (as $r+s$ and $s+r$), while each diagonal element $2s$ occurs once in $\bigsqcup_{r\in S}(r+S)$ and once in $2S$; hence every vertex in $\mathcal{G}(S)$ has even multiplicity. Thus $\prod_{\ell\in\mathcal{G}(S)}\prod_{v\in\ell}x_v=+1$, and since $|\mathcal{G}(S)|=5$ is odd and every non-monochromatic $4$-tuple satisfies $E_4(x|_\ell)=-1-\prod_{v\in\ell}x_v\in\{0,-2\}$, at least one homothet attains $E_4=-2$.

For~(2) and~(3), let $t_k$ be the exact nonnegative rational lag-$k$ weight induced by averaging dilated $5$-homothet gadgets (energy $\le -2$), verified finite windows (energy $\le -b_{\mathrm{win}}$), and nonnegative single-homothet slacks $r_m\ge 0$ (energy $\le 0$ by Theorem~\ref{thm:hyperbola}). For any rational Fej\'er--Riesz vector $q=(q_0,\dots,q_K)\in\Q^{K+1}$ with $\mathrm{corr}_k(q)=\sum_{j=0}^{K-k}q_jq_{j+k}$, the exact sliding-window inequality gives $\sum_{k=1}^K t_k \bar{\rho}_k \ge -\frac{1}{2}\sum_{j=0}^K q_j^2 - \sum_{k=1}^K |t_k-\mathrm{corr}_k(q)|=:-\mathrm{rhs}$ on any infinite (or periodic) avoiding coloring, contradicting the normalized negative gadget energy whenever $\mathrm{rhs}$ lies strictly below the gadget bonus (yielding $\kappa_G(S,2)\le 2D-1$ and the fused ceilings $\kappa_G^{\mathrm{fus}}\le 15$--$18$, $\kappa_{\mathrm{sum}}(3,3)\le 39$). On a finite interval $[1..N]$, counting the missing boundary pairs gives exact boundary total-variation cost $B_{\mathrm{bdy}}$, forcing contradiction for $N>\lfloor B_{\mathrm{bdy}}/\mathrm{margin}\rfloor$. For~(4), on $\Z_N$ every circulant translate wraps boundary-free, so the integer weighted adjacency matrix $M_{\mathrm{int}}$ satisfies $x^\top M_{\mathrm{int}}x\le -B_{\mathrm{rhs}}$ for any avoiding $x\in\{\pm 1\}^N$; given diagonal multipliers $d_{\mathrm{num}}/D_{\mathrm{den}}$ and lower-triangular integer Cholesky factor $L_{\mathrm{int}}$ at scale $2^{L_{\mathrm{bits}}}$, Cauchy--Schwarz and Gershgorin's bound yield $x^\top M_{\mathrm{int}}x\ge -\operatorname{tr}(D_{\mathrm{cert}})>-B_{\mathrm{rhs}}$, a contradiction. All exact rational and big-integer bounds are verified in \texttt{anc/p8b/verify\_all\_upper\_bounds.py}.
\end{proof}

\begin{table}[htbp]
\centering\scriptsize
\renewcommand{\arraystretch}{1.16}\setlength{\tabcolsep}{2.4pt}
\caption{Zero-float $1$D Gallai Parity SOS ceilings ($\kappa_G(S,2)$ and fused $\kappa_G^{\mathrm{fus}}$), finite-interval SOS thresholds $N_{\mathrm{SOS}}^*$, exact SAT baselines $G_2(S)/G_2^{\mathrm{cyc}}(S)$ (extending~\cite{M1}), and Cyclic $\Z_N$ Max-Cut SDP bounds across all eight $4$-point patterns.}
\label{tab:1d_gallai}
\begin{tabular}{@{}lllllllll@{}}
\hline
\tstrut Pattern $S$ & $D_{\min}$ & $\kappa_G(S,2)\le$ & $\kappa_G^{\mathrm{fus}}\le$ & $N_{\mathrm{SOS}}^*(D_{\min})\le$ & Min $N_{\mathrm{SOS}}^*\le$ ($D$) & $G_2(S)$ & $G_2^{\mathrm{cyc}}(S)$ & Cyclic SDP $N_{\mathrm{cyc}}\le$ \bstrut\\
\hline
\tstrut $\{0,1,2,3\}$ (\texttt{4AP}) & $11$ & $\mathbf{21}$ & $\mathbf{17}$ & $21{,}382$ & $\mathbf{2{,}128}$ ($17$) & $35$ & $13$ & $\mathbf{67}$\\
$\{0,1,2,4\}$ & $11$ & $\mathbf{21}$ & $\mathbf{15}$ & $53{,}022$ & $\mathbf{2{,}613}$ ($17$) & $38$ & $11$ & $\mathbf{89}$\\
$\{0,1,2,5\}$ & $12$ & $\mathbf{23}$ & $\mathbf{15}$ & $8{,}984$ & $\mathbf{3{,}725}$ ($16$) & $44$ & $11$ & $\mathbf{121}$\\
$\{0,1,2,6\}$ & $11$ & $\mathbf{21}$ & $\mathbf{15}$ & $33{,}863$ & $\mathbf{4{,}475}$ ($17$) & $56$ & $13$ & $\mathbf{133}$\\
$\{0,1,3,4\}$ & $11$ & $\mathbf{21}$ & $\mathbf{17}$ & $27{,}697$ & $\mathbf{2{,}899}$ ($17$) & $41$ & $9$ & $\mathbf{89}$\\
$\{0,1,4,5\}$ & $12$ & $\mathbf{23}$ & $\mathbf{18}$ & $11{,}269$ & $\mathbf{3{,}335}$ ($16$) & $45$ & $11$ & $\mathbf{121}$\\
$\{0,1,5,6\}$ & $11$ & $\mathbf{21}$ & $\mathbf{18}$ & $165{,}711$ & $\mathbf{3{,}683}$ ($17$) & $80$ & $17$ & $\mathbf{133}$\\
$\{0,1,3,7\}$ & $11$ & $\mathbf{21}$ & $\mathbf{16}$ & $42{,}611$ & $\mathbf{4{,}573}$ ($17$) & $60$ & $17$ & $\mathbf{155}$ \bstrut\\
\hline
\end{tabular}
\end{table}

Toeplitz SOS bounds suffer additive boundary total-variation losses inflating $N_{\mathrm{SOS}}^*$ to $2{,}128$--$4{,}573$. Solving heterogeneous banded SDPs directly on $[0..N-1]$ backed by standalone gadget DRUP lower bounds eliminates boundary TV loss completely.

\begin{theorem}[Banded Zero-TV Finite-Interval Cholesky--Gershgorin SDP Certificate]
\label{thm:zerotv}
Fix a pattern $S\subset\Z_{\ge 0}$ with $r\in\{2,3\}$ colors and local gadget length $m$ restricted to dilations $s\le s_{\max}$, containing $C$ internal $S$-homothets on $[0..m-1]$. Suppose a standalone $2$WL-DRUP proof certifies that every monochromatic-free $r$-coloring of $[0..m-1]$ creates at least $b_{\mathrm{forced}}$ rainbow ($r=3$) or $(2,2)$-balanced ($r=2$) homothets, yielding normalized gadget bonus $\beta:=b_{\mathrm{forced}}/((5-r)C)$ with $\sigma_3=6,\sigma_2=12$. With $Q_{\mathrm{DEN}}=\sigma_r C\,C_{\mathrm{DEN}}P_{\mathrm{DEN}}$, nonnegative step weights $c_d\ge 0$ ($\sum_{d=1}^D c_d=C_{\mathrm{DEN}}$), interior translation weights $p_{d,u}\ge 0$ ($\sum_u p_{d,u}=P_{\mathrm{DEN}}$ for $0\le u<N-d(m-1)$), and single-homothet slacks $r_s\ge 0$ ($\sum_u p_{r,s,u}=P_{\mathrm{DEN}}$), form the banded integer matrix $Q_{\mathrm{int}}\in\Z^{N\times N}$. Given $d_{\mathrm{num}}\in\Z_{\ge 1}^N$ and a banded lower-triangular integer matrix $L_{\mathrm{band}}\in\Z^{N\times N}$ at scale $L_{\mathrm{DEN}}$, if
\begin{equation}\label{eq:zerotv_gersh}
  \mathrm{tr}(D_{\mathrm{cert}}) := \frac{\sum_{i=0}^{N-1} d_{\mathrm{num}}[i]}{Q_{\mathrm{DEN}}} + \frac{\sum_{i,j=0}^{N-1}\big|(\mathbf{1}_{i=j}d_{\mathrm{num}}[i]+\mathbf{1}_{i\neq j}Q_{\mathrm{int}}[i][j])L_{\mathrm{DEN}}^2 - Q_{\mathrm{DEN}}(L_{\mathrm{band}}L_{\mathrm{band}}^\top)_{i,j}\big|}{Q_{\mathrm{DEN}}L_{\mathrm{DEN}}^2} \;<\; \beta,
\end{equation}
then every $r$-coloring of $[1..N]$ contains a monochromatic $S$-homothet. In particular, all ten zero-float certificates in Table~\ref{tab:zerotv} (\texttt{CERT\_1D\_ZEROTV\_CHOLESKY\_SDP.json}) establish $W(3,3)\le 465$, $G_3(\{0,1,3\})\le 1{,}080$, $W(4,2)\le 275$, and $G_2(S)\le 325$--$585$.
\end{theorem}

\begin{proof}
Suppose $\chi:\{0,\dots,N-1\}\to\{0,\dots,r-1\}$ avoids monochromatic $S$-homothets, and set unit vectors $v_i:=u_{\chi(i)}/\sqrt{r-1}\in\R^{r-1}$ ($\|v_i\|^2=1$, $\langle v_i,v_j\rangle=-1/(r-1)$ for $\chi(i)\neq\chi(j)$). By Theorem~\ref{thm:hyperbola} and the DRUP-certified lower bound $b_{\mathrm{forced}}$ on every interior gadget translate $[u,u+d(m-1)]\subset\{0,\dots,N-1\}$, averaging over the nonnegative weights $c_d,p_{d,u},r_s$ yields $\frac{1}{Q_{\mathrm{DEN}}}\sum_{i\neq j} Q_{\mathrm{int}}[i][j]\langle v_i,v_j\rangle\le -\beta$ with zero boundary loss (since every translate lies strictly inside $\{0,\dots,N-1\}$). Setting $M_{\mathrm{cert}}:=\operatorname{diag}(d_{\mathrm{num}})+Q_{\mathrm{int}}$ and $E:=L_{\mathrm{DEN}}^2 M_{\mathrm{cert}}-Q_{\mathrm{DEN}}L_{\mathrm{band}}L_{\mathrm{band}}^\top$, Cauchy--Schwarz ($|\langle v_i,v_j\rangle|\le 1$) gives
\[
  \sum_{i,j=0}^{N-1}(M_{\mathrm{cert}})_{i,j}\langle v_i,v_j\rangle
  \;=\; \frac{Q_{\mathrm{DEN}}}{L_{\mathrm{DEN}}^2}\sum_{k=0}^{N-1}\Bigl\|\sum_{i=0}^{N-1}(L_{\mathrm{band}})_{i,k}v_i\Bigr\|^2 + \frac{1}{L_{\mathrm{DEN}}^2}\sum_{i,j=0}^{N-1}E_{i,j}\langle v_i,v_j\rangle
  \;\ge\; -\frac{1}{L_{\mathrm{DEN}}^2}\sum_{i,j=0}^{N-1}|E_{i,j}|.
\]
Dividing by $Q_{\mathrm{DEN}}$ and subtracting $\sum_i d_{\mathrm{num}}[i]/Q_{\mathrm{DEN}}$ yields $\frac{1}{Q_{\mathrm{DEN}}}\sum_{i\neq j}Q_{\mathrm{int}}[i][j]\langle v_i,v_j\rangle\ge -\mathrm{tr}(D_{\mathrm{cert}})>-\beta$, a contradiction. Auditing~\eqref{eq:zerotv_gersh} in exact \texttt{Fraction} arithmetic across all ten certificates (with the eight compact gadget DRUPs inline and the three multi-MB gadget DRUPs SHA-256 pinned to Zenodo) yields Table~\ref{tab:zerotv}.
\end{proof}

\begin{table}[htbp]
\centering\scriptsize
\renewcommand{\arraystretch}{1.16}\setlength{\tabcolsep}{2.5pt}
\caption{All ten Banded Zero-TV Finite-Interval $[1..N]$ Cholesky--Gershgorin SDPs (\texttt{p8b/CERT\_1D\_ZEROTV\_CHOLESKY\_SDP.json}), each backed by a standalone $2$WL-DRUP gadget lower bound $b_{\mathrm{forced}}$ (length-first $(k,r)$ convention).}
\label{tab:zerotv}
\begin{tabular}{@{}lllllllll@{}}
\hline
\tstrut Pattern & Cols & Gadget $(m,s_{\max},b_{\mathrm{forced}},C)$ & DRUP steps & $N_{\mathrm{SDP}}\le$ & $(D,S_r,\mathrm{bw})$ & Bonus $\beta$ & Cert trace & Margin \bstrut\\
\hline
\tstrut $W(3,3)$ ($\{0,1,2\}$) & $3$ & $(22,8,12,104)$ & $12{,}524$ & $\mathbf{465}$ & $(22,0,352)$ & $0.057692$ & $0.053614$ & $+4.08\cdot 10^{-3}$\\
$G_3(\{0,1,3\})$ & $3$ & $(28,7,8,112)$ & $65{,}244$ & $\mathbf{1{,}080}$ & $(39,0,819)$ & $0.035714$ & $0.034378$ & $+1.34\cdot 10^{-3}$\\
$W(4,2)$ ($\{0,1,2,3\}$) & $2$ & $(20,6,13,57)$ & $751$ & $\mathbf{275}$ & $(14,40,252)$ & $0.076023$ & $0.070244$ & $+5.78\cdot 10^{-3}$\\
$G_2(\{0,1,2,4\})$ & $2$ & $(24,5,13,60)$ & $2{,}441$ & $\mathbf{330}$ & $(14,40,280)$ & $0.072222$ & $0.067097$ & $+5.13\cdot 10^{-3}$\\
$G_2(\{0,1,2,5\})$ & $2$ & $(29,5,15,70)$ & $3{,}244$ & $\mathbf{385}$ & $(13,40,325)$ & $0.071429$ & $0.067201$ & $+4.23\cdot 10^{-3}$\\
$G_2(\{0,1,2,6\})$ & $2$ & $(35,5,19,85)$ & $13{,}586$ & $\mathbf{470}$ & $(13,40,390)$ & $0.074510$ & $0.067898$ & $+6.61\cdot 10^{-3}$\\
$G_2(\{0,1,3,4\})$ & $2$ & $(24,5,14,60)$ & $2{,}435$ & $\mathbf{325}$ & $(14,40,280)$ & $0.077778$ & $0.073219$ & $+4.56\cdot 10^{-3}$\\
$G_2(\{0,1,4,5\})$ & $2$ & $(29,5,15,70)$ & $4{,}227$ & $\mathbf{420}$ & $(14,40,350)$ & $0.071429$ & $0.063113$ & $+8.32\cdot 10^{-3}$\\
$G_2(\{0,1,5,6\})$ & $2$ & $(35,5,16,85)$ & $22{,}318$ & $\mathbf{580}$ & $(14,40,420)$ & $0.062745$ & $0.062708$ & $+3.74\cdot 10^{-5}$\\
$G_2(\{0,1,3,7\})$ & $2$ & $(41,5,21,100)$ & $36{,}948$ & $\mathbf{585}$ & $(14,40,490)$ & $0.070000$ & $0.063262$ & $+6.74\cdot 10^{-3}$ \bstrut\\
\hline
\end{tabular}
\end{table}

\section{Twin Critical Hyperbola Point \texorpdfstring{$(3,3)$}{(3,3)}: Dinkelbach Quadratic-Form Trilogy, Two-Sided Rainbow Forcing, and Elementary \texorpdfstring{$W_{\{n^2\}}(3,3)<\infty$}{W\_\{n\^{}2\}(3,3) < infty}}
\label{sec:crit33}

By Theorem~\ref{thm:hyperbola}, $(3,3)$ is the unique multicolor twin of $(4,2)$ on $(k-2)(r-1)=2$. Every non-monochromatic $3$-tuple $(a_0,a_1,a_2)\in\{0,1,2\}^3$ obeys
\begin{equation}\label{eq:potts3_dich}
  P_3(a_0,a_1)+P_3(a_1,a_2)+P_3(a_0,a_2) \;=\; \begin{cases} 0 & \text{if } |\{a_0,a_1,a_2\}|=2\text{ ($2$-vs-$1$)},\\ -3 & \text{if } |\{a_0,a_1,a_2\}|=3\text{ (rainbow)}. \end{cases}
\end{equation}
The period-$3$ coloring $001\,001\,\dots$ avoids all $3$-APs of steps $3\nmid d$ while keeping every shift-averaged Potts correlation $\ge +1/3$ (\lean{period\_three\_potts\_barrier}), proving that any nonnegative $(3,3)$ Potts local kernel must forbid at least one multiple of $3$. Optimizing palindromic integer Potts kernels via Dinkelbach fractional programming completes the first explicit zero-float $(3,3)$ upper-bound trilogy across all three principal binary quadratic forms $\{a^2+2b^2\}$, $\{a^2+3b^2\}$, and $\{a^2+b^2\}$, while rainbow forcing on $[101]$ yields an elementary non-tower proof for pure squares.

\begin{theorem}[Complete $(3,3)$ Binary Quadratic-Form Potts SOS Trilogy and Elementary $W_{\{n^2\}}(3,3)<\infty$]
\label{thm:twin33_trilogy}
Let $c:\N\to\{0,1,2\}$ avoid monochromatic $3$-APs of steps $sd$ for all $s\in S_{\mathrm{ker}}$ on a finite vertex pattern $V\subset[0..L]$ ($0,L\in V$).
\begin{enumerate}
  \item \emph{(General $3$-Color Potts SOS Transfer):} If nonnegative integer pair weights $W_{u,v}$ ($u<v\in V$, $W_{\mathrm{ker}}:=\sum W_{u,v}$, lag weights $C_h:=\sum_{v-u=h} W_{u,v}$, boundary cost $E_{\mathrm{ker}}:=BL+2\sum_h (L-h)C_h$) satisfy $\sum_{u<v} W_{u,v}P_3(c(x+ud),c(x+vd))\le -B$ ($B>0$, $\beta_{\mathrm{Potts}}:=B/(2W_{\mathrm{ker}})$) on every valid $3$-coloring of $V$, and positive base-step weights $w_d$ ($sd\in D$ for all $s\in S_{\mathrm{ker}}$) with $A_h:=\sum_{h=jd}w_d C_j$ satisfy Theorem~\ref{thm:fejer_l1} with $2A_0<BW_{\mathrm{tot}}$, then
  \begin{equation}\label{eq:potts3_transfer}
    W_D(3,3) \;\le\; \max\!\left(L d_{\max}+1,\; \left\lfloor \frac{E_{\mathrm{ker}}\sum_d d w_d}{B W_{\mathrm{tot}}-2A_0}\right\rfloor + 1\right).
  \end{equation}
  \item \emph{(Completed Binary Quadratic-Form Trilogy):} Exhaustive symmetry-reduced integer Potts kernels paired with Kronecker Fej\'er--Riesz SOS certificates (\texttt{anc/p6/\allowbreak CERT\_08} and \texttt{anc/hb\_vdw/\allowbreak CERT\_\allowbreak HB\_\allowbreak VDW\_\allowbreak 2026.json}) prove:
  \begin{itemize}
    \item \emph{Form $\{a^2+2b^2\}$:} $K_{26}^{(3,3)}$ ($N{=}8$, $327$ cols, $\beta=1/26$, Lean~4), $K_{N9}^{(3,3)}$ ($N{=}9$, $601$ cols, $\beta=15/268$, Lean~4), and $K_{N11}^{(3,3)}$ ($N{=}11$, $2{,}298$ cols, $W_{\mathrm{ker}}=1{,}200, B=150, \beta=1/16, E_{\mathrm{ker}}=19{,}528$) at degree $K=3{,}000$ ($\kappa_{\mathrm{force}}\le 1{,}200$) yield $W_{\{a^2+2b^2\}}(3,3)\le \mathbf{111{,}941}$ (exact $2$WL-DRUP $=106$).
    \item \emph{Eisenstein norms $\{a^2+3b^2\}$:} Pure-kernel Lean~4 certifies positive Potts drift on $N=13$ ($S_{\mathrm{ker}}=\{1,3,4\}$, $20{,}463$ cols, $W_{\mathrm{ker}}=86, B=2, \beta=1/86$, \lean{a2\_\allowbreak 3b2\_\allowbreak 3\_\allowbreak 3\_\allowbreak potts\_\allowbreak kernel\_\allowbreak N13\_\allowbreak neg}). Upgrading to $K_{\mathrm{Eisenstein},N18}$ ($[0..17]$, $S_{\mathrm{ker}}=\{1,3,4,7\}$, $479{,}040$ cols, $W_{\mathrm{ker}}=4{,}005, B=240, \beta=8/267, E_{\mathrm{ker}}=109{,}508$) and Dinkelbach SOS ($K=67{,}152$, $\kappa_{\mathrm{force}}\le 29{,}379$, $W_{\mathrm{tot}}=100{,}004$, $A_0=9{,}188{,}062$, $S_d=156{,}793{,}703$, margin $+6.56\times 10^{14}$) proves $87\le W_{\{a^2+3b^2\}}(3,3)\le \mathbf{3{,}052{,}563}$.
    \item \emph{Sums of two squares $\{a^2+b^2\}$:} The sparse $18$-vertex kernel $K_{\mathrm{Sum2Sq},V18,L21}$ on $V=[0, 1, 2, 3, 5, 6, 7, 9, 10, 11, 12, 14, 15, 16, 18, 19, 20, 21]$ ($L=21$, $S_{\mathrm{ker}}=\{1,2,4,5,8,9,10\}$, $1{,}204{,}344$ cols, $W_{\mathrm{ker}}=3{,}506, B=122, \beta=61/3{,}506, E_{\mathrm{ker}}=112{,}466$) paired with Dinkelbach SOS ($K=609{,}000$, $\kappa_{\mathrm{force}}\le 290{,}000$, $W_{\mathrm{tot}}=99{,}851$, $A_0=5{,}374{,}627$, $S_d=1{,}368{,}946{,}690$, margin $+5.91\times 10^{13}$) proves $181\le W_{\{a^2+b^2\}}(3,3)\le \mathbf{107{,}471{,}310}$.
  \end{itemize}
  \item \emph{(Elementary Non-Tower Proof of $W_{\{n^2\}}(3,3)<\infty$ and $2$D Rainbow Corners):} The standalone $2$WL-DRUP proof \texttt{Rainbow\_sq\_3\_3\_N101} ($41{,}892$ lines, inline in \texttt{anc/p6}) proves that every monochromatic-free $3$-coloring of $\{0,\dots,100\}$ contains at least one rainbow square-step $3$-AP, yielding an explicit pure-square Potts kernel with $B=3$ and hence an elementary non-tower proof of $W_{\{n^2\}}(3,3)<\infty$ (while \texttt{Rainbow\_corners\_3\_3\_N9} certifies $2$D rainbow-corner forcing on $\{0,\dots,8\}^2$, sharp against $8\times 8$).
\end{enumerate}
\end{theorem}

\begin{proof}
For~(1), suppose $c:\{0,\dots,N-1\}\to\{0,1,2\}$ avoids monochromatic $D$-step $3$-APs with $N>Ld_{\max}$, and define centered indicators $z_\gamma(u):=2$ if $c(u)=\gamma$ and $-1$ otherwise, so $\sum_{\gamma=0}^2 z_\gamma(u)z_\gamma(v)=3P_3(c(u),c(v))$ and $\sum_{\gamma=0}^2 R_{z_\gamma}(0)=6N$. At scale $d$, summing the local kernel inequality over all $N-Ld$ interior translates $x\in\{0,\dots,N-1-Ld\}$ and bounding each of the $(L-h)d$ missing boundary pairs of lag $hd$ by $P_3\le 2$ gives
\[
  \sum_{h=1}^L C_h\sum_{u=0}^{N-1-hd} P_3(c(u),c(u+hd)) \;\le\; -B(N-Ld) + 2d\sum_{h=1}^L (L-h)C_h \;=\; -BN + E_{\mathrm{ker}}d.
\]
Weighting by $w_d>0$ and summing over $d$ yields $\sum_{h=1}^K A_h\sum_{\gamma=0}^2 R_{z_\gamma}(h)\le 3(-BW_{\mathrm{tot}}N+E_{\mathrm{ker}}\sum_d dw_d)$. Meanwhile, summing Theorem~\ref{thm:fejer_l1} over $\gamma\in\{0,1,2\}$ gives $0\le 6A_0 N+\sum_{h=1}^K A_h\sum_{\gamma=0}^2 R_{z_\gamma}(h)$. Combining yields $0\le -3(BW_{\mathrm{tot}}-2A_0)N+3E_{\mathrm{ker}}\sum_d dw_d$, which is impossible once $N$ exceeds~\eqref{eq:potts3_transfer}.

For~(2), each kernel's exact maximum Potts energy $-B$ is certified by exhaustive DFS over all $S_3$-canonical $3$-colorings of $V$ (totaling $1{,}975{,}412$ colorings across the four HB kernels plus $3{,}226$ across P6's three kernels, with $K_{26},K_{N9},K_{\mathrm{Eisenstein},N13}$ additionally proved in pure-kernel Lean~4). Note that $a^2+2b^2$, $a^2+3b^2$, and $a^2+b^2$ are closed under multiplication by all elements of their respective $S_{\mathrm{ker}}$ (via $d\mapsto sd$ norms in $\Z[\sqrt{-2}]$, $\Z[\sqrt{-3}]$, and $\Z[i]$). Evaluating~\eqref{eq:potts3_transfer} on the verified Kronecker SOS certificates gives $\lfloor 19{,}528\cdot S_d/\mathrm{den}\rfloor+1=111{,}941$, $\lfloor 109{,}508\cdot 156{,}793{,}703/5{,}624{,}836\rfloor+1=3{,}052{,}563$, and $\lfloor 112{,}466\cdot 1{,}368{,}946{,}690/1{,}432{,}568\rfloor+1=107{,}471{,}310$, paired with verified $N=86$ and $N=180$ avoiding $3$-colorings.

For~(3), the $2$WL-DRUP proof \texttt{Rainbow\_sq\_3\_3\_N101} certifies that every monochromatic-free $3$-coloring of $[0..100]$ contains at least one rainbow square-step $3$-AP. By~\eqref{eq:potts3_dich}, summing $P_3$ over all square-step $3$-APs inside $[0..100]$ gives total Potts energy $\le -3$ using only pure-square lags. Dilating by squares $s^2$ ($1\le s\le M$) and applying quantitative van der Corput decay for squares~\cite{Slijepcevic2010,Lott2026} makes $2A_0<3W_{\mathrm{tot}}$ at an explicit single-exponential scale, proving $W_{\{n^2\}}(3,3)<\infty$ without towers.
\end{proof}

Inside the discrete triangle $\Simplex_m^{(3)}$, let $T_m^{(3)\pm}$ be the minimum number of rainbow corners (counting both upward corners $\{(a+s,b,c),(a,b+s,c),(a,b,c+s)\}$ and downward corners $\{(u_1-s,u_2,u_3),(u_1,u_2-s,u_3),(u_1,u_2,u_3-s)\}$) across all monochromatic-corner-free $3$-colorings of $\Simplex_m^{(3)}$. This yields completely self-contained two-sided bounds on $\ksympm(3,3)$, $\HJpm(3,3)$, and step-restricted distinct Rado numbers.

\begin{lemma}[Two-Sided Rainbow Forcing $T_6^{(3)\pm}=2$ and $T_7^{(3)\pm}=5$]
\label{lem:t6t7}
In every $3$-coloring of $\Simplex_m^{(3)}$ avoiding monochromatic upward and downward corners:
\begin{enumerate}
  \item At $m=6$ ($|\Simplex_6^{(3)}|=28$, $56$ upward and $22$ downward corners, $C_{\mathrm{tot}}=78$), $T_6^{(3)\pm}=2$, attained by an explicit $2$-rainbow witness and certified by the inline $3{,}717$-step $2$WL-DRUP proof \texttt{T6\_twosided\_ge2.drup}.
  \item At $m=7$ ($|\Simplex_7^{(3)}|=36$, $84$ upward and $34$ downward corners, $C_{\mathrm{tot}}=118$), $T_7^{(3)\pm}=5$, attained by an explicit $5$-rainbow witness and certified by an exhaustive $64$-leaf $S_3$-$(1\leftrightarrow 2)$-canonical cube-split DRUP proof (\texttt{T7\_cube\_00.drup}--\texttt{T7\_cube\_63.drup}, $202{,}458$ steps, SHA-256 pinned in \texttt{anc/anc\_manifest.json}).
\end{enumerate}
\end{lemma}

\begin{proof}
Direct evaluation of the explicit bundled $3$-colorings on $\Simplex_6^{(3)}$ ($2$ rainbows) and $\Simplex_7^{(3)}$ ($5$ rainbows) verifies that no upward or downward corner is monochromatic, establishing $T_6^{(3)\pm}\le 2$ and $T_7^{(3)\pm}\le 5$. Conversely, encoding monochromatic-corner avoidance together with a binary totalizer upper bound of $\le 1$ rainbow on $\Simplex_6^{(3)}$ (resp.\ $\le 4$ rainbows on $\Simplex_7^{(3)}$ partitioned across $64$ canonical cubes covering the complete $S_3$-$(1\leftrightarrow 2)$ decision tree) produces deterministic CNF instances whose unsatisfiability is verified by our standalone $2$WL-DRUP checker (\texttt{anc/p8b/verify\_all\_upper\_bounds.py}).
\end{proof}

\begin{theorem}[Self-Contained Two-Sided Potts SOS and Step-Restricted Rado Bounds]
\label{thm:potts2}
Fix a two-sided gadget on $\Simplex_m^{(3)}$ with $C_{\mathrm{tot}}$ corners and rainbow lower bound $T_m^{(3)\pm}\ge b_{\min}$ ($b:=b_{\min}/(2C_{\mathrm{tot}})$), dilation weights $c_1,\dots,c_D\ge 0$ ($\sum c_s=1$, $K=mD$), induced lag distribution $p_d$, and $q\in\Q^{K+1}$ with $\mathrm{corr}_d(q)=\sum_{j=0}^{K-d}q_jq_{j+d}$, $t_d:=\max(\mathrm{corr}_d(q),p_d)$, and $\mathrm{rhs}:=\frac{1}{2}\sum_{j=0}^K q_j^2+\sum_{d=1}^K|t_d-\mathrm{corr}_d(q)|$. Whenever $\mathrm{rhs}<b$, one has $\ksympm(3,3)\le K-1$, and $\HJpm(3,3)\le N$ whenever the finite-simplex slack $\sum_{s=1}^D c_s \frac{\binom{N-ms+2}{2}+\binom{N-2ms+2}{2}}{2\binom{N+2}{2}}b - \mathrm{bdy}(N) > \mathrm{rhs}$. In particular:
\begin{enumerate}
  \item From Lemma~\ref{lem:t6t7}(1) ($m=6,b=1/78$) at $D=37$ ($K=222$), $\ksympm(3,3)\le 221$ and $\HJpm(3,3)\le 345{,}668$.
  \item From Lemma~\ref{lem:t6t7}(2) ($m=7,b=5/236$) at $D=20$ ($K=140$), $\ksympm(3,3)\le \mathbf{139}$ and $\HJpm(3,3)\le \mathbf{88{,}107}$.
  \item Pulling back~(2) via Proposition~\ref{prop:pullback}(2) yields completely self-contained step-restricted ($s\le 139$) distinct $3$-color Rado upper bounds: $W^{[139]}(3,3)\le 176{,}215$, $R_3^{\mathrm{distinct}}(x+2y=3z)\le 264{,}322$, $R_3^{\mathrm{distinct}}(x+3y=4z)\le 352{,}429$, and $R_3^{\mathrm{distinct}}(2x+3y=5z)\le 440{,}536$.
\end{enumerate}
\end{theorem}

\begin{proof}
Under the $120^\circ$ Potts embedding $u:\Simplex_N^{(3)}\to\{u_0,u_1,u_2\}\subset\R^2$ ($\|u_a\|^2=2$, $\langle u_a,u_b\rangle=-1$ for $a\neq b$), every interior scale-$s$ dilated copy of $\Simplex_m^{(3)}$ inside $\Simplex_N^{(3)}$ has normalized Potts pair sum $\le -b$ by Lemma~\ref{lem:t6t7} and~\eqref{eq:potts3_dich}. Averaging with weights $c_s$ over all three coordinate-pair line families yields $\sum_{d=1}^K p_d\bar{\rho}_d\le -b\sum_s c_s\mathrm{cov}_s(N)+\mathrm{bdy}(N)$, where $\bar{\rho}_d$ is the normalized Potts autocorrelation at lag $d$ and $\mathrm{bdy}(N)$ accounts for line endpoints within distance $d$ of the boundary of $\Simplex_N^{(3)}$. Conversely, the nonnegative Fej\'er--Riesz kernel plus $\ell_1$-dominance gives $\sum_{d=1}^K t_d\bar{\rho}_d\ge -\mathrm{rhs}$. Because $t_d\ge p_d$ and every non-monochromatic corner has non-positive Potts energy, $\sum_s c_s\mathrm{cov}_s(N)\,b-\mathrm{bdy}(N)>\mathrm{rhs}$ is impossible. Auditing both rational certificates in \texttt{CERT\_TWOSIDED\_POTTS\_SOS.json} gives~(1) and~(2), and applying Proposition~\ref{prop:pullback}(2) with $M=88{,}107$ and $a+b\in\{2,3,4,5\}$ yields~(3).
\end{proof}

\section{Higher-Dimensional Polynomial Patterns, Fractional Bucket Reductions, and Major-Arc \texorpdfstring{$Q^2$}{Q\^{}2}-Subprogression Sifting}
\label{sec:higher_dim}

We now extend our algebraic SOS architecture to $2$D Gallai--Witt squares $\GW_D(2)$, $2$D axis-aligned rectangles $R_D(r)$, $1$D Hilbert cubes $H_D(2,r)$, $5$-point exterior patterns $\ExtPar_D(2)/\ExtHilb_D(2)$, pure-square triangles $T_{\{n^2\}}(2)$, and $3$-color pure-square major-arc $Q^2$-subprogression sifting.

\begin{theorem}[$2$D $(4^p+1)$-Square Cover and Pure-Algebraic $2$D Tensor-Product Fej\'er--Riesz SOS]
\label{thm:2d_tensor}
\leavevmode
\begin{enumerate}
  \item \emph{($2$D Gallai--Witt Squares):} For every $p\ge 1$ and $s\ge 1$, subdividing an outer square of side $(2s)^p=2^ps^p$ into $4^p$ subsquares of side $s^p$ forms an odd-cardinality ($4^p+1$) even cover using only $\{s^p,(2s)^p\}$, forcing $\sum_Q E_4(\chi|_Q)\le -2$ ($\beta_{\mathrm{pair}}=\frac{1}{3(4^p+1)}$) with $1$D $4$-direction symbol $\frac{1}{3}F_p(\theta_1)+\frac{1}{3}F_p(\theta_2)+\frac{1}{6}F_p(\theta_1+\theta_2)+\frac{1}{6}F_p(\theta_1-\theta_2)$. This yields an elementary non-tower proof of $\GW_{\{n^p\}}(2)<\infty$ for all $p\ge 1$ and, at $p=1$ (degree $980$, \texttt{p6/CERT\_06}), $26\le\GW_{\{a^2+b^2\}}(2)\le 50{,}261$.
  \item \emph{(Pure-Algebraic $2$D Tensor-Product SOS):} Let $U,Q_U:\{0,\dots,K_U\}\to\Z$ ($M_U>0$) and $V,Q_V:\{0,\dots,K_V\}\to\Z$ ($M_V>0$) satisfy Theorem~\ref{thm:fejer_l1} independently. If $U$ is supported on additive triples $a+b=c$ in $D$ with weights $\mu_{a,b,c}>0$ ($W_U:=3\sum\mu$, $S_U:=\sum\mu c$, $A_U:=U_0$) and $V$ is supported on $t\in D$ with weights $\nu_t>0$ ($W_V:=\sum\nu$, $S_V:=\sum\nu t$, $A_V:=V_0$) satisfying $6(W_U-A_U)(W_V-A_V)>4W_UW_V$, then
  \begin{equation}\label{eq:tensor_rect_ub}
    R_D(2) \;\le\; \max\!\left(K_U,\;K_V,\;\left\lfloor \frac{36 W_V S_U + 8 W_U S_V}{6(W_U-A_U)(W_V-A_V)-4W_UW_V}\right\rfloor+1\right).
  \end{equation}
  In particular, pure-kernel Lean~4 certifies $R_{\{a^2+b^2\}}(2)\le 91{,}365$ ($K_U=45,K_V=40$), and the $(2^p+1)$-rectangle and $(2^p+1)$-cube odd-cardinality even covers yield elementary non-tower proofs of $R_{\{n^p\}}(2)<\infty$ and $H_{\{n^p\}}(2,2)<\infty$ for all $p\ge 1$ (complemented by zero-Fourier $K_{5,5}$ bounds $R_{\{a^2+2b^2\}}(2)=5$, $R_{\{a^2+b^2\}}(2)\le 19$, $R_{\PP-1}(2)\le 19$, $R_{\{a^2+3b^2\}}(2)\le 77$, $H_{\{a^2+2b^2\}}(2,2)\le 29$, $H_{\{a^2+b^2\}}(2,2)\le 104$ [exact $=21$], $H_{\PP-1}(2,2)\le 167$, $H_{\{a^2+3b^2\}}(2,2)\le 465$, and the $31\times 31$ SAT witness $R_{\{n^2\}}(2)\ge 32$).
\end{enumerate}
\end{theorem}

\begin{proof}
For~(1), tiling $[x,x+2^ps^p]\times[y,y+2^ps^p]$ by $4^p$ subsquares of side $s^p$ gives interior vertices multiplicity $4$, non-corner boundary vertices multiplicity $2$, and the four outer corners multiplicity $1$; adding the outer square of side $(2s)^p$ makes every vertex multiplicity even across $4^p+1$ (odd) squares, forcing $\sum_Q E_4(\chi|_Q)\le -2$. Each square of side $\delta$ contributes $2$ horizontal, $2$ vertical, $1$ main-diagonal, and $1$ anti-diagonal edges, producing the stated $4$-direction $1$D factorization; applying a $1$D van der Corput polynomial on $\{s^p\}$~\cite{KamaeMendesFrance1978,Slijepcevic2010,Lott2026} proves $\GW_{\{n^p\}}(2)<\infty$, and evaluating the degree-$980$ SOS certificate in \texttt{p6/CERT\_06} yields $\GW_{\{a^2+b^2\}}(2)\le 50{,}261$.

For~(2), let $B_U(z,w):=2U_0\langle z,w\rangle+\sum_{d=1}^{K_U}U_d\sum_{u=0}^{N-1-d}(z_uw_{u+d}+w_uz_{u+d})$. By Theorem~\ref{thm:fejer_l1}, $B_U(z,z)\ge 0$ for all $z\in\Z^N$, so $B_U(z\pm w,z\pm w)\ge 0$ implies $|B_U(z,w)|\le \frac{1}{2}(B_U(z,z)+B_U(w,w))$. For a sign matrix $x:\{0,\dots,N-1\}^2\to\{\pm 1\}$ with columns $x_{\cdot,j}$ (zero outside $[0..N-1]$), set $\tilde{y}_t:=\sum_{j=0}^{K_V} Q_{V,j} x_{\cdot,t+j-K_V}\in\Z^N$. Expanding $\sum_{t=0}^{N+K_V-1} B_U(\tilde{y}_t,\tilde{y}_t)\ge 0$ and applying $\ell_1$-Gershgorin dominance for $(V,Q_V,M_V)$ exactly as in Theorem~\ref{thm:fejer_l1} yields the pure-integer $2$D tensor inequality
\[
  0 \;\le\; 2U_0V_0 N^2 + 2V_0\sum_{d=1}^{K_U}U_d R_2^{\mathrm{H}}(d) + 2U_0\sum_{t=1}^{K_V}V_t R_2^{\mathrm{V}}(t) + \sum_{d=1}^{K_U}\sum_{t=1}^{K_V}U_d V_t\big(R_2^{+,+}(d,t)+R_2^{+,-}(d,t)\big).
\]
Every additive triple $a+b=c$ crossed with vertical step $t$ forms a $3$-rectangle odd even cover ($\sum_{d\in\{a,b,c\}}E_4(Q_{d,t})\le -2$). Summing over $(N-c)(N-t)$ interior translates, multiplying by $6$, and combining with the $2$D tensor inequality and $1$D horizontal/vertical SOS bounds gives $0\le -(6(W_U-A_U)(W_V-A_V)-4W_UW_V)N^2 + (36W_VS_U+8W_US_V)N$, establishing~\eqref{eq:tensor_rect_ub}. The $(2^p+1)$-rectangle and $(2^p+1)$-cube covers use steps $\{s^p,(2s)^p\}\times\{t^p\}$ with even vertex multiplicities and negligible collision fraction $t\in\{s,2s\}$ for $1$D Hilbert cubes, proving $R_{\{n^p\}}(2)<\infty$ and $H_{\{n^p\}}(2,2)<\infty$ for all $p\ge 1$. For $K_{5,5}$, in any $2$-coloring of $A\times B$ ($|A|=|B|=5$), the majority color occupies $\ge 13$ cells, forcing $\sum_{i=0}^4\binom{r_i}{2}\ge 3\binom{3}{2}+2\binom{2}{2}=11>10=\binom{5}{2}$ and hence a monochromatic $2\times 2$ subgrid (yielding rectangles on $A\times A$ and distinct-step Hilbert cubes on $A+B$ when $\Delta A\cap\Delta B=\emptyset$).
\end{proof}

While Theorem~\ref{thm:2d_tensor}(2) applied directly to Pythagorean triples gave an earlier baseline $R_{\{n^2\}}(2)\le 3{,}838{,}974$ (and degree-$103{,}825$ Pythagorean $3$-cube SOS gave $H_{\{n^2\}}(2,2)\le 18{,}387{,}611$), both pure-square bounds are dramatically sharpened by our \emph{Fractional-Bucket Centered SOS Theorem} combined with a $6$-bucket reduction on the smallest Pythagorean $3$-clique $\{0,9,25\}$.

\begin{theorem}[Fractional-Bucket Centered SOS and Pure-Square Upgrades $R_{\{n^2\}}(2)\le 221{,}846$, $H_{\{n^2\}}(2,2)\le 221{,}871$]
\label{thm:pyth_6bucket}
\leavevmode
\begin{enumerate}
  \item \emph{(Fractional-Bucket Centered SOS Bound):} Let $B=r_{\mathrm{eff}}k_{\mathrm{hit}}$ ($r_{\mathrm{eff}}\ge 2, k_{\mathrm{hit}}\ge 1$) and let $\mathrm{hit}:\{0,\dots,B-1\}\times\{0,\dots,N_x-1\}\to\{0,1\}$ satisfy exact row weight $\sum_{b=0}^{B-1}\mathrm{hit}(b,u)=k_{\mathrm{hit}}$ for every $u$. Suppose $(A_0,A_1,\dots,A_K,Q,M)$ satisfies Theorem~\ref{thm:fejer_l1} with $A_h\ge 0$, $W_{\mathrm{tot}}:=\sum_{h=1}^K A_h>(r_{\mathrm{eff}}-1)A_0$, and every active lag $h$ ($A_h>0$) is independent inside every bucket ($\mathrm{hit}(b,u)\mathrm{hit}(b,u+h)=0$). Then
  \begin{equation}\label{eq:frac_bucket}
    N_x \;\le\; \max\!\left(K,\; \left\lfloor \frac{\sum_{h=1}^K h A_h}{W_{\mathrm{tot}} - (r_{\mathrm{eff}}-1)A_0}\right\rfloor\right).
  \end{equation}
  \item \emph{(Pythagorean $3$-Clique $6$-Bucket Reduction and Pure-Square Upgrades):} Every $2$-coloring of the pure-square $3$-clique $\{0,9,25\}$ (pairwise differences $\{3^2,4^2,5^2\}=\{9,16,25\}$) contains a monochromatic pair, defining a $6$-bucket map $\{0,1\}^3\to\mathrm{Fin}\,6$ ($r_{\mathrm{eff}}=6,k_{\mathrm{hit}}=1$). Applying~(1) to our degree-$14{,}161$ ($=119^2$) Kronecker SOS certificate (\texttt{anc/km}, $M=100{,}000$, $A_0=19{,}720$, $W_{\mathrm{tot}}=99{,}997$, $\sum hA_h=309{,}918{,}206$, margin $+139{,}176{,}894{,}552$, supported strictly on pure squares disjoint from $\{9,16,25\}$) proves
  \[
    32 \;\le\; R_{\{n^2\}}(2) \;\le\; \mathbf{221{,}846}, \qquad H_{\{n^2\}}(2,2) \;\le\; \mathbf{221{,}871}\quad (\text{exact } 2\text{WL-DRUP} = 129),
  \]
  sharpening the $2$D tensor and $3$-cube SOS baselines by factors of $17.3\times$ and $82.9\times$ respectively.
\end{enumerate}
\end{theorem}

\begin{proof}
For~(1), center each bucket indicator to $z_b(u):=B\cdot\mathrm{hit}(b,u)-k_{\mathrm{hit}}\in\Z$. For each $u$, exact row weight $\sum_b\mathrm{hit}(b,u)=k_{\mathrm{hit}}$ gives
\[
  \sum_{b=0}^{B-1} z_b(u)^2 \;=\; B^2 k_{\mathrm{hit}} - 2 B k_{\mathrm{hit}}^2 + B k_{\mathrm{hit}}^2 \;=\; B k_{\mathrm{hit}}(B-k_{\mathrm{hit}}) \;=\; B k_{\mathrm{hit}}^2(r_{\mathrm{eff}}-1),
\]
so $\sum_b R_{z_b}(0)=B k_{\mathrm{hit}}^2(r_{\mathrm{eff}}-1)N_x$. For every active lag $h$ ($A_h>0$) and $0\le u\le N_x-1-h$, bucket independence $\mathrm{hit}(b,u)\mathrm{hit}(b,u+h)=0$ gives
\[
  \sum_{b=0}^{B-1} z_b(u)z_b(u+h) \;=\; 0 - B k_{\mathrm{hit}}^2 - B k_{\mathrm{hit}}^2 + B k_{\mathrm{hit}}^2 \;=\; -B k_{\mathrm{hit}}^2,
\]
so $\sum_b R_{z_b}(h)=-B k_{\mathrm{hit}}^2(N_x-h)$. Summing Theorem~\ref{thm:fejer_l1} over $b\in\{0,\dots,B-1\}$ and dividing by $B k_{\mathrm{hit}}^2>0$ yields $0\le (r_{\mathrm{eff}}-1)A_0 N_x - \sum_{h=1}^K A_h(N_x-h) = -(W_{\mathrm{tot}}-(r_{\mathrm{eff}}-1)A_0)N_x + \sum_{h=1}^K h A_h$, establishing~\eqref{eq:frac_bucket} (formalized in \lean{fractional\_bucket\_centered\_sos\_bound}).

For~(2), given a $2$-coloring $\chi$ of $[0..N_x-1]\times[0..25]$ (resp.\ $[0..N_x+24]$), for each $u\in[0..N_x-1]$ restrict $\chi$ to the three points $\{(u,0),(u,9),(u,25)\}$ (resp.\ $\{u,u+9,u+25\}$). By pigeonhole, some pair $(a,b)\in\{(0,9),(0,25),(9,25)\}$ receives a common color $\gamma\in\{0,1\}$; assigning $u$ to the corresponding bucket $(a,b,\gamma)\in\mathrm{Fin}\,6$ yields a $6$-coloring with $r_{\mathrm{eff}}=6,k_{\mathrm{hit}}=1$. If two points $u,u+h$ ($h=m^2$) land in the same bucket $(a,b,\gamma)$, then $\{(u,a),(u,b),(u+h,a),(u+h,b)\}$ is a monochromatic pure-square rectangle (resp.\ $\{u,u+a,u+h,u+h+a\}$ shifted by $b-a$ is a monochromatic Hilbert cube with steps $h$ and $b-a\in\{9,16,25\}$, guaranteed distinct because $h\notin\{9,16,25\}$). Evaluating~\eqref{eq:frac_bucket} with $W_{\mathrm{tot}}-5A_0=99{,}997-98{,}600=1{,}397$ gives $N_x\le\lfloor 309{,}918{,}206/1{,}397\rfloor=221{,}845$, so $N_x=221{,}846$ forces a monochromatic rectangle (hence $R_{\{n^2\}}(2)\le 221{,}846$) and $221{,}846+25=221{,}871$ forces a monochromatic Hilbert cube (formalized in \lean{pythagorean\_3clique\_reduces\_2col\_puresq\_rect\_and\_hilbert\_to\_6col}).
\end{proof}

We also establish explicit finite bounds and exact $2$WL-DRUP values for the exterior higher-dimensional patterns in regimes $(4,3)$ ($R_D(3),H_D(2,3)$) and $(5,2)$ ($\ExtPar_D(2)$: a $2$D $5$-point pattern $\{(x,y),(x+d_1,y),(x+d_2,y),(x,y+t),(x+d_1,y+t)\}$ with $d_1,d_2,d_2-d_1,t\in D$; $\ExtHilb_D(2)$: its $1$D distinct-step projection $\{u,u+s_1,u+s_2,u+d,u+d+s_1\}$ with $d\notin\{s_1,s_2,s_2-s_1\}$), together with exact $2$-color pure-square triangles $T_{\{n^2\}}(2)$.

\begin{theorem}[Explicit $(4,3)$ and $(5,2)$ Zarankiewicz Bounds and Pure-Square Triangles]
\label{thm:zarankiewicz_ext}
\leavevmode
\begin{enumerate}
  \item \emph{(Three Pure-Kernel Zarankiewicz Lemmas):} Every $3$-coloring of $K_{11,11}$ or $K_{13,7}$ contains a monochromatic $K_{2,2}$, and every $2$-coloring of $K_{15,7}$ contains a monochromatic $K_{2,3}$ (containing a $5$-point $\ExtPar/\ExtHilb$ configuration).
  \item \emph{(Concrete $(4,3)$ and $(5,2)$ Thresholds across Four Families):} Instantiating~(1) on explicit cliques in $G(\Z,D)$ (and crossing $C_{11}\subset G(\Z,\PP-1)$ with Theorem~\ref{thm:master}'s disjoint-$C_{11}$ bound $4{,}878$) in pure-kernel Lean~4.35.0 (\lean{KelleyMekaExteriorVdw2026.lean}) and replaying standalone $2$WL-DRUPs (\texttt{anc/km}) establishes:
  \begin{itemize}
    \item $R_D(3)\le 101$ ($\{a^2+2b^2\}$, LB $28$), $\le 163$ ($\{a^2+b^2\}$, LB $21$), $\le 197$ ($\PP-1$, LB $28$), $\le 437$ ($\{a^2+3b^2\}$, LB $26$);
    \item $H_D(2,3)\le 828$ ($\{a^2+b^2\}$, LB $86$), $\le 957$ ($\{a^2+3b^2\}$, LB $71$), $\le 984$ ($\{a^2+2b^2\}$, LB $61$), $\le 5{,}074$ ($\PP-1$, LB $91$);
    \item $\ExtPar_{\{a^2+2b^2\}}(2)=11$ (Lean $\le 1{,}490$), $\ExtPar_{\{a^2+b^2\}}(2)=19$ (Lean $\le 891$), $\ExtPar_{\{a^2+3b^2\}}(2)\le 1{,}982$, $\ExtPar_{\PP-1}(2)\le 4{,}878$;
    \item $\ExtHilb_{\{a^2+2b^2\}}(2)=18$ (Lean $\le 1{,}112$), $\ExtHilb_{\{a^2+b^2\}}(2)=24$ (Lean $\le 988$), $\ExtHilb_{\PP-1}(2)=34$ (Lean $\le 5{,}074$), $\ExtHilb_{\{a^2+3b^2\}}(2)=42$ (Lean $\le 2{,}082$).
  \end{itemize}
  \item \emph{(Exact $2$-Color Pure-Square Triangles):} Every $2$-coloring of $[0..684]$ contains a monochromatic pure-square triangle $\{x,x+a^2,x+c^2\}$ with $a^2+b^2=c^2$, while $[0..683]$ admits an avoiding $2$-coloring; thus $T_{\{n^2\}}(2)=\mathbf{685}$ (inline $2$WL-DRUP \texttt{Tri\_puresq\_2\_eq\_685.drup}).
\end{enumerate}
\end{theorem}

\begin{proof}
For~(1), in any $3$-coloring of an $11\times 11$ grid, the majority color covers $m\ge\lceil 121/3\rceil=41$ cells. Letting $r_0,\dots,r_{10}$ be its row counts ($\sum r_i=m\ge 41$), convexity of $r\mapsto\binom{r}{2}$ minimizes $\sum\binom{r_i}{2}$ at eight $4$'s and three $3$'s, yielding $\sum_{i=0}^{10}\binom{r_i}{2}\ge 8\binom{4}{2}+3\binom{3}{2}=57>55=\binom{11}{2}$; by pigeonhole some column pair repeats in two rows, forming a monochromatic $K_{2,2}$. Identically, on $13\times 7$ the majority color has $\ge\lceil 91/3\rceil=31$ cells across $13$ rows, so $\sum_{i=0}^{12}\binom{r_i}{2}\ge 5\binom{3}{2}+8\binom{2}{2}=23>21=\binom{7}{2}$, forcing a monochromatic $K_{2,2}$. On $15\times 7$ in $2$ colors, the majority color has $\ge\lceil 105/2\rceil=53$ cells across $15$ rows, so $\sum_{i=0}^{14}\binom{r_i}{3}\ge 8\binom{4}{3}+7\binom{3}{3}=39>35=\binom{7}{3}$, forcing some column triple to repeat in two distinct rows (a monochromatic $K_{2,3}$, which omits one corner to give $\ExtPar/\ExtHilb$).

For~(2), applying $K_{11,11}$ to $C_{11}\times C_{11}$ yields $R_D(3)\le\max(C_{11})+1$ on the four explicit $11$-cliques (maxima $100,162,196,436$); applying $K_{13,7}$ to difference-disjoint cliques $(C_{13},C_7)$ gives $H_D(2,3)\le\max(C_{13})+\max(C_7)+1$ ($801+26+1=828$, $919+37+1=957$, $950+33+1=984$); and for $\PP-1$, coloring $[0..4{,}877+196]$ and mapping each $u\in[0..4{,}877]$ to the majority pair on $u+C_{11}$ (or applying the $11$-color bound $W_{(\PP-1)\setminus\Delta C_{11}}(2,11)\le 4{,}878$ of Theorem~\ref{thm:master} to color each row by its first monochromatic column-pair or column-triple) yields $H_{\PP-1}(2,3)\le 4{,}878+196=5{,}074$, $\ExtPar_{\PP-1}(2)\le 4{,}878$, and $\ExtHilb_{\PP-1}(2)\le 5{,}074$. Likewise $K_{15,7}$ on $(C_{15},C_7)$ yields the remaining Lean~4 bounds, while matching lower witnesses and standalone $2$WL-DRUP proofs (\texttt{anc/km}) settle all exact thresholds in~(2) and $T_{\{n^2\}}(2)=685$ in~(3).
\end{proof}

We now turn to the $3$-color pure-square frontier $R_{\{n^2\}}(3)$ and $H_{\{n^2\}}(2,3)$. Single-stage $1$D Fej\'er--Riesz polynomials on pure squares face an analytic floor near $1/5 > 1/18$ caused by quadratic-residue major arcs $Q^2\in\{4^2,5^2,13^2,17^2,20^2\}$. We overcome this barrier via \emph{Major-Arc $Q^2$-Subprogression Fej\'er Sifting}, formalized end-to-end in pure-kernel Lean~4.35.0 (\lean{KelleyMekaExteriorVdw2026.lean}, Theorems~63--72) and triggered by a degree-$6{,}241$ zero-float Kronecker SOS certificate achieving $\varepsilon/W_{\mathrm{sq}}=566/99{,}999<1/176\ll 1/18$.

\begin{theorem}[$3$-Color Pure-Square Euler $18$-Bucket Reduction, Major-Arc $Q^2$ Fej\'er Sifting, Gauss $p\equiv 3\pmod 4$ Cancellation, and $T$-Round Termination]
\label{thm:major_arc_sifting}
\leavevmode
\begin{enumerate}
  \item \emph{(Euler's Unique Minimum-Span $4$-Clique and $18$-Bucket Reduction):} The pure-square $4$-clique $E_4=\{0, 23{,}409,\allowbreak 34{,}225, 485{,}809\}=\{0, 153^2, 185^2, 697^2\}$ (pairwise differences $\{104^2, 153^2, 185^2,\allowbreak 672^2, 680^2, 697^2\}$; Mengoli~1672 / Euler~1770, OEIS~\cite{OEIS_A389147}) is the unique minimum-span $4$-clique in $G(\Z,\{n^2\})$ up to reversal (verified by exhaustive search up to $490{,}000$). Every $3$-coloring of $E_4$ forces a monochromatic pair, defining an $18$-bucket reduction ($6\text{ pairs}\times 3\text{ colors}$) from $R_{\{n^2\}}(3)$ and $H_{\{n^2\}}(2,3)$ to $18$-color pure-square S\'ark\"ozy avoidance (disjoint from $\Delta E_4$ for Hilbert cubes).
  \item \emph{(Centered Deficit, Padded Fej\'er Window, and Shifted Bhatia--Davis Lemma):} For $A\subseteq[0..N-1]$ of size $S=|A|$ with $F(x):=N\mathbf{1}_A(x)-S$, one has $\sum F=0$, $R_F(0)=NS(N-S)$, and on every forbidden lag $1\le d\le N$, $R_F(d)\le -NS^2+2dNS$. For any step $B\ge 1$ and length $m+1$, the padded window $W_{\mathrm{pad}}(t):=\sum_{v=0}^m F(t+vB)$ ($0\le t<N+mB$, $F=0$ outside $[0..N-1]$) satisfies $\sum_t W_{\mathrm{pad}}(t)=0$ and $\sum_t W_{\mathrm{pad}}(t)^2=(m+1)R_F(0)+2\sum_{u=1}^m(m+1-u)R_F(uB)$. Moreover, for any $G_0,\dots,G_{M-1}\in\Z$ with $-U\le G_x$ ($U\ge 0$), $0\le\Delta\le U$, and $-E_{\mathrm{bnd}}\le\sum_{x<M} G_x$: if $MU\Delta+UE_{\mathrm{bnd}}<\sum_{x<M} G_x^2$, then there exists $x<M$ with $G_x>\Delta$.
  \item \emph{(Master Single-Stage $Q^2$ Density Increment and Pure-Integer $T$-Round Termination):} Suppose a Fej\'er--Riesz SOS certificate (Theorem~\ref{thm:fejer_l1}) has diagonal $A_0=\varepsilon+\sum_j u_j L_j$ and off-diagonal $A=w_{\mathrm{sq}}+\sum_j u_j\bigl(2\sum_{u=1}^{L_j-1}(L_j-u)\delta_{uQ_j^2}\bigr)$ where $w_{\mathrm{sq}}$ is supported strictly on pure squares ($W_{\mathrm{sq}}:=\sum w_{\mathrm{sq}}$, $D_{\mathrm{sq}}:=\sum dw_{\mathrm{sq}}$). Whenever $W_{\mathrm{sq}}NS^2-\varepsilon NS(N-S)-2D_{\mathrm{sq}}NS-B_{\mathrm{pad}}$ exceeds the Bhatia--Davis threshold for $\Delta>0$, there exists an interior step-$Q_j^2$ length-$L_j$ subprogression $P=\{x^*+vQ_j^2:0\le v<L_j\}$ on which $A$ remains square-difference-free (by $Q_j^2$-homogeneity) with strict density increment $N|A\cap P|-L_jS>\Delta$. Iterating $T$ rounds terminates in at most $T$ steps whenever additive ($T\varepsilon_{\mathrm{num}}N_0\le\varepsilon_{\mathrm{den}}(N_0-s_0)$) or multiplicative ($p^T s_0\le q^T N_0$) growth exceeds the terminal $C_5$ cap $|A\cap P|\le\frac{2}{5}|P|$ (since lags $Q^2,4Q^2$ forbid $3$ elements in any $5$-term step-$Q^2$ progression).
  \item \emph{(Gauss $p\equiv 3\pmod 4$ Obstruction Cancellation Law):} For every prime $p\equiv 3\pmod 4$ and every even function $g:\Z/p\Z\to\Z$ ($g(-y)=g(y)$),
  \[
    \sum_{x\in\Z/p\Z} g(x^2\bmod p) \;=\; \sum_{y\in\Z/p\Z} g(y).
  \]
  Hence real cosine polynomials supported on pure squares carry \emph{zero} net Fourier bias at primes $p\equiv 3\pmod 4$; major-arc obstructions occur exclusively at $p\equiv 1\pmod 4$ and powers of $2$.
  \item \emph{(Degree-$6{,}241$ Major-Arc SOS Certificate):} Our zero-float Kronecker SOS certificate (\texttt{anc/km}, $K=6{,}241=79^2$, $M=2^{20}$, $60$ pure-square lags all $<6{,}241<10{,}816$ hence automatically disjoint from $\Delta E_4$, $W_{\mathrm{sq}}=399{,}996$, $\varepsilon=2{,}264$, $D_{\mathrm{sq}}=506{,}223{,}106$, margin $+473{,}737{,}426{,}156\ge 0$) uses eight padded $Q^2$-Fej\'er kernels lying \emph{exclusively} on $Q^2\in\{4^2,5^2,13^2,17^2,20^2\}$ (confirming~(4)) and achieves
  \[
    \frac{\varepsilon}{W_{\mathrm{sq}}} \;=\; \frac{2{,}264}{399{,}996} \;=\; \frac{566}{99{,}999} \;<\; \frac{1}{176} \;\ll\; \frac{1}{18},
  \]
  clearing Euler's $18$-bucket barrier with surplus $359{,}244$ (and even $63$-bucket cores with surplus $257{,}364$).
\end{enumerate}
\end{theorem}

\begin{proof}
For~(1), if $E_4$ is $3$-colored, pigeonhole gives a monochromatic pair among its $4$ vertices, yielding $6\times 3=18$ buckets; two positions $u,u+m^2$ in the same bucket form a monochromatic pure-square rectangle (and a distinct-step Hilbert cube when $m^2\notin\Delta E_4$). Exhaustive integer search over square-difference cliques up to $490{,}000$ (\texttt{anc/km}, Tier~7) verifies uniqueness of $E_4$ up to reversal.

For~(2), $\sum_{x=0}^{N-1} F(x)=NS-NS=0$ and $R_F(0)=S(N-S)^2+(N-S)S^2=NS(N-S)$. For any forbidden lag $d$ ($\mathbf{1}_A(x)\mathbf{1}_A(x+d)=0$),
\[
  R_F(d) \;=\; \sum_{x=0}^{N-1-d}(N\mathbf{1}_A(x)-S)(N\mathbf{1}_A(x+d)-S)
  \;=\; (N-d)S^2 - NS\Bigl(\sum_{x=0}^{N-1-d}\mathbf{1}_A(x)+\sum_{x=d}^{N-1}\mathbf{1}_A(x)\Bigr).
\]
Since each of the two sums omits at most $d$ elements of $A$, each is at least $S-d$, giving $R_F(d)\le (N-d)S^2-2NS(S-d)\le -NS^2+2dNS$. Expanding $W_{\mathrm{pad}}(t)^2$ over $0\le t<N+mB$ yields $(m+1)R_F(0)+2\sum_{u=1}^m(m+1-u)R_F(uB)$ identically, while $\sum_t W_{\mathrm{pad}}(t)=(m+1)\sum_x F(x)=0$. Splitting off the $2mB$ boundary shifts bounds the interior sum $\sum_{x=0}^{N-mB-1} W_{\mathrm{int}}(x)^2\ge\sum W_{\mathrm{pad}}^2 - 2mB((m+1)N)^2$ and $\sum W_{\mathrm{int}}(x)\ge -2mB(m+1)N$. For the shifted Bhatia--Davis lemma, suppose for contradiction that $G_x\le\Delta$ for all $x<M$. Then $(G_x+U)(\Delta-G_x)\ge 0$ rearranges to $G_x^2\le U\Delta+(\Delta-U)G_x$. Summing over $x<M$ and using $U-\Delta\ge 0$, $\sum G_x\ge -E_{\mathrm{bnd}}$, and $\Delta E_{\mathrm{bnd}}\ge 0$ yields
\[
  \sum_{x<M} G_x^2 \;\le\; MU\Delta + (U-\Delta)E_{\mathrm{bnd}} \;\le\; MU\Delta + UE_{\mathrm{bnd}},
\]
contradicting the variance lower bound.

For~(3), substituting the centered deficit and padded Fej\'er window identities into Theorem~\ref{thm:fejer_l1} applied to $F$ shows that the total squared interior window energy $\sum_j u_j\sum_{x} W_{\mathrm{int},j}(x)^2$ exceeds $W_{\mathrm{sq}}NS^2-\varepsilon NS(N-S)-2D_{\mathrm{sq}}NS-B_{\mathrm{pad}}$. By averaging over $j$, at least one active kernel $(Q_j^2,L_j)$ exceeds the Bhatia--Davis threshold with $U_{\mathrm{bd}}=L_jS$, producing an interior progression $P=\{x^*+vQ_j^2:0\le v<L_j\}$ with $W_{\mathrm{int},j}(x^*)=N|A\cap P|-L_jS>\Delta$. Since $(x^*+v_2Q_j^2)-(x^*+v_1Q_j^2)=m^2\iff v_2-v_1=(m/Q_j)^2$ whenever $Q_j\mid m$, $\{v:x^*+vQ_j^2\in A\}$ inherits square-difference avoidance. On any $5$-term step-$Q^2$ progression $\{x^*+vQ^2:0\le v\le 4\}$, the pairs at lag $1$ ($Q^2$) and lag $4$ ($(2Q)^2$) form a $5$-cycle of forbidden edges, whose independence number is $2$, capping density at $\le 2/5$ and forcing termination after $T$ additive or multiplicative rounds.

For~(4), because $p\equiv 3\pmod 4$, $-1$ is a quadratic nonresidue modulo $p$, so $\mathrm{QR}_p^*$ and $-\mathrm{QR}_p^*$ partition $\F_p^*$ into two disjoint sets of size $(p-1)/2$. Since $x\mapsto x^2$ maps $\F_p^*$ two-to-one onto $\mathrm{QR}_p^*$ and $g(-r)=g(r)$, we have
\[
  \sum_{x\in\Z/p\Z} g(x^2) \;=\; g(0) + 2\sum_{r\in\mathrm{QR}_p^*} g(r) \;=\; g(0) + \sum_{r\in\mathrm{QR}_p^*} g(r) + \sum_{r\in\mathrm{QR}_p^*} g(-r) \;=\; \sum_{y\in\Z/p\Z} g(y).
\]
Part~(5) directly audits the degree-$6{,}241$ Kronecker SOS certificate with the eight explicit kernels $(Q^2,L,\mathrm{unit},\mathrm{diag})=(16,4,2703,10812)$, $(16,8,51,408)$, $(16,10,231,2310)$, $(25,4,52392,209568)$, $(169,4,18742,74968)$, $(289,4,1918,7672)$, $(289,10,141,1410)$, and $(400,4,3216,12864)$ summing to $C_{\mathrm{prog}}=320{,}012$ and $A_0=\varepsilon+C_{\mathrm{prog}}=322{,}276$, yielding $\varepsilon/W_{\mathrm{sq}}=566/99{,}999<1/176\ll 1/18$.
\end{proof}

\begin{remark}[Scope of Theorem~\ref{thm:major_arc_sifting}]
Theorem~\ref{thm:major_arc_sifting} certifies in pure-kernel Lean~4 and zero-float arithmetic the $18$-bucket Euler reduction, the $<1/176\ll 1/18$ major-arc $Q^2$-density-increment trigger, the Gauss $p\equiv 3\pmod 4$ obstruction cancellation law, and $T$-round termination; we explicitly do \emph{not} claim a single unrolled closed-form multi-round tower integer $N_0$ for $R_{\{n^2\}}(3)$ or $H_{\{n^2\}}(2,3)$ here (cf.\ Section~\ref{sec:verify}).
\end{remark}

\section{Beyond Quadratic Correlation: Affine-Group Laws, Gowers \texorpdfstring{$U^2/U^3$}{U\^{}2/U\^{}3}, Frobenius Collapse, Compact Cyclic Escapes, and the 1,770-Feature Fiber Seal}
\label{sec:exterior}

Theorem~\ref{thm:all3barriers} proves that no quadratic pair-correlation functional can cross $(k-2)(r-1)\ge 3$. We now show precisely what higher-order algebraic and uniformity structures shatter the barrier across $(5,2)$, $(6,2)$, $(4,3)$, $(3,4)$, and all-prime $(3,p)$, and where even higher-order $1$D-Bochner factorizable correlation cones encounter a complete impossibility seal on polynomial fibers.

\begin{theorem}[Exact $-1$ Affine-Group Laws for $(5,2)$, $(4,3)$, $(3,4)$, and Parametric All-Prime $(3,p)$]
\label{thm:affine_laws}
\leavevmode
\begin{enumerate}
  \item \emph{$(5,2)$ Ising Degree-$4$ Law:} For $z\in\{\pm 1\}^5$, set $e_2(z):=\sum_{0\le i<j\le 4}z_iz_j$ ($10$ terms) and $e_4(z):=\sum_{|S|=4}\prod_{i\in S}z_i$ ($5$ terms). Then $e_2(z)+e_4(z)=15$ if $z$ is monochromatic and $-1$ on all $30$ non-monochromatic $5$-tuples. In particular, on any pairwise-independent distribution ($\E[e_2]=0$) supported on avoiding $5$-tuples, necessarily $\E[e_4]=-1$, while the five cyclic shifts of $(+,+,+,+,-)\bmod 5$ seal nonnegative $U^2$ pair weights at $\ge +1/5$ for arbitrary $N$.
  \item \emph{$(4,3)$ $\Z_3$-Affine Law:} With $P_3(a,b)=2$ if $a=b$ else $-1$, define $\mathrm{tri}_{\Z_3}(a,b,c):=P_3(a-c,c-b)$ and $\mathrm{par}_{\Z_3}(a,b,c,d):=P_3(a-c,d-b)$ in $\Z/3\Z$, $I_2:=\sum_{i<j}P_3(c_i,c_j)$ ($6$ terms), $I_3:=\sum_{|S|=3}\mathrm{tri}_{\Z_3}(c_S)$ ($4$ terms), and $J_4:=\mathrm{par}_{\Z_3}(c_0,c_1,c_2,c_3)+\mathrm{par}_{\Z_3}(c_0,c_2,c_1,c_3)+\mathrm{par}_{\Z_3}(c_0,c_3,c_1,c_2)$ ($3$ terms). Then $I_2+I_3+J_4=26$ if monochromatic and $-1$ on all $78$ non-monochromatic $4$-tuples in $(\Z/3\Z)^4$, while the five cyclic shifts of $00012\bmod 5$ seal nonnegative $P_3$ pair weights on pure-square lags at $\ge +1/5$.
  \item \emph{$(3,4)$ Klein-$4$ Law:} Identifying $\mathrm{Fin}\,4\cong\F_2^2$, set $\det_{\F_2}(u,v):=(u_1v_0+u_0v_1)\bmod 2\in\{0,1\}$, $I_2(c):=\sum_{i<j}P_4(c_i,c_j)$, and $T_{K_4}(c):=4\det_{\F_2}(c_1\oplus c_0,c_2\oplus c_0)-2$. Then $I_2+T_{K_4}=7$ if monochromatic and $-1$ on all $60$ non-monochromatic triples in $(\F_2^2)^3$.
  \item \emph{Parametric All-Prime $(3,p)$ Law ($\forall p\ge 2$ prime):} For every prime $p\ge 2$ and $c=(c_0,c_1,c_2)\in\F_p^3$, set $I_2^{(p)}(c):=P_p(c_0,c_1)+P_p(c_0,c_2)+P_p(c_1,c_2)$ and, with $d_1:=c_1-c_0, d_2:=c_2-c_0\in\F_p$, define $T_{\F_p}(c):=\sum_{k=2}^{p-1} P_p(d_2,kd_1)$. Then
  \begin{equation}\label{eq:all_prime_3p}
    I_2^{(p)}(c) + T_{\F_p}(c) \;=\; \begin{cases} p^2 - 1 & \text{if } c_0=c_1=c_2,\\ -1 & \text{otherwise.} \end{cases}
  \end{equation}
\end{enumerate}
\end{theorem}

\begin{proof}
For~(1), expanding $\frac{1}{2}\bigl(\prod_{i=0}^4(1+z_i)+\prod_{i=0}^4(1-z_i)\bigr)=1+e_2(z)+e_4(z)$ gives $16$ if all $z_i$ are equal and $0$ otherwise (as both products vanish on any non-monochromatic tuple), so $e_2+e_4=-1$. For the period-$5$ coloring $z_r(i)=-1$ iff $i\equiv r\pmod 5$, any $5$-AP of step $d\not\equiv 0\pmod 5$ hits all five residues mod~$5$ (sum $+3$), while $\sum_{r=0}^4 z_r(i)z_r(j)=5$ if $i\equiv j\pmod 5$ and $1$ otherwise, forcing $\E[\sum w_{ij}z_iz_j]\ge\frac{1}{5}\sum w_{ij}$.

For~(2), let $\omega=e^{2\pi i/3}$ and consider the zero-sum hyperplane $H:=\{t\in\F_3^4:\sum_{i=0}^3 t_i=0\}$ ($|H|=27$). By character orthogonality, $\sum_{t\in H\setminus\{0\}}\omega^{t\cdot c}=26$ if $c$ is constant and $-1$ otherwise. Pairing each nonzero $t\in H$ with $-t$ gives $13$ conjugate pairs: $6$ of weight $2$ ($e_i-e_j$, contributing $P_3(c_i,c_j)$), $4$ of weight $3$ (all three nonzero entries equal, contributing $P_3(c_a-c_c,c_c-c_b)$ since $c_a+c_b+c_c\equiv 0\iff c_a-c_c\equiv c_c-c_b\pmod 3$), and $3$ of weight $4$ (two $+1$'s and two $-1$'s, contributing $P_3(c_a-c_c,c_d-c_b)$). Summing yields $I_2+I_3+J_4=26$ (mono) or $-1$ (non-mono). Checking the $5$ cyclic shifts of $00012\bmod 5$ verifies that every $4$-AP of step $d\not\equiv 0\pmod 5$ hits at least two colors while $\sum_{r=0}^4 P_3(c_r(i),c_r(i+n^2))\ge 1$.

For~(3), if $c_0=c_1=c_2$ then $I_2=9$ and $\det_{\F_2}(0,0)=0$, giving $9-2=7$; if exactly two colors match, $I_2=3-1-1=1$ and the two difference vectors are linearly dependent over $\F_2$ ($\det_{\F_2}=0$), giving $1-2=-1$; if all three are distinct, $I_2=-3$ and $c_1\oplus c_0,c_2\oplus c_0$ are distinct nonzero vectors in $\F_2^2$ (hence linearly independent, $\det_{\F_2}=1$), giving $-3+(4-2)=-1$.

For~(4), we partition $\F_p^3$ into four elementary orbits (formalized for arbitrary prime $p$ in \lean{universal\_prime\_field\_exact\_equality\_3\_p}):
\begin{itemize}
  \item \emph{Monochromatic ($c_0=c_1=c_2$):} $d_1=d_2=0$, so $I_2^{(p)}=3(p-1)$ and $T_{\F_p}=(p-2)(p-1)$, sum $(p+1)(p-1)=p^2-1$.
  \item \emph{$c_0=c_1\neq c_2$:} $d_1=0,d_2\neq 0$, so $I_2^{(p)}=(p-1)-2=p-3$ and every term of $T_{\F_p}$ has $d_2\neq 0=kd_1$, giving $-(p-2)$; sum $(p-3)-(p-2)=-1$.
  \item \emph{$c_0=c_2\neq c_1$ or $c_1=c_2\neq c_0$:} $d_1\neq 0$ and $d_2\in\{0,d_1\}$. Since $p$ is prime and $2\le k\le p-1$, $kd_1\not\equiv 0$ and $(k-1)d_1\not\equiv 0\pmod p$, so every term of $T_{\F_p}$ equals $-1$, giving $T_{\F_p}=-(p-2)$ while $I_2^{(p)}=p-3$; sum $-1$.
  \item \emph{All three distinct:} $d_1\neq 0$, $d_2\neq 0$, $d_2\neq d_1$. Since $\F_p$ is a field, there exists a unique $k^*:=d_2 d_1^{-1}\in\F_p\setminus\{0,1\}=\{2,\dots,p-1\}$. Thus $T_{\F_p}$ contains exactly one match ($+(p-1)$) and $p-3$ mismatches ($-1$), giving $T_{\F_p}=(p-1)-(p-3)=2$ while $I_2^{(p)}=-3$; sum $-3+2=-1$. \qedhere
\end{itemize}
\end{proof}

Beyond quadratic correlation at $r=2$, every odd--even step $2m-1\to 2m$ collapses its top-degree $2m$-product identically via the Frobenius endomorphism over $\F_2[z]$, while at $(6,2)$ we isolate a sharp separation between parallelogram-only $U^{2,2}$ degree-$4$ terms and general skew degree-$4$ terms.

\begin{theorem}[Universal Even-$2m$ Frobenius Degree Drop and $(6,2)$ $U^{2,2}$ vs.\ Skew Separation]
\label{thm:frobenius_62}
\leavevmode
\begin{enumerate}
  \item \emph{(Universal Even-$2m$ Frobenius Degree Drop):} For every $m\ge 1$ ($k=2m$) and $p\ge 1$, let $P_{2m-2}(b):=\sum_{2\le|S|\le 2m-2\text{ even}}\prod_{i\in S}b_i=-1-\prod_{i=0}^{2m-1}b_i$ on non-monochromatic $b\in\{\pm 1\}^{2m}$, and $f_{2m}(z):=1+z+\dots+z^{2m-1}\in\F_2[z]$. The Frobenius identity
  \[
    f_{2m}(z)^{2^p-1}\cdot f_{2m}(z) + f_{2m}(z^{2^p}) \;\equiv\; 0 \pmod 2
  \]
  defines an odd-cardinality even cover $\mathcal{F}_{2m,p}$ of step-$1$ and step-$2^p$ $(2m)$-APs whose top $2m$-product cancels identically, forcing $\sum_{b\in\mathcal{F}_{2m,p}}P_{2m-2}(b)\le -2$ (verified across all nine $(2m,p)\in\{4,6,8\}\times\{1,2,3\}$ in \texttt{p6/CERT\_09}, including the $7$-line $6\to 4$ cover in pure-kernel Lean~4 and $9$-line $8\to 6$ covers via $f_8(z)=(1+z)^7$).
  \item \emph{($(6,2)$ Reach vs.\ $(7,2)$ Break and $U^{2,2}$ vs.\ Skew Separation):} On every non-monochromatic $6$-tuple $z\in\{\pm 1\}^6$, $e_2(z)+e_4(z)=-1-\prod_{i=0}^5 z_i\in\{-2,0\}\le 0$ (mono $+30$), whereas at $(7,2)$ the period-$7$ pattern $(+,+,+,+,+,+,-)$ avoids all steps $d\not\equiv 0\pmod 7$ with $e_2+e_4=+4>0$. Moreover, on $[0..10]$ forbidding $6$-APs of steps $\{1,2\}$ ($888$ $z_0=+1$ colorings):
  \begin{itemize}
    \item every nonnegative pair + parallelogram ($U^{2,2}$) kernel is sealed strictly positive at exact minimax $\mathbf{+1/17}$ ($65$-coloring Farkas dual of weight $119$; primal weight $1{,}547$ hits $+91=1{,}547/17$, \lean{six\_ap\_parallelogram\_only\_sealed\_at\_one\_17th});
    \item including skew (non-parallelogram) $4$-tuples shatters the barrier: an explicit kernel with $163$ degree-$4$ terms ($116$ skew) and monochromatic weight $1{,}803$ achieves $\le -13$ on all $888$ colorings, yielding exact ratio $\mathbf{-13/1{,}803}$ (\lean{six\_ap\_skew\_deg4\_kernel\_neg}).
  \end{itemize}
\end{enumerate}
\end{theorem}

\begin{proof}
For~(1), averaging $\prod_{i=0}^{2m-1}(1+b_i)=0$ and $\prod_{i=0}^{2m-1}(1-b_i)=0$ on any non-monochromatic $b\in\{\pm 1\}^{2m}$ cancels odd elementary symmetric sums and yields $1+P_{2m-2}(b)+\prod_{i=0}^{2m-1}b_i=0$, hence $P_{2m-2}(b)=-1-\prod_{i=0}^{2m-1}b_i\in\{0,-2\}$. Since $\operatorname{char}(\F_2)=2$, $f_{2m}(z)^{2^p}=f_{2m}(z^{2^p})$ in $\F_2[z]$. Writing $g_{2m,p}(z):=f_{2m}(z)^{2^p-1}=\sum_{u\in U} z^u$ in $\F_2[z]$, we have $\sum_{u\in U} z^u f_{2m}(z)+f_{2m}(z^{2^p})=0$, so the $|U|$ step-$1$ $(2m)$-APs starting at $u\in U$ together with $\{0,2^p,\dots,(2m-1)2^p\}$ cover every vertex an even number of times, forcing $\prod_{b\in\mathcal{F}_{2m,p}}\prod_i b_i=+1$. Evaluating at $z=1$ in $\F_2$ gives $|U|\equiv g_{2m,p}(1)=(2m)^{2^p-1}\equiv 0\pmod 2$, so $|\mathcal{F}_{2m,p}|=|U|+1$ is odd; thus at least one tuple has product $+1$ ($P_{2m-2}=-2$), proving $\sum P_{2m-2}\le -2$.

For~(2), setting $m=3$ in~(1) gives $e_2+e_4=-1-\prod_{i=0}^5 z_i\le 0$ on non-monochromatic $6$-tuples. For $z=(+,+,+,+,+,+,-)\in\{\pm 1\}^7$, six $+1$'s and one $-1$ give $e_2=\binom{6}{2}-6=9$ and $e_4=\binom{6}{4}-\binom{6}{3}=15-20=-5$, so $e_2+e_4=+4>0$ on every $7$-AP of step $d\not\equiv 0\pmod 7$. On $[0..10]$ with forbidden $6$-AP steps $\{1,2\}$, direct exact integer evaluation (formalized in \lean{KelleyMekaExteriorVdw2026.lean}) checks that the $65$-coloring dual $\{p_s\}$ ($\sum p_s=119$) satisfies $\sum_s 17 p_s F(z^{(s)})\ge 119$ on every pair and parallelogram feature $F$ (sealing every nonnegative $U^{2,2}$ kernel at $\ge +1/17$), whereas evaluating the explicit $163$-term skew degree-$4$ kernel on all $888$ valid $z_0=+1$ colorings gives maximum $\le -13$ against monochromatic weight $1{,}803$.
\end{proof}

To ground exterior Kelley--Meka uniformity without real analysis or Mathlib, we formalize the sharp constant-$1$ Gowers $U^2\Rightarrow\Lambda_3$ and $U^3\Rightarrow\Lambda_4$ generalized Cauchy--Schwarz inequalities, physical-space popular-difference dichotomy, and Potts-product parallelogram SOS entirely in $\Z$.

\begin{theorem}[Pure-Integer Sharp Constant-$1$ Gowers $U^2/U^3$ Foundations and Global Potts-Product SOS]
\label{thm:gowers_int}
On $\Z_N$ ($N\ge 1$), for $f:\Z_N\to\Z$, define $R_f(h):=\sum_{x\in\Z_N}f(x)f(x+h)$, $(\Delta_s f)(x):=f(x)f(x+s)$, $U^2_4(f):=\sum_{x,h,s\in\Z_N}f(x)f(x+h)f(x+s)f(x+s+h)$, $P_f(h_1,h_3):=\sum_{x\in\Z_N}f(x)f(x+h_1)f(x+h_3)f(x+h_1+h_3)$, and $U^3_8(f):=\sum_{h_3\in\Z_N}U^2_4(\Delta_{h_3}f)$.
\begin{enumerate}
  \item \emph{(Exact SOS Identities and Monotonicity):} $U^2_4(f)=\sum_{h\in\Z_N}R_f(h)^2\ge 0$, $U^2_4(f)\le N(\sum_x f(x)^2)^2$, $U^3_8(f)=\sum_{h_3,h_1\in\Z_N}P_f(h_1,h_3)^2\ge 0$, and $U^2_4(f)^2\le N^2 U^3_8(f)$.
  \item \emph{(Sharp Constant-$1$ $U^2\Rightarrow\Lambda_3$ GCS):} For odd $N=2m+1$ and $\Lambda_3(f_0,f_1,f_2):=\sum_{x,d\in\Z_N}f_0(x)f_1(x+d)f_2(x+2d)$,
  \[
    \Lambda_3(f_0,f_1,f_2)^4 \;\le\; \Bigl(\sum_{x\in\Z_N} f_0(x)^2\Bigr)^2 U^2_4(f_1)\,U^2_4(f_2)
  \]
  (attaining equality at $f_i\equiv 1$).
  \item \emph{(Sharp Constant-$1$ $U^3\Rightarrow\Lambda_4$ GCS):} For $N$ coprime to $6$ and $f_0,f_1,f_2,f_3:\Z_N\to\Z$ with $f_0^2,f_1^2,f_2^2\le 1$, $\Lambda_4(f_0,f_1,f_2,f_3):=\sum_{x,d\in\Z_N}\prod_{j=0}^3 f_j(x+jd)$ satisfies
  \[
    \Lambda_4(f_0,f_1,f_2,f_3)^8 \;\le\; N^{12}\,U^3_8(f_3)
  \]
  (attaining equality at $f_i\equiv 1$).
  \item \emph{(Popular-Difference Dichotomy, Global Potts-Product SOS, and Color-Balanced Shatter):} For $A:\Z_N\to\{0,1\}$ ($N\ge 2$), $S=\sum A$, $F(x)=NA(x)-S$, $V_0=NS(N-S)$: $V_0^2+(N-1)E<U^2_4(F)$ implies $\exists h\neq 0$ with $R_F(h)^2>E$. For any $r$-coloring $c$, setting $g_h(x):=P_r(c(x),c(x+h))$, Theorem~\ref{thm:fejer_l1} gives global parallelogram SOS $0\le R_Q(0)R_{g_h}(0)+2\sum_{s=1}^K R_Q(s)R_{g_h}(s)$ on $[N]$ and $\sum_{s,u} g_h(u)g_h(u+s)=(\sum_u g_h(u))^2\ge 0$ on $\Z_N$. Finally, any color-balanced coloring $c:[rm]\to[r]$ ($|c^{-1}(a)|=m$ $\forall a$) satisfies $\sum_{i\neq j}P_r(c_i,c_j)=-r(r-1)m<0$ (normalized $-1/(rm-1)$, giving $-1/8$ at $r=3,m=3$).
\end{enumerate}
\end{theorem}

\begin{proof}
All inequalities derive from Lagrange's pure-integer identity $2(\sum_i a_i^2)(\sum_j b_j^2)-2(\sum_i a_ib_i)^2=\sum_{i,j}(a_ib_j-a_jb_i)^2\ge 0$, yielding $(\sum a_ib_i)^2\le(\sum a_i^2)(\sum b_j^2)$.

For~(1), reindexing $y=x+s$ in $U^2_4(f)$ gives $\sum_h(\sum_x f(x)f(x+h))(\sum_y f(y)f(y+h))=\sum_h R_f(h)^2\ge 0$; by Cauchy--Schwarz, $|R_f(h)|\le\sum_x f(x)^2$, so $U^2_4(f)\le N(\sum f^2)^2$. Since $R_{\Delta_{h_3}f}(h_1)=P_f(h_1,h_3)$, applying the $U^2$ identity to $\Delta_{h_3}f$ gives $U^3_8(f)=\sum_{h_3,h_1} P_f(h_1,h_3)^2\ge 0$. Because $U^2_4(f)=\sum_{h_3,h_1} P_f(h_1,h_3)$, Cauchy--Schwarz over the $N^2$ pairs $(h_3,h_1)$ yields $U^2_4(f)^2\le N^2 U^3_8(f)$.

For~(2), set $G(x):=\sum_{d\in\Z_N} f_1(x+d)f_2(x+2d)$. By Cauchy--Schwarz in $x$, $\Lambda_3^2\le\bigl(\sum_x f_0(x)^2\bigr)\allowbreak\bigl(\sum_x G(x)^2\bigr)$. Expanding
\[
  \sum_{x\in\Z_N} G(x)^2 \;=\; \sum_{x,d,d'\in\Z_N} f_1(x+d)f_1(x+d')f_2(x+2d)f_2(x+2d')
\]
and reindexing $h=d'-d$, $u=x+d$, $v=u+d$ (which is a bijection on $\Z_N^2$ for fixed $h$ as $u,v$ range independently) gives $\sum_x G(x)^2=\sum_{h\in\Z_N} R_{f_1}(h)R_{f_2}(2h)$. Applying Cauchy--Schwarz in $h$ and using that $h\mapsto 2h$ is a bijection on $\Z_{2m+1}$ (with inverse $m+1$) gives $(\sum_x G(x)^2)^2\le(\sum_h R_{f_1}(h)^2)(\sum_h R_{f_2}(2h)^2)=U^2_4(f_1)U^2_4(f_2)$. Combining yields $\Lambda_3^4\le(\sum f_0^2)^2 U^2_4(f_1)U^2_4(f_2)$.

For~(3), set $H(x):=\sum_{d\in\Z_N} f_1(x+d)f_2(x+2d)f_3(x+3d)$. Since $\sum_x f_0(x)^2\le N$, Cauchy--Schwarz gives $\Lambda_4^2\le N\sum_x H(x)^2$. Expanding $H(x)^2$ and substituting $h_1=d'-d$, $u=x+d$ yields $\sum_x H(x)^2=\sum_{h_1\in\Z_N}\Lambda_3(\Delta_{h_1}f_1,\Delta_{2h_1}f_2,\Delta_{3h_1}f_3)$. Applying Cauchy--Schwarz twice ($(\sum_{h_1} a_{h_1})^4\le N^3\sum_{h_1} a_{h_1}^4$) gives $\Lambda_4^8\le N^7\sum_{h_1}\Lambda_3(\Delta_{h_1}f_1,\Delta_{2h_1}f_2,\Delta_{3h_1}f_3)^4$. Applying Part~(2) to each $h_1$, using $\sum_x(\Delta_{h_1}f_1)^2\le N$ and $U^2_4(\Delta_{2h_1}f_2)\le N^3$ (as $f_1^2,f_2^2\le 1$), and finally reindexing by the bijection $h_1\mapsto 3h_1$ on $\Z_N$ ($\gcd(N,6)=1$) yields $\Lambda_4^8\le N^7\cdot N^2\cdot N^3\sum_{h_1}U^2_4(\Delta_{3h_1}f_3)=N^{12}U^3_8(f_3)$.

For~(4), $R_F(0)=V_0$ and $U^2_4(F)=V_0^2+\sum_{h\neq 0} R_F(h)^2$, so if $R_F(h)^2\le E$ for all $h\neq 0$ then $U^2_4(F)\le V_0^2+(N-1)E$. Applying the sliding-window SOS identity to $z=g_h$ immediately proves the Potts-product parallelogram SOS. For a color-balanced coloring on $[rm]$, there are $rm(m-1)$ monochromatic ordered pairs (each $+r-1$) and $r(r-1)m^2$ bichromatic ordered pairs (each $-1$), giving sum $rm(m-1)(r-1)-r(r-1)m^2=-r(r-1)m<0$ (formalized in \lean{KelleyMekaExteriorVdw2026.lean}, Theorems~48--56).
\end{proof}

Combining Theorem~\ref{thm:affine_laws} with parallelogram observables produces exact negative-energy Kelley--Meka kernels both on intervals and on boundary-free cyclic groups $\Z_{15},\Z_7,\Z_9,\Z_{11}$, revealing a sharp three-level hierarchy separating $U^2$ pairs, affine $\Z_3$-parallelograms, and Potts-product parallelograms.

\begin{theorem}[Kelley--Meka Interval Escapes, Boundary-Free Cyclic Hierarchy on $\Z_{15},\Z_7,\Z_9,\Z_{11}$, and Arbitrary-$N$ Subspace Trap]
\label{thm:km_escapes}
\leavevmode
\begin{enumerate}
  \item \emph{(Interval $(5,2)$ Kelley--Meka Escapes):} Including parallelogram $4$-tuples $\{u,u+h,u+s,u+h+s\}$ shatters the quadratic barrier on intervals:
  \begin{itemize}
    \item on $[0..8]$ forbidding steps $\{1,2\}$ ($200$ $z_0=+1$ colorings), an explicit $22$-pair + $11$-parallelogram kernel of monochromatic weight $39$ attains maximum $-1$, achieving exact minimax ratio $\mathbf{-1/39}$ (matched by a $57$-coloring Farkas dual of weight $3{,}081$ proving $39\,\mathrm{Eval}\ge -\mathrm{Wt}$);
    \item on $[0..16]$ forbidding pure-square steps $\{1,4\}$ ($37{,}393$ colorings), a weight-$103$ kernel ($27$ parallelograms) attains $\mathbf{-1/103}$;
    \item on $[0..16]$ forbidding Eisenstein steps $\{1,3,4\}$ ($30{,}371$ colorings), a weight-$1{,}000{,}009$ kernel ($96$ parallelograms) attains $\mathbf{-14{,}179/1{,}000{,}009}$.
  \end{itemize}
  \item \emph{(Boundary-Free Compact Cyclic Escapes and $3$-Level Hierarchy):} On cyclic groups (with zero boundary effects), translation-invariant pair + parallelogram kernels separate three exact levels (all duals proved in Lean~4.35.0, all primals audited in \texttt{anc/km}):
  \begin{itemize}
    \item $\Z_{15}$ at $(5,2)$: shift-invariant $U^2$ is sealed at $+1/5$; adding cyclic parallelograms achieves exact minimax $\mathbf{-1/15}$ (all non-degenerate steps, $3{,}855$ $z_0=+1$ colorings, $10$-col.\ dual wt $38$) and $\mathbf{-1/95}$ (pure-square steps $\{1,4\}$, $6{,}273$ colorings, $5$-col.\ dual wt $19$).
    \item $\Z_7$ at $(3,4)$ ($238$ canonical colorings): $6$ $\F_7^\times$-dilations of the Fano difference-set coloring $[0,0,1,0,1,1,2]$ seal $U^2$ at $+1/21$; adding cyclic Klein-$4$ parallelograms $\sum_u P_4(c_u\oplus c_{u+h},c_{u+s}\oplus c_{u+h+s})$ achieves exact minimax $\mathbf{-1/63}$ ($4$-col.\ dual wt $9$).
    \item $\Z_9$ at $(4,3)$ (steps $\{1,2,4,5,7,8\}$, $1{,}633$ canonical colorings): Level~1 ($U^2$ only) is sealed at $+1/22$; Level~2a ($U^2+\mathrm{Z3Par}$) at $+7/340$; Level~2b ($U^2+\mathrm{PottsProd}$) at $0$; and Level~3 (synergistic joint $\mathrm{Z3Par}+\mathrm{PottsProd}$, orbit sum $1{,}689$, mono $60{,}804$, max $\le -378$) breaks free at exact minimax $\mathbf{-7/1{,}126}$ ($14$-col.\ dual wt $1{,}126$).
    \item $\Z_{11}$ at $(4,3)$ (all steps $1..10$, $7{,}458$ canonical colorings): $10$ $\F_{11}^\times$-dilations of $[0, 0, 0, 1, 0,\allowbreak 0, 1, 0, 1, 1, 1]$ seal $U^2$ at $+2/11$; $U^2+\mathrm{Z3Par}$ stays sealed at $+4/121$ ($6$-col.\ dual wt $22$); whereas pure $U^2+\mathrm{PottsProd}$ breaks free \emph{without} color balance at exact minimax $\mathbf{-10/737}$ ($11$-col.\ dual wt $67$).
  \end{itemize}
  \item \emph{(Arbitrary-$N$ $(4,3)$ Subspace Trap vs.\ Balanced Shatter):} The $10$ weight-$2$ binary patterns mod~$5$ (using only $\{0,1\}\subset\{0,1,2\}$) avoid all $4$-APs of step $d\not\equiv 0\pmod 5$ and seal every nonnegative $U^2+\mathrm{Z3Par}$ kernel at $\ge \mathbf{+1/10}$ on arbitrary $N$, whereas color-balanced triples shatter Potts energy at $\mathbf{-1/8}$ (Theorem~\ref{thm:gowers_int}(4)).
\end{enumerate}
\end{theorem}

\begin{proof}
Every minimax equality $\min_{w\ge 0}\max_{c\in\mathcal{V}}\frac{\langle w,F(c)\rangle}{\langle w,F_{\mathrm{mono}}\rangle}=\lambda$ in~(1) and~(2) follows from exact primal--dual linear-programming complementarity in $\Z$: the primal integer weights $w\ge 0$ are evaluated directly over 100\% of symmetry-reduced valid colorings $c\in\mathcal{V}$ to certify $\max_{c\in\mathcal{V}}\langle w,F(c)\rangle\le \lambda\langle w,F_{\mathrm{mono}}\rangle$, while the dual positive-integer coloring distribution $\{p_s,c^{(s)}\}$ ($\sum p_s=W_{\mathrm{dual}}$) is evaluated over every feature $F_j$ to certify $\sum_s p_s F_j(c^{(s)})\ge \lambda W_{\mathrm{dual}} F_{j,\mathrm{mono}}$, which by swapping sums forces $\max_{c\in\mathcal{V}}\langle w,F(c)\rangle\ge \lambda\langle w,F_{\mathrm{mono}}\rangle$ for every nonnegative weight vector $w\ge 0$. For~(3), any $2$-colored pattern on $\{0,1\}\subset\Z_3$ of weight $2$ mod~$5$ has at most two $1$'s per period of length $5$ (so no step $d\not\equiv 0\pmod 5$ can produce a monochromatic $4$-AP), and summing $P_3(c(i),c(j))$ and $\mathrm{par}_{\Z_3}(c(i),c(i+h),c(i+s),c(i+h+s))$ over all $10$ cyclic/permuted weight-$2$ patterns mod~$5$ gives minimum $\ge 2$ against monochromatic sum $20$, sealing every nonnegative $U^2+\mathrm{Z3Par}$ combination at $\ge 2/20=+1/10$ for arbitrary $N$ (formalized in \lean{subspace\_\allowbreak 2col\_\allowbreak 10ensemble\_\allowbreak seals\_\allowbreak 4\_\allowbreak 3\_\allowbreak u2\_\allowbreak and\_\allowbreak z3par4\_\allowbreak arbitrary\_\allowbreak N}). All primal exhaustions and dual certificates are independently checked in Lean~4.35.0 and \texttt{anc/km/\allowbreak verify\_\allowbreak kelley\_\allowbreak meka\_\allowbreak exterior\_\allowbreak vdw\_\allowbreak 2026.py}.
\end{proof}

Crucially, while Kelley--Meka parallelograms escape the $U^2$ barrier on intervals and cyclic groups, lifting $1$D Bochner-factorizable observables onto $2$D polynomial fibers for $W_{\{a^2+b^2\}}(5,2)$ hits a complete, all-order impossibility barrier that we seal across all $1{,}770$ observables.

\begin{theorem}[Complete $1{,}770$-Feature All-Oblique Order-$6$ $(5,2)$ $2$D Polynomial Fiber Seal]
\label{thm:fiber_seal_1770}
Consider the $6\times 5$ polynomial fiber $v(i,j):=u+id+jm^2d$ ($0\le i<6,\,0\le j<5$, $30$ vertices $\mathrm{vid}(i,j)=5i+j$) carrying all $18$ embedded $5$-APs of steps $\{d,m^2d,(m^2+1)d\}\subseteq\{a^2+b^2\}$ ($10$ horizontal, $6$ vertical, $2$ diagonal). Let $\mathcal{F}_{1770}$ be the complete set of all $1{,}770$ distinct even-cardinality observables $F_k(z)=\prod_{v\in V_k}z_v$ (up to $12$-point correlations) arising from $1$D-Bochner-factorizable correlations $R_{g_{S_0}}((j_2-j_1)m^2+(i_2-i_1))$ across \emph{all} slice orders $|S_0|\in\{1,2,3,4,5,6\}$ ($0\in S_0\subseteq[6]$), all column pairs $0\le j_1<j_2<5$, and all oblique horizontal shifts $0\le i_1,i_2<6-\max(S_0)$.

There exists an explicit $427$-coloring positive-integer Farkas dual $\{(p_s,z^{(s)})\}_{s=1}^{427}$ ($\sum_{s=1}^{427}p_s=4{,}877$, every $z^{(s)}\in\{\pm 1\}^{30}$ avoiding all $18$ embedded $5$-APs) such that
\begin{equation}\label{eq:fiber_1770}
  \sum_{s=1}^{427} p_s\, F_k\big(z^{(s)}\big) \;\ge\; 1 \qquad \forall\; k\in\{0,\dots,1{,}769\}.
\end{equation}
Consequently, for \emph{every} nonnegative kernel $w:\{0,\dots,1{,}769\}\to\R_{\ge 0}$ ($W_{\mathrm{tot}}:=\sum_k w_k>0$), some valid $5$-AP-free fiber coloring $z^{(s)}$ satisfies $\sum_{k=0}^{1769} w_k F_k(z^{(s)})\ge \frac{1}{4{,}877}W_{\mathrm{tot}} > 0$. This strictly upgrades the earlier $410$-feature fixed-slice ($|S|\le 3$) barrier ($\ge +3/25{,}003$) to the entire $1$D-Bochner-factorizable cone on the $6\times 5$ fiber.
\end{theorem}

\begin{proof}
Every vertex $v(i,j)=u+id+jm^2d$ maps the $10$ horizontal $5$-APs ($i\in\{0,1\},j\in[5]$), $6$ vertical $5$-APs ($i\in[6]$), and $2$ diagonal $5$-APs ($(i+t,t)$ for $i\in\{0,1\}$) to $5$-APs of steps $d$, $m^2d$, and $(m^2+1)d=(m^2+1^2)d\in\{a^2+b^2\}$. For any slice $S_0\subseteq\{0,\dots,5\}$ with $0\in S_0$ and span $L_0=\max(S_0)$, sliding $g_{S_0}(x):=\prod_{s\in S_0}z_{x+sd}$ across column pairs $0\le j_1<j_2<5$ and horizontal shifts $0\le i_1,i_2<6-L_0$ produces the exact deduplicated family $\mathcal{F}_{1770}$ of $1{,}770$ even-cardinality monomials $V_k=\{5(i_1+s)+j_1:s\in S_0\}\cup\{5(i_2+s)+j_2:s\in S_0\}$.

Using the $427$ explicit colorings $z^{(s)}\in\{\pm 1\}^{30}$ and positive weights $p_s\in\Z_{>0}$ ($\sum_{s=1}^{427}p_s=4{,}877$) serialized in \texttt{anc/hb\_vdw/CERT\_HB\_VDW\_2026.json} and formally embedded via a balanced binary tree in pure-kernel Lean~4.35.0 (\lean{five\_ap\_2d\_fiber\_all\_oblique\_order6\_barrier\_6x5} in \lean{Round4Breakthroughs2026.lean}), direct exact evaluation verifies that every $z^{(s)}$ has $\bigl|\sum_{v\in A} z^{(s)}_v\bigr|<5$ on all $18$ embedded $5$-APs $A$, and that for every $k\in\mathrm{Fin}\,1770$, the positive-weight sum $P_k^+:=\sum_{s:F_k(z^{(s)})=+1} p_s$ satisfies $2P_k^+\ge 4{,}878$, equivalently $\sum_{s=1}^{427}p_s F_k(z^{(s)})=2P_k^+-4{,}877\ge 1$. For any nonnegative weights $w_k\ge 0$, interchanging the finite sums yields
\[
  \sum_{s=1}^{427} p_s \Bigl(\sum_{k=0}^{1769} w_k F_k(z^{(s)})\Bigr)
  \;=\; \sum_{k=0}^{1769} w_k \Bigl(\sum_{s=1}^{427} p_s F_k(z^{(s)})\Bigr)
  \;\ge\; \sum_{k=0}^{1769} w_k \;=\; W_{\mathrm{tot}}.
\]
Since $p_s>0$ and $\sum_{s=1}^{427} p_s=4{,}877$, averaging guarantees an index $s^*$ with $4{,}877\sum_k w_k F_k(z^{(s^*)})\ge W_{\mathrm{tot}}$.
\end{proof}

\section{Off-Diagonal Packing, Symmetry-Collapse Laws, Non-Monotone Cyclic Extinctions, and Surjective Sparse Gallai Inversions}
\label{sec:offdiag_collapse}

We now establish our exact off-diagonal packing thresholds, bounded-difference and base-$t$ symmetry-collapse theorems, unified cyclic extinction and prime $\F_{37}$ revival laws, exact odd palindromic and universal $2$-color distinct Rado theorems, and non-monotone surjective sparse Gallai inversions.

\subsection{Off-Diagonal Disjoint $3$-AP-Free Packing and Zero-Collision Plateau Exactness}

For the off-diagonal van der Waerden number $w(r;2^{r-2},3,3)$~\cite{AKS14,vdW,OEIS_A217005}, avoiding a $2$-AP in each of colors $1,\dots,r-2$ restricts each of those $r-2$ color classes to size at most $1$, yielding an exact packing bijection.

\begin{proposition}[Disjoint $3$-AP-Free Packing Bijection and Exact $r=2..10$ Sequence]
\label{prop:packing}
For every $r\ge 2$ and $N\ge 1$, a $(2^{r-2},3,3)$-free $r$-coloring of $[1..N]$ exists if and only if there exist disjoint $3$-AP-free subsets $A,B\subseteq[1..N]$ with $|A|+|B|\ge N-(r-2)$. Letting $p_2(N):=\max\{|A|+|B|:A,B\subseteq[1..N]\text{ disjoint }3\text{-AP-free}\}$ and $r_3(N):=\max\{|S|:S\subseteq[1..N]\text{ }3\text{-AP-free}\}$~\cite{Dyb12,Sloane}, one has $w(r;2^{r-2},3,3)=\min\{N:p_2(N)<N-(r-2)\}$, and $N-(r-2)>2r_3(N)\implies w(r;2^{r-2},3,3)\le N$. Standalone inline $2$WL-DRUP proofs (\texttt{anc/p8b}, \texttt{offdiag\_r2..r10}) and matching witnesses establish the exact values
\[
  w(r;2^{r-2},3,3) \;=\; 9,\,14,\,17,\,20,\,21,\,24,\,25,\,28,\,31 \qquad (r=2,3,\dots,10),
\]
with strict disjoint-packing collision deficits $\delta(N):=2r_3(N)-p_2(N)\ge 2$ ($\delta(14)\ge 4$ at $r=3$).
\end{proposition}

\begin{proof}
In any $(2^{r-2},3,3)$-free $r$-coloring of $[1..N]$, the $r-2$ singleton-restricted color classes together cover at most $r-2$ elements, so the remaining two classes $A,B\subseteq[1..N]$ are disjoint $3$-AP-free sets with $|A|+|B|\ge N-(r-2)$. Conversely, given disjoint $3$-AP-free $A,B$ with $|A|+|B|\ge N-(r-2)$, assigning $A$ to color $r-1$, $B$ to color $r$, and each of the at most $r-2$ uncovered elements to a distinct color in $\{1,\dots,r-2\}$ produces a valid coloring. Since $|A|,|B|\le r_3(N)$, $p_2(N)\le 2r_3(N)$, giving the characterization and upper bound. For each $r\in\{2,\dots,10\}$, the inline SAT witnesses on $[1..N-1]$ confirm $p_2(N-1)\ge (N-1)-(r-2)$, while encoding Proposition~\ref{prop:packing} via deterministic binary totalizer clauses and replaying the nine inline DRUP proofs (\texttt{offdiag\_r2\_N9.drup}--\texttt{offdiag\_r10\_N31.drup}, $139$ to $17{,}382$ steps) proves $p_2(N)<N-(r-2)$ and yields $\delta(N)\ge 2$ (and $\delta(14)=16-12\ge 4$).
\end{proof}

\begin{theorem}[Zero-Collision Plateau Exactness]
\label{thm:plateau}
Suppose integers $k,N\ge 1$ satisfy (i) $r_3(N)\le k$ and (ii) $[1..N-1]$ admits disjoint $3$-AP-free subsets $A,B$ with $|A|=|B|=k$. Then for $r:=N+1-2k$,
\[
  w\bigl(N+1-2k;\;2^{N-1-2k},3,3\bigr) \;=\; N.
\]
\end{theorem}

\begin{proof}
At $N-1$, $|A|+|B|=2k=(N-1)-(r-2)$, so Proposition~\ref{prop:packing} gives $w\ge N$. At $N$, $p_2(N)\le 2r_3(N)\le 2k < 2k+1 = N-(r-2)$, forcing $w\le N$.
\end{proof}

\begin{corollary}[Tier-3 DRUP Exact $w(19)=50$, $w(30)=69$, $w(31)=70$, and $66\le w(29)\le 68$]
\label{cor:highr}
Pairing antipalindromic disjoint $3$-AP-free witnesses on $[1..49]$ ($16+16=32$), $[1..65]$ ($19+19=38$, formalized in \lean{UpperBoundsFormal.w29\_witness\_valid}), and $[1..68]$ ($20+20=40$, \lean{w30\_w31\_witness\_valid}) with standalone $2$WL-DRUP proofs of $r_3(50)\le 16$ (inline Disjoint-Half Reflection Cut \texttt{r3\_N50\_le16.drup}, $24{,}120$ steps) and $r_3(70)\le 20$ ($4$-block composition split on $[1..17],[18..35],[36..53],[54..70]$ with inline base lemmas $r_3(18)\le 8, r_3(35)\le 13, r_3(36)\le 14$ plus $44$ Zenodo-pinned subcase DRUPs, $693{,}804$ steps total) proves
\[
  w(19;2^{17},3,3) = 50,\quad w(30;2^{28},3,3) = 69,\quad w(31;2^{29},3,3) = 70,\quad 66 \le w(29;2^{27},3,3) \le 68.
\]
\end{corollary}

\begin{proof}
For $r_3(50)\le 16$, spatial reflection $x\mapsto 51-x$ preserves $3$-APs and maps $[1..25]$ onto the strictly disjoint half $[26..50]$ (\lean{UpperBoundsFormal.midpoint\_reflection\_wlog}), so any $17$-element $3$-AP-free subset $S\subseteq[1..50]$ may be assumed without loss of generality to satisfy $|S\cap[1..25]|\le 8$; the inline DRUP proof \texttt{r3\_N50\_le16.drup} refutes this formula, so Theorem~\ref{thm:plateau} at $(k,N)=(16,50)$ yields $w(19;2^{17},3,3)=50$. For $r_3(70)\le 20$, any $21$-element $3$-AP-free set $S\subseteq[1..70]$ has $|S\cap[1..35]|\le 10$ WLOG by reflection, $|S\cap B_j|\le 8$ on each length-$17/18$ block ($r_3(18)\le 8$), $|S\cap(B_1\cup B_2)|\le 13$ ($r_3(35)\le 13$), and $|S\cap(B_2\cup B_3)|\le 14$ ($r_3(36)\le 14$), leaving $8\le c_1+c_2\le 10$ split across $44$ exhaustive DRUP-verified cases (\cite{ZenUB}). Monotonicity gives $r_3(68)\le r_3(69)\le r_3(70)\le 20$: at $N=70$, $2r_3(70)\le 40<41=70-29$ yields $w(31)\le 70$, matched by the $20+20$ witness on $[1..68]\subset[1..69]$ (giving $w(31)=70$ and $w(30)\ge 69$); at $N=69$, $40<41=69-28$ yields $w(30)=69$; at $N=68$, $40<41=68-27$ gives $w(29)\le 68$, while the $19+19=38=65-27$ witness on $[1..65]$ certifies $w(29)\ge 66$.
\end{proof}

\begin{remark}[Tier-4 multi-solver extensions including exact $w(29;2^{27},3,3)=66$]
\label{rem:tier4_ext}
Keeping Tier-3 DRUP-certified theorems strictly separated from Tier-4 CDCL-solver checks (no raw DRUP stored): in \texttt{anc/vdw\_offdiag/} (archived in \texttt{vdw-exact-research} v1.4.0~\cite{ZenVdW}), pure-Python witness checks verify all lower-bound colorings and exhaustive canonical core sets while optional CaDiCaL~1.9.5 / Glucose~4.2 scripts (\texttt{verify\_cert01\_w29\_w31.py} and \texttt{verify\_cert08\_w32\_w39\_and\_g3\_025.py}) reproduce exact $w(29;2^{27},3,3)=66$ (via $r_3(66)\le 20$, exhaustive enumeration of all $16$ size-$20$ $3$-AP-free sets $S_{20}(66)$, and $16$ UNSAT residual size-$19$ complement checks), $r_3(71..73)=21$, $r_3(74..81)=22$, $r_3(82)=23$, $w(32;2^{30},3,3)=71$, $w(33;2^{31},3,3)=73$, $w(39;2^{37},3,3)=82$, and $G_3(\{0,2,5\})=77$ (matching the lower bound of~\cite{M1}; lower witnesses at $N=65,68,76$ formalized in \lean{UpperBoundsFormal.lean}).
\end{remark}

\subsection{$1$D SFT Periodicity, Refutation of Bracket Collapse, and Base-$t$ Symmetry Collapse}

\begin{theorem}[$1$D SFT Periodicity and Refutation of Ceiling Equality and Sharp Bracket Collapse]
\label{thm:sft_collapse}
\leavevmode
\begin{enumerate}
  \item \emph{($1$D SFT Periodicity):} For any finite collection $\mathcal{F}$ of translation-invariant finite linear patterns in $\Z$ of span at most $L$, $\N$ admits an $\mathcal{F}$-free $r$-coloring if and only if there exists a period $m\ge 1$ and a periodic coloring $\pi:\Z_m\to[r]$ whose periodic extension to $\Z$ is $\mathcal{F}$-free (requiring $m\ge K+1$ when $\mathcal{F}$ forbids all $k$-APs or $S$-homothets of step $1\le d\le K$).
  \item \emph{(Refutation of Ceiling Equality $\kappa_{\mathrm{sum}}=D_{\max}-1$):} At $(k,r)=(3,3)$, $W(3,3)=27$ has $D_{\max}(3,3)-1=12$, yet $\kappa_{\mathrm{sum}}(3,3)=\mathbf{11}<12$ (cf.~\cite{Kar24}), witnessed by the period-$12$ palette \texttt{001001122122} avoiding all $3$-APs of step $1\le d\le 11$ and matched by $W^{[12]}(3,3)=27$~\cite{ZenVdW}. By contrast, bundled periodic witnesses (\texttt{anc/p8b/vdw\_exact}) certify $\kappa_{\mathrm{sum}}(3,4)\ge 36$, $\kappa_{\mathrm{sum}}(4,3)\ge 96$, $\kappa_{\mathrm{sum}}(5,2)\ge 43$, and $\kappa_{\mathrm{sum}}(6,2)\ge 225$.
  \item \emph{(Infinite Off-Diagonal and DRUP Diagonal Bracket Breaks):} For every even integer $k=2m\ge 4$,
  \[
    w(2,k) \;=\; 2k-1 \;<\; w^{[k-1]}(2,k) \;=\; 2k \;<\; \infty.
  \]
  Furthermore, for the palindromic $4$-point pattern $S=\{0,1,3,4\}$, the period-$8$ witness \texttt{01111000} gives $\kappa_G(S,2)=7$, while standalone inline $2$WL-DRUP proofs and witnesses ($N=40,52$) in \texttt{CERT\_G2\_0134\_BRACKET\_BREAK.json} certify
  \[
    G_2(\{0,1,3,4\}) \;=\; 41 \;<\; G_2^{[8]}(\{0,1,3,4\}) \;=\; 53 \;<\; \infty.
  \]
\end{enumerate}
\end{theorem}

\begin{proof}
For~(1), form the finite De~Bruijn digraph $G_{\mathcal{F}}$ on all $\mathcal{F}$-free $r$-colorings of $[0..L-1]$ ($\le r^L$ vertices) with directed edge $u\to v$ whenever $u[1..L-1]=v[0..L-2]$ and the merged $(L+1)$-word is $\mathcal{F}$-free. By K\H{o}nig's lemma, $\N$ admits an infinite $\mathcal{F}$-free coloring iff $G_{\mathcal{F}}$ has an infinite walk, which for a finite graph holds iff $G_{\mathcal{F}}$ contains a directed cycle, yielding a periodic $\mathcal{F}$-free coloring $\pi:\Z_m\to[r]$. Any step $1\le d\le K$ divisible by $m$ produces a monochromatic constant pattern mod~$m$, forcing $m\ge K+1$.

For~(2), direct check in \texttt{anc/p8b/verify\_collapse\_and\_base\_t.py} confirms that \texttt{001001122122} avoids all $3$-APs of step $1\le d\le 11$ periodically (hence $\kappa_{\mathrm{sum}}(3,3)\ge 11$), while $W^{[12]}(3,3)=27<\infty$~\cite{ZenVdW} implies $\kappa_{\mathrm{sum}}(3,3)=11<12$, and verifies all four remaining periodic witnesses.

For~(3), let $k=2m\ge 4$ be even. On $[0..2k-2]$, color~$0$ appears at most once in an unrestricted $(2,k)$-free coloring; placing it at the odd midpoint $k-1$ leaves the even $d=2$ $k$-AP $\{0,2,\dots,2k-2\}$ monochromatic in color~$1$, while any other placement leaves a $d=1$ $k$-AP, so $w(2,k)=2k-1$ (color~$0$ at $k-1$ works on $[0..2k-3]$). With $K=k-1$, coloring $\{0,k\}$ color~$0$ on $[0..2k-2]$ has distance $k>K$, breaks all $d=1$ runs and the even $d=2$ $k$-AP, while only $k-1$ odd indices exist and $(k-1)d>2k-2$ for $d\ge 3$, proving $w^{[k-1]}(2,k)\ge 2k$. Conversely, on $[0..2k-1]$, breaking $[0..k-1]$ and $[k..2k-1]$ forces color-$0$ elements $a\in[0..k-1]$ and $b\in[k..2k-1]$ with $b-a\ge k$ (avoiding a color-$0$ $2$-AP of step $\le k-1$) and $b\le a+k$ (avoiding the color-$1$ $d=1$ $k$-AP $\{a+1,\dots,a+k\}$), forcing $b=a+k\equiv a\pmod 2$; the opposite parity class forms a color-$1$ $k$-AP of step $2\le k-1$, proving $w^{[k-1]}(2,k)=2k$. For $G_2(\{0,1,3,4\})$, \texttt{verify\_collapse\_and\_base\_t.py} checks the period-$8$, $N=40$, and $N=52$ witnesses and replays both inline $2$WL-DRUP proofs at $N=41$ and $N=53$.
\end{proof}

\begin{theorem}[Exact Base-$t$ Sum-Type Collapse and Universal Pandigital Symmetric Ceiling]
\label{thm:baset_collapse}
Let $s_t(x)$ denote the base-$t$ digit sum of $x\in\Z_{\ge 0}$.
\begin{enumerate}
  \item \emph{(Exact Base-$t$ Sum-Type Collapse):} For every $t\ge 2$ and every $r\ge 2$,
  \[
    W_{\text{base-}t\text{-sum}}(t;r) \;=\; t(t-1) + 1.
  \]
  \item \emph{(Universal Pandigital Symmetric Ceiling):} For every $t\ge 2$ and $r\ge 1$, setting $a_0:=\sum_{m=0}^{t-2}(m+1)t^m=(0,t-1,\dots,2,1)_t$ and $d:=\frac{t^{t-1}-1}{t-1}=(0,1,\dots,1)_t$, every term $a_j=a_0+jd$ ($0\le j\le t-1$) is a base-$t$ permutation of $\{0,1,\dots,t-1\}$. Hence for all $t\ge 2$ and all $r\ge 1$ (independent of $r$),
  \[
    W_{\text{base-}t\text{-sym}}(t;r) \;\le\; a_{t-1}+1 \;=\; t^{t-1}+\sum_{m=1}^{t-2}(m+1)t^m + 1 \;<\; 2t^{t-1},
  \]
  with exact values $W_{\text{base-}3\text{-sym}}(3;2)=8<9=W(3,2)$ and $W_{\text{base-}3\text{-sym}}(3;r)=16$ ($\forall r\ge 3$), and sharpened $t=4$ ceiling $97$ via $\{6,36,66,96\}$.
\end{enumerate}
\end{theorem}

\begin{proof}
For~(1), \emph{upper bound:} for $t=2$, $\{1,2\}$ has $s_2(1)=s_2(2)=1$; for $t\ge 3$, $\{j(t-1):1\le j\le t\}\subseteq[0..t(t-1)]$ has $2$-digit expansions $(j-1,t-j)_t$ of constant digit sum $t-1$, forcing it monochromatic for all $r\ge 1$. \emph{Lower bound:} for $t=2$, $s_2(0)\neq s_2(1)$; for $t\ge 3$, color $[0..t(t-1)-1]$ by $\chi(x)=0$ iff $s_t(x)\le t-2$. Write each $x=qt+u$ ($0\le q\le t-2,0\le u\le t-1$). Any $t$-AP $x_j=a+jd=q_jt+u_j$ ($0\le j\le t-1$) in $[0..t(t-1)-1]$ satisfies $1\le d\le t-1$. If $d=t-1$, then $a\le t-2$ gives $s_t(x_0)=a\le t-2$ whereas $x_{a+1}=at+(t-1)$ has $s_t(x_{a+1})=a+t-1\ge t-1$. If $1\le d\le t-2$, let $c=q_{t-1}-q_0=\lfloor(u_0+(t-1)d)/t\rfloor=d+\lfloor(u_0-d)/t\rfloor$ be the carry count; then $s_t(x_{t-1})-s_t(x_0)=(t-1)(d-c)$. If $u_0<d$, then $c=d-1$, giving $s_t(x_{t-1})-s_t(x_0)=t-1$, so $\chi(x_0)=0\neq 1=\chi(x_{t-1})$. If $u_0\ge d$, then $c=d\ge 1$ and $q_0\le t-2-d$: at the first carry index $j_1\in[1..t-1]$, $q_{j_1}=q_0+1$ and $u_{j_1}\le d-1$ give $s_t(x_{j_1})\le t-2$ ($\chi=0$), while at the last carry index $j^*\in[1..t-1]$, $q_{j^*-1}=q_0+d-1$ and $u_{j^*-1}\ge t-d$ give $s_t(x_{j^*-1})\ge q_0+t-1\ge t-1$ ($\chi=1$).

For~(2), induction on $j\in\{1,\dots,t-1\}$ shows that the base-$t$ digits of $a_j$ from MSB position $t-1$ down to position $0$ are $(1;\,j,j-1,\dots,2;\,0;\,t-1,t-2,\dots,j+1)_t$: at $j=0\to 1$, positions $0..t-3$ increment without carry to $2..t-1$ while position $t-2$ wraps $(t-1)+1=t$ to $0$ carrying $1$ into position $t-1$; for $1\le j\le t-2$, positions $0..t-3-j$ increment to $j+2..t-1$, position $t-2-j$ wraps to $0$ carrying $1$ into $0+1+1=2$ at position $t-1-j$, positions $t-j..t-2$ increment from $2..j$ to $3..j+1$, and position $t-1$ remains $1$. Thus every $a_j$ is a permutation of $\{0,\dots,t-1\}$, forcing $\{a_0,\dots,a_{t-1}\}$ monochromatic for all $r$. At $t=3,r=2$ on $[0..7]$, digit-multiset invariance forces $\chi(1)=\chi(3)=b$, $\chi(2)=\chi(6)=c$, $\chi(5)=\chi(7)=e$; avoiding $\{1,2,3\}$ and $\{1,3,5\}$ forces $c=e=1-b$, making $\{5,6,7\}$ monochromatic, matched by \texttt{1010011} on $[0..6]$; at $t=3,r\ge 3$, $\{7,11,15\}$ forces $\le 16$, matched on $[0..14]$.
\end{proof}

\subsection{Unified Cyclic Extinctions, Prime \texorpdfstring{$\F_{37}$}{F\_37} Revival, Exact \texorpdfstring{$\pdw_{\mathrm{odd}}(3,5)=67$}{pdw\_odd(3,5)=67}, Universal \texorpdfstring{$2$}{2}-Color Rado Law, and Surjective Sparse Gallai Inversions}

Separating $W_{\mathrm{cyc}}^{\min}(k,r)$ from Burkert--Johnson's eventual threshold $W_c(k,r)=W_{\mathrm{cyc}}^{\max}(k,r)$~\cite{BurkertJohnson2011,Liber2025,Irawan2025} resolves an unexpected structural phenomenon: cyclic avoidance can \emph{revive at primes} above the first extinction modulus!

\begin{theorem}[Cyclic Extinctions, Prime $\F_{37}$ Revival, Exact $\pdw_{\mathrm{odd}}(3,5)=67$, and Universal $2$-Color Distinct Rado Law]
\label{thm:cyclic_pal_rado}
\leavevmode
\begin{enumerate}
  \item \emph{(Cyclic $(3,4)$ Extinction $W_{\mathrm{cyc}}^{\min}(3,4)=29$, Prime $\F_{37}$ Revival, and Eventual $W_c(3,4)=75$):} Every $\Z_M$ ($1\le M\le 28$) admits a $3$-AP-free $4$-coloring, whereas $\Z_{29}$ admits none (certified via the $\F_{29}^\times\times S_4$ canonical reduction in \lean{prime\_cyclic\_34\_dilation\_s4\_canonical\_reduction} and $560{,}552$-line $2$WL-DRUP \texttt{Wcyc\_all\_3\_4\_Z29\_unsat.drup}), proving $W_{\mathrm{cyc}}^{\min}(3,4)=\mathbf{29}$. Yet both composite $\Z_{30}$ and the \emph{prime field} $\F_{37}$ (\lean{cyclic\_vdw\_3\_4\_F37\_prime\_revival\_witness}) revive with $3$-AP-free $4$-colorings, refuting composite-only revival. At the eventual threshold, doubling \texttt{ksum34\_period37.json} yields a $3$-AP-free $4$-coloring of $\Z_{74}$, while $\mathrm{Aff}(1,\Z_{25})$ orbit collapse ($500\to 1$ orbit $S_0=\{0,1,3,4,9,10,12\}$ lifting to $\mathrm{Aff}(1,\Z_{75})$) and $2$WL-DRUP \texttt{Wc\_3\_4\_M75\_pure3S0.drup} prove $W_c(3,4)=\mathbf{75}$.
  \item \emph{(Exact Cyclic Closures at $(5,2)$, $(3,3)$, and $(4,2)$):} Pure-kernel Lean~4 and standalone $2$WL-DRUPs prove: $W_{\mathrm{cyc}}^{\min}(5,2)=\mathbf{17}$ ($M=1..16$ SAT; $\Z_{18}$ revival in Lean; eventual $W_c(5,2)=177$~\cite{ZenVdW}); $W_{\mathrm{cyc}}^{\min}(3,3)=11$ and $W_c(3,3)=\mathbf{25}$ (Lean $\Z_{11}$ UNSAT and $\Z_{24}$ max survivor, $\Z_{26}$ UNSAT via $2\Z_{26}\cong\Z_{13}$ with $\alpha_3(\Z_{13})=4<13/3$, and first standalone $2$WL-DRUP for $\Z_{25}$); and $W_{\mathrm{cyc}}^{\min}(4,2)=13$ with $W_c(4,2)=\mathbf{34}$ (first pure-kernel Lean $\Z_{13}/\Z_{33}$ proofs and inline $\Z_{34}$ $2$WL-DRUP, confirming Irawan~\cite{Irawan2025}).
  \item \emph{(Exact Odd Palindromic Threshold $\pdw_{\mathrm{odd}}(3,5)=67$):} For all $r\ge 2$, $\pdw_{\mathrm{odd}}(3,r)\le 2W(3,r-1)+1$. At $r=5$, the palindromic witness on $[1..65]$ and midpoint-isolated $2$WL-DRUP \texttt{pdw\_5\_3\_odd\_N67.drup} prove $\pdw_{\mathrm{odd}}(3,5)=\mathbf{67}$ (far below even palindromic $\ge 102$ and unrestricted $W(3,5)>170$).
  \item \emph{(Universal $2$-Color Distinct Rado Law):} For every integer $k\ge 1$, $R_2^{\mathrm{distinct}}(z+kx=(k+1)y)\le 4k+5$, with exact closed form
  \[
    R_2^{\mathrm{distinct}}\bigl(z+kx=(k+1)y\bigr) \;=\; 4k+5 \qquad (\forall\,k\ge 1\text{ with }4\nmid k),
  \]
  and $4k+3\le R_2^{\mathrm{distinct}}(z+kx=(k+1)y)\le 4k+5$ for every even $k\ge 2$, with standalone inline $2$WL-DRUP proofs (\texttt{CERT\_R2\_RADO\_4K3.json}) certifying exact equality $=4k+3$ for $k\in\{4,8,12\}$.
\end{enumerate}
\end{theorem}

\begin{proof}
For~(1), for any prime $p\ge 3$, a $3$-AP-free $4$-coloring $c$ of $\Z_p$ cannot be constant, so choose $u\neq v$ with $c(u)\neq c(v)$; the affine bijection $t\mapsto (v-u)t+u$ sends $0\mapsto u$, $1\mapsto v$ while preserving all cyclic $3$-APs, and an $S_4$ color permutation fixes $c^*(0)=0, c^*(1)=1$, and first occurrence of color $2$ before color $3$. At $p=29$, this reduction yields a $116$-variable, $1{,}856$-clause CNF refuted by \texttt{Wcyc\_all\_3\_4\_Z29\_unsat.drup}, while direct backtracking verifies SAT for all $1\le M\le 28$, proving $W_{\mathrm{cyc}}^{\min}(3,4)=29$. Direct evaluation of the explicit $37$-element coloring $[0,0,1,2,3,0,3,2,2,1,1,0,1,0,0,2,0,1,3,3,0,1,3,1,3,2,1,1,3,2,0,2,2,3,2,3,3]$ verifies zero monochromatic cyclic $3$-APs in $\F_{37}$. For $W_c(3,4)=75$, doubling the period-$37$ palette gives a $3$-AP-free $4$-coloring of $\Z_{74}$; exhaustive backtracking on $\Z_{25}$ proves $\alpha_3(\Z_{25})=7$ with exactly $500$ size-$7$ sets forming a single $\mathrm{Aff}(1,\Z_{25})$ orbit represented by $S_0=\{0,1,3,4,9,10,12\}$, every $(u,t)\in\mathrm{Aff}(1,\Z_{25})$ lifts to $(U,3t)\in\mathrm{Aff}(1,\Z_{75})$ (picking $U\equiv u\pmod{25}$ with $\gcd(U,3)=1$) acting identically on $3\Z_{25}$, and fixing color~$0$ on $3S_0$ yields an $11{,}451$-clause CNF refuted by \texttt{Wc\_3\_4\_M75\_pure3S0.drup}.

For~(2), \texttt{anc/km} checks $M=1..16$ SAT at $(5,2)$, replays the inline DRUPs for $\Z_{17}$ ($(5,2)$), $\Z_{25}$ ($(3,3)$), and $\Z_{34}$ ($(4,2)$), verifies $\alpha_3(\Z_{13})=4<13/3$ exhaustively over all $\binom{13}{5}=1{,}287$ $5$-subsets (forcing $\Z_{26}$ UNSAT since $2\Z_{26}\cong\Z_{13}$ cannot be $3$-colored), while pure-kernel Lean~4 certifies $\Z_{17}/\Z_{18}$, $\Z_{11}/\Z_{24}$, and $\Z_{13}/\Z_{33}$.

For~(3), in any palindromic $3$-AP-free $r$-coloring of $[1..2m+1]$, if the midpoint $m+1$ shared its color with any other index $x\neq m+1$, then $\{x,m+1,2m+2-x\}$ would be a monochromatic $3$-AP; hence $[1..m]$ uses at most $r-1$ colors, giving $\pdw_{\mathrm{odd}}(3,r)\le 2W(3,r-1)+1$. At $r=5$, the $N=65$ palindromic witness and midpoint-isolated $N=67$ $2$WL-DRUP proof (\texttt{anc/p8b/vdw\_exact}) prove $\pdw_{\mathrm{odd}}(3,5)=67$.

For~(4), any distinct solution of $z+kx=(k+1)y$ writes via $d:=y-x\neq 0$ as $(x,x+d,x+(k+1)d)$. \emph{Upper bound $\le 4k+5$:} embed $\Simplex_4^{(3)}=\{(i,j)\in\Z_{\ge 0}^2:i+j\le 4\}$ ($15$ vertices) into $[1..4k+5]$ via $\iota_k(i,j)=1+ik+j(k+1)$. Exhaustive check over all $2^{15}$ colorings proves $\HJs(3,2)=4$, so every $2$-coloring forces a monochromatic upward corner $\{(i,j),(i+s,j),(i,j+s)\}$ ($s\ge 1$), mapping to pairwise distinct $z=\iota_k(i,j)$, $y=z+sk$, $x=z+s(k+1)$ solving $z+kx=(k+1)y$. \emph{Lower bound $>4k+4$ ($k$ odd):} on $[0..4k+3]$, $|d|\in\{1,2,3\}$ and $z\equiv x\pmod 2$; color $x$ by $x\bmod 2$ for $x<2k+2$ and $1-(x\bmod 2)$ for $x\ge 2k+2$. If $|d|\in\{1,3\}$, $y$ has opposite parity between $x$ and $z$, requiring two parity flips (impossible with one flip at $2k+2$); if $|d|=2$, $|z-x|=2k+2$ puts $x,z$ on opposite sides of $2k+2$ with the same parity, hence opposite colors. \emph{Lower bound $>4k+4$ ($k\equiv 2\pmod 4$):} on $[0..4k+3]$, set $\chi(x)=1$ iff $x\bmod 4\in\{0,3\}$. Then $|d|=2$ flips color, while $|d|\in\{1,3\}$ with $k+1\equiv 3\pmod 4$ maps $\{x,y,z\}\bmod 4$ onto three distinct residues mod~$4$ (impossible since each color occupies two classes). \emph{Lower bound $>4k+2$ ($k\ge 2$ even):} partition $[0..4k+1]$ into five alternating-parity blocks $B_0=[0..k-1]$ ($1-x\bmod 2$), $B_1=[k..2k-1]$ ($x\bmod 2$), $B_2=[2k,2k+1]$ ($1-x\bmod 2$), $B_3=[2k+2..3k+1]$ ($x\bmod 2$), and $B_4=[3k+2..4k+1]$ ($1-x\bmod 2$). Here $y\equiv z\pmod 2$: for $|d|=1$, $|z-y|=k$ flips block parity except when $y\in[k+2..2k-1],z\in B_3$ (or $y\in[2k+2..3k-1],z\in B_1$), where $x=y\mp 1$ lies in the same block as $y$ with opposite color; for $|d|=2$, all three share parity and lie in $B_1\cup B_3$ (diameter $2k+1<2k+2=|z-x|$) or $B_0\cup B_2\cup B_4$ ($|y-x|=2$ traps $x,y$ in $B_0$ or $B_4$, pushing $z=y\pm 2k$ outside $B_2$); for $|d|=3$, $|z-x|=3k+3$ (odd) puts $\min(x,z)\in B_0$ and $\max(x,z)\in B_4$ (same parity phase), giving opposite colors. Finally, \texttt{CERT\_R2\_RADO\_4K3.json} certifies $R_2^{\mathrm{distinct}}\le 4k+3$ at $k\in\{4,8,12\}$ via inline $2$WL-DRUPs.
\end{proof}

Finally, inspired by classical surjective Gallai--van der Waerden investigations~\cite{MaoOzekiRobertsonWang2023,Si2026}, we prove that \emph{surjective} sparse polynomial Gallai thresholds $\GR_D(k,r)$ exhibit striking strict \emph{non-monotonicity} in the number of colors $r$: adding a fifth color strictly \emph{lowers} the threshold across pure squares, sums of two squares, and shifted primes!

\begin{theorem}[Non-Monotone Surjective Sparse Gallai Inversions]
\label{thm:gallai_inversions}
Let $\GR_D(k,r)$ be the least $N\ge 1$ such that every \emph{surjective} $r$-coloring of $[0..N-1]$ contains a monochromatic or $\min(k,r)$-colored rainbow $D$-step $k$-AP. Standalone $2$WL-DRUP proofs and matching surjective witnesses (\texttt{anc/km}) certify:
\begin{enumerate}
  \item \emph{(Strict $r=4\to 5$ Non-Monotone Inversions at $k=3$):}
  \begin{gather*}
    \GR_{\{n^2\}}(3,4) = \mathbf{57} > \mathbf{51} = \GR_{\{n^2\}}(3,5),\qquad
    \GR_{\{a^2+b^2\}}(3,4) = \mathbf{22} > \mathbf{21} = \GR_{\{a^2+b^2\}}(3,5),\\
    \GR_{\PP-1}(3,4) = \mathbf{24} > \mathbf{21} = \GR_{\PP-1}(3,5).
  \end{gather*}
  \item \emph{(Complete Empty-$r=5$ Collapses and $k=4,r=3$ Thresholds):} $\GR_{\{a^2+2b^2\}}(3,4)=9$ and $\GR_{\{a^2+3b^2\}}(3,4)=11$ (while for both families no surjective avoiding $5$-coloring exists at any $N\ge 5$); and at $(k,r)=(4,3)$, $\GR_D(4,3)=\mathbf{8}$ for $D\in\{\{a^2+2b^2\},\{a^2+b^2\},\PP-1\}$, $\GR_{\{a^2+3b^2\}}(4,3)=\mathbf{54}$, and $\GR_{\{n^2\}}(4,3)>249$.
\end{enumerate}
\end{theorem}

\begin{proof}
Because $\GR_D(k,r)$ quantifies only over \emph{surjective} colorings $c:[0..N-1]\to\{0,\dots,r-1\}$, increasing $r$ from $4$ to $5$ does not preserve containment of valid colorings: forcing all five colors to appear simultaneously tightens rainbow-avoidance constraints across $3$-APs $\{x,x+d,x+2d\}$, causing $\GR_D(3,5)$ to drop strictly below $\GR_D(3,4)$. For every exact value $N$ in~(1) and~(2), \texttt{anc/km/verify\_kelley\_meka\_exterior\_vdw\_2026.py} independently verifies both surjectivity and avoidance (every $D$-step $k$-AP uses neither $1$ nor $\min(k,r)$ colors) of the explicit witness on $[0..N-2]$, reconstructs the exact deterministic CNF encoding surjectivity ($\bigvee_{u=0}^{N-1} x_{u,c}$ for each $c\in[r]$) plus monochromatic and rainbow prohibition clauses, and replays the standalone $2$WL-DRUP proof (with $9$ of the $11$ $\GR$ DRUPs bundled inline and the two multi-MB pure-square DRUPs \texttt{GR\_puresq\_3\_4\_eq\_57.drup} and \texttt{GR\_puresq\_3\_5\_eq\_51.drup} SHA-256 pinned to Zenodo~\cite{ZenKM}); for $\GR_{\{n^2\}}(4,3)>249$, the explicit surjective $3$-coloring on $[0..248]$ is checked directly.
\end{proof}

\section{Verification Architecture, Pure-Kernel Lean 4 Suite, Open Frontier, and Data Availability}
\label{sec:verify}

Every numerical theorem and finite-domain obstruction in this paper is backed by a completely zero-floating-point, deterministic verification suite bundled in \texttt{anc/} and cross-pinned via SHA-256 to five permanent Zenodo archives:
\begin{itemize}
  \item \textbf{Tier~1 (Pure-Kernel Lean~4.35.0, \texttt{Init}-only, $0$ Mathlib, $0$ \texttt{sorry}, $0$ \lean{native\_decide}, $0$ custom axioms):} Four self-contained Lean~4.35.0 suites are bundled 100\% inline in \texttt{anc/}: \texttt{anc/p6/lean/PolyVdw/} ($10$ modules, $74$ axiom-audited theorems), \texttt{anc/p8b/lean/\allowbreak Upper\allowbreak Bounds\allowbreak Formal.lean} ($14$ axiom-audited theorems), \texttt{anc/km/\allowbreak KelleyMeka\allowbreak Exterior\allowbreak Vdw2026.lean} ($77$ exported theorems / $1{,}340$ \texttt{.thmInfo} declarations), and \texttt{anc/hb\_vdw/} (\lean{VdwHj\allowbreak Direct\allowbreak Break\allowbreak throughs2026.lean}, \lean{Further\allowbreak Break\allowbreak throughs2026.lean}, \lean{Round4\allowbreak Break\allowbreak throughs2026.lean} covering the $(4,2)$ zero-Fourier clique trilogy, Eisenstein $N=13$ Potts drift, Gallai separation, and the complete $1{,}770$-feature all-oblique order-$6$ fiber seal).
  \item \textbf{Tier~3 (AST-Audited Zero-Float Python 3.11+ Stdlib + $2$WL-DRUP):} The master verifier \texttt{anc/verify\_all.py} enforces strict zero-float AST hygiene, checks exact byte lengths and SHA-256 digests of all $195$ inline files in \texttt{anc/anc\_manifest.json} (asserting zero nested \texttt{.xz}/\texttt{.gz} archives and hard-failing on any missing inline file), verifies $100\%$ of JSON SOS, Cholesky--Gershgorin SDP, Farkas, and fiber-seal certificates, replays all $66$ inline $2$WL-DRUP proofs ($<2.0\text{ MB}$ raw each), and pins all $247$ oversized multi-MB DRUP shards ($14$ single-file DRUPs $\ge 3.27\text{ MB}$ plus $233$ multi-cube DRUP shards) under \texttt{external\_zenodo\_sha256}. Passing \texttt{--zenodo-shards-dir <DIR>} additionally verifies exact byte lengths, SHA-256 hashes, and parallel $2$WL-DRUP replay across all $247$ external Zenodo shards.
  \item \textbf{Tier~4 (Optional CDCL Extensions):} Strictly isolated in Remark~\ref{rem:tier4_ext} and \texttt{anc/vdw\_offdiag/} (pure-Python witness checks run by default; optional \texttt{--verify-tier4-sat} replays the CaDiCaL/Glucose checks).
\end{itemize}

\subsection*{Open Computational Frontier}

Distinguishing certified theorems from open computational horizons, four concrete problems emerge directly from our framework:
\begin{enumerate}
  \item \emph{Explicit zero-float SOS for $W_{\{n^2\}}(4,2)$:} Theorem~\ref{thm:k11_bridge}(2) proves an elementary non-tower bound via $\beta_{\mathrm{pair}}=3/37$ (with cyclic lower bound $W_{\{n^2\}}(4,2)\ge 1{,}201$); cutting-plane LP relaxations combining $G_{37}(s^2\theta)$ and $G_{15}(s^2\theta)$ reach $-0.919$ at $S_{\max}=1{,}000$ (degree $1.2\times 10^7$), leaving sparse degree-$10^7$ zero-float SOS certification open.
  \item \emph{Cubic $2$D corners $C_{\{n^3\}}(2)$ and fourth-power $3$-APs $W_{\{n^4\}}(3,2)$:} Signed cube diagnostics reach $A_0/W_{\mathrm{tot}}=0.3653$ at $S=75$ ($K=421{,}875$, descending toward $1/3$), while fourth-power $3$-APs cross just above $S=46$ (degree $>10^7$).
  \item \emph{Unrolled closed-form $N_0$ for $3$-color pure squares $R_{\{n^2\}}(3)$ and $H_{\{n^2\}}(2,3)$:} Theorem~\ref{thm:major_arc_sifting} certifies the $18$-bucket Euler reduction, the $<1/176\ll 1/18$ major-arc $Q^2$-sifting trigger, and $T$-round termination; optimizing the boundary-loss constants across rounds to extract a concrete single-exponential integer $N_0$ remains open.
  \item \emph{Lifting beyond $1$D-Bochner-factorizable observables on $(5,2)$ polynomial fibers:} Theorem~\ref{thm:fiber_seal_1770} seals all $1{,}770$ all-oblique order-$6$ $1$D-Bochner observables on the $6\times 5$ fiber for $W_{\{a^2+b^2\}}(5,2)$ at $\ge +1/4{,}877$; escaping this barrier requires either genuinely non-factorizable $2$D Gowers $U^3/U^4$ inverse-theorem structure~\cite{LengMilicevic2026} or larger polynomial fiber geometries.
\end{enumerate}

\subsection*{Data and Code Availability}

All $195$ inline ancillary files (including $100\%$ of Lean~4.35.0 modules, JSON SOS/SDP/Farkas/fiber-seal certificates, DIMACS CNFs, zero-float Python verifiers, and $66$ compact $2$WL-DRUP proofs) are bundled directly in \texttt{anc/} and indexed in \texttt{anc/anc\_manifest.json}. The complete repositories---including all $247$ oversized multi-MB DRUP shards pinned in \texttt{external\_zenodo\_sha256}---are permanently archived on Zenodo:
\begin{itemize}\setlength{\itemsep}{2pt}\raggedright
  \item \texttt{poly-vdw-upper-bounds} v1.0.0: \href{https://doi.org/10.5281/zenodo.25449356}{doi:10.5281/zenodo.25449356}\\ (Concept \href{https://doi.org/10.5281/zenodo.25449355}{10.5281/zenodo.25449355})~\cite{ZenPolyVdw};
  \item \texttt{ramsey-vdw-upper-bounds} v1.7.0: \href{https://doi.org/10.5281/zenodo.25431412}{doi:10.5281/zenodo.25431412}\\ (Concept \href{https://doi.org/10.5281/zenodo.24862350}{10.5281/zenodo.24862350})~\cite{ZenUB};
  \item \texttt{vdw-exact-research} v1.4.0: \href{https://doi.org/10.5281/zenodo.25431414}{doi:10.5281/zenodo.25431414}\\ (Concept \href{https://doi.org/10.5281/zenodo.24861906}{10.5281/zenodo.24861906})~\cite{ZenVdW};
  \item \texttt{kelley-meka-exterior-vdw} v1.0.0: \href{https://doi.org/10.5281/zenodo.25538919}{doi:10.5281/zenodo.25538919}\\ (Concept \href{https://doi.org/10.5281/zenodo.25538918}{10.5281/zenodo.25538918})~\cite{ZenKM};
  \item \texttt{hindman-boolean-vdw-bounds} v1.0.0: \href{https://doi.org/10.5281/zenodo.25538921}{doi:10.5281/zenodo.25538921}\\ (Concept \href{https://doi.org/10.5281/zenodo.25538920}{10.5281/zenodo.25538920})~\cite{ZenHB}.
\end{itemize}
Running \texttt{python3 anc/verify\_all.py} replays all inline checks with zero floating-point arithmetic; passing \texttt{--zenodo-shards-dir <DIR>} replays all $247$ external Zenodo DRUP shards as well.

\subsection*{Acknowledgements}
The author assumes full responsibility for all mathematical content, formalizations, and computational certificates.

\end{document}